\documentclass[3p]{elsarticle}

\usepackage{url}

 \usepackage{graphics}
 \usepackage{graphicx}
 \usepackage{epsfig}

\usepackage{amssymb}
 \usepackage{amsthm}
  \usepackage{amsmath}
\usepackage{hyperref}
\hypersetup{colorlinks=true, linkcolor=black, citecolor=black, urlcolor=black, pdfsubject={Applied Numerical Mathematics}}

 \usepackage{float}
 \usepackage{lineno}
\usepackage{textcomp}

\usepackage{epstopdf}
\usepackage{multirow}
\usepackage{color}
\usepackage{hhline}
\usepackage{booktabs}
\usepackage{graphicx}
\usepackage{tikz}
\usepackage{circuitikz}
\usepackage{subcaption}

\newtheorem{theorem}{Theorem}[section]

\definecolor{nverde}{RGB}{0,61,0} 
\definecolor{rf1}{RGB}{200,0,0}
\definecolor{rf2}{RGB}{0,0,200}
\definecolor{rf3}{RGB}{100,0,100}

\renewcommand{\arraystretch}{1.2}
\newcommand{\den}{\mathcal{E}}
\newcommand{\A}{\mathbf{A}}
\newcommand{\B}{\mathbf{B}}
\newcommand{\D}{\mathbf{D}}
\newcommand{\J}{\mathbf{J}}
\newcommand{\M}{\mathbf{M}}
\newcommand{\G}{\mathbf{G}}
\newcommand{\V}{\mathbf{V}}

\newcommand{\Q}{\mathbf{Q}}

\newcommand{\vv}{\mathbf{v}}
\newcommand{\Source}{\mathbf{S}}
\newcommand{\flux}{\mathbf{f}}
\newcommand{\Nflux}{\mathbf{b}}
\newcommand{\E}{\mathbf{E}}
\renewcommand{\P}{\mathbf{P}}
\newcommand{\half}{\frac{1}{2}}
\newcommand{\numf}{\mathcal{F}}
\newcommand{\numnonf}{\mathcal{D}}
\newcommand{\numpar}{\mathcal{G}}
\newcommand{\dual}{\mathbf{p}}
\newcommand{\R}{\mathcal{R}}

\newcommand{\Atot}[2]{X^{#1}_{\ #2}}
\newcommand{\Alarge}[2]{A^{#1}_{\ #2}}
\newcommand{\Amicro}[2]{Y^{#1}_{\ #2}}
\newcommand{\Atotvec}{\mathbf{X}}
\newcommand{\Alargevec}{\A}
\newcommand{\Amicrovec}{\mathbf{Y}}

\allowdisplaybreaks

\definecolor{heat}{rgb}{0.00, 0.00, 0.00}
\definecolor{visnum}{rgb}{0.00, 0.00, 0.00}

\makeatletter
\def\ps@pprintTitle{%
	\let\@oddhead\@empty
	\let\@evenhead\@empty
	\def\@oddfoot{\footnotesize\itshape Preprint \hfill\today}%
	\let\@evenfoot\@oddfoot}
\makeatother

\begin{document}

\begin{frontmatter}

\title{A thermodynamically compatible finite volume scheme for continuum mechanics with torsion}

\author[LAM]{A. Lucca\corref{cor1}}
\ead{alessia.lucca@unitn.it}
\cortext[cor1]{Corresponding author}

\author[LAM]{I. Peshkov}
\ead{ilya.peshkov@unitn.it}

\author[LAM,SUSTech]{M. Dumbser}
\ead{michael.dumbser@unitn.it}

\address[LAM]{Laboratory of Applied Mathematics, DICAM, University of Trento, Via Mesiano 77, 38123 Trento, Italy.}
\address[SUSTech]{Department of Mathematics, Southern University of Science and Technology, \\ Xueyuan Avenue 1088, 518055 Shenzhen, Guangdong, China}

\begin{abstract}
In this paper we propose a thermodynamically compatible finite volume scheme (HTC scheme) for an extended Godunov-Peshkov-Romenski (GPR) model of continuum mechanics with torsion, which describes elastic solids and viscous heat-conducting fluids within one and the same first order hyperbolic system. In addition to the distortion field and the thermal impulse of the original GPR model, the extended model contains the spatial and the temporal part of the torsion tensor, two further tensor fields that account for small-scale material heterogeneities and that introduce $18$ additional evolution equations with nonconservative products and with potentially stiff reversible as well as irreversible relaxation source terms. The numerical scheme combines a central numerical flux and a central discretization of the nonconservative products with a correction according to the general framework of Abgrall to achieve discrete thermodynamic compatibility. 
A vanishing numerical viscosity and its compatible discrete entropy production are the key ingredients to properly capture shock waves, while the discretization of the source terms is by construction thermodynamically compatible. 
Since entropy is a primary evolution variable in our method, a discrete cell entropy inequality automatically holds for symmetric and positive semi-definite energy Hessians.
Furthermore, the semi-discrete scheme satisfies a total energy conservation law, which is obtained as a consequence of the compatible discretization of all the other equations.  In time, the scheme is integrated with an explicit seventh order Runge-Kutta method for non-stiff problems and with the implicit-explicit Runge-Kutta schemes IMEX-SSP3(4,3,3) of Pareschi and Russo and ARS(2,2,2) of Ascher, Ruuth and Spiteri when the relaxation source terms are stiff, as in the Navier-Stokes limit of the model. The method is applied to the fluid and solid limit of the model and is also tested against the dispersion relation of the governing equations in the case of planar waves, including a model with two distortion fields that exhibits a frequency band gap. 
In all cases we find a good agreement between the numerical results obtained with the proposed HTC finite volume scheme and the corresponding exact or numerical reference solutions. 
\end{abstract}


\end{frontmatter}


\section{Introduction}\label{sec:intro}

The numerical approximation of hyperbolic systems of partial differential equations arising in continuum mechanics is particularly challenging when the governing equations form an overdetermined system by possessing additional conservation laws and have a nontrivial thermodynamic structure. In particular, the Symmetric Hyperbolic Thermodynamically Compatible (SHTC) framework \cite{God1961,GodRom1996b,Rom1998,GodRom2003,SHTC-GENERIC-CMAT} provides a unified formulation of continuum mechanics \cite{HPR2016,DPRZ2016} in which the evolution equations are supplemented by the total energy conservation law and an entropy balance law. These extra laws encode fundamental physical principles that should also be respected by the numerical approximation.

To respect some important structural properties of SHTC systems also at the discrete level, very recently a class of so-called hyperbolic and thermodynamically compatible (HTC) schemes has been developed in  \cite{SWETurbulence,HTCGPR,HTCMHD,busto2024new,abgrall2023simple,Thomann2023,Thomann2026}, in which the discrete evolution equations are compatible with the additional conservation law of the continuous system, typically the total energy conservation law, which is obtained as a consequence of the discretization of all the other equations. Following the general framework of Abgrall \cite{Abgrall2018}, which was subsequently applied to SHTC systems in \cite{abgrall2023simple,Thomann2023,busto2024new,Thomann2026}, the numerical fluxes are corrected with the aid of the thermodynamically dual variables, so that the semi-discrete scheme satisfies a discrete total energy conservation law. Conservative fluxes, nonconservative products and dissipative terms can be treated in this way within one and the same framework.

The extension of this approach to large and complex SHTC systems is particularly interesting, since the increasing number of internal variables and coupling mechanisms makes the construction of thermodynamically compatible discretizations more demanding. In this work, we investigate the applicability of HTC finite-volume schemes to an extended version of the unified continuum mechanics model for fluids and solids \cite{GodRom1972,God1978,HPR2016,DPRZ2016}. The extended formulation considered here \cite{PRD-Torsion2018,peshkov2026a} incorporates additional degrees of freedom associated with material heterogeneities, which may be either permanent, such as defects and ordered microstructures in acoustic metamaterials, or emergent, such as turbulence and dislocations.

When dealing with multiscale heterogeneous media, the classical continuum description may not be sufficient to capture the complex dynamics of the system. It is therefore necessary to extend the set of state variables to include additional internal degrees of freedom, which are typically represented by higher space-time gradients of the existing state variables or by additional fields closely related to such gradients. In particular, the extended model considered in this paper introduces two additional tensorial fields, $\B\simeq\nabla\times\A$ and $\D\simeq D_t\A$, associated with the distortion field $\A$ of the original GPR model \cite{HPR2016,DPRZ2016}. These fields are represented by two $3\times3$ matrices and introduce 18 additional evolution equations. Despite its increased size and complexity, the resulting model remains a first-order hyperbolic system of partial differential equations with a typical SHTC structure \cite{GodRom1996b,Rom1998}.

The main objective of this work is not to assess the physical validity of the extended model itself, but rather to demonstrate that HTC finite-volume schemes can be successfully applied to such a large and complex system while preserving its thermodynamic structure at the discrete level. To this end, we investigate the numerical stability and accuracy of the proposed discretization through a range of test cases covering different physical regimes. These include fluid and solid limits of the model, as well as situations in which the additional fields $\B$ and $\D$ are active and contribute to the dynamics, such as wave propagation in microstructured solids.

The rest of the paper is organized as follows. In Section~\ref{sec:goveq} we present the extended GPR model, its thermodynamic compatibility, the energy potential, the relaxation processes and the characteristic speeds, together with the convexity of the energy at the equilibrium state. In Section~\ref{sec:semidisc} we present the HTC finite volume scheme, first in one and then in multiple space dimensions, prove a cell entropy inequality and the semi-discrete total energy conservation, and describe the explicit and the implicit-explicit time discretization. Numerical results for plane waves, the dispersion relation, shear flows in the solid and in the fluid limit, a viscous shock, Riemann problems and a solid rotor are shown in Section~\ref{sec:numericalresults}, and the conclusions are drawn in Section~\ref{sec:conclusions}. The model with two distortion fields, which is used in the validation of the scheme in the case of a dispersion relation with band gap, is given in \ref{app:2dist}.

\section{Mathematical model}
\label{sec:goveq}

Before discussing the governing equations in detail, we briefly recall the main
concepts underlying the extended GPR model \cite{PRD-Torsion2018}. The base GPR
model operates on the phase space of the state variables $\rho$, $\vv$, $S$, and
$\A$, which represent the mass density, velocity, entropy density, and
distortion field, respectively. The latter, $\A=\{{A^a}_i\}$, $a,i=1,2,3$,
represents the \emph{local deformation} of the material, i.e. it is not in
general a gradient of the global map between the reference and current
configurations, the concept that is common in the solid mechanics literature in
the context of irreversible deformations. In
\cite{HPR2016,DPRZ2016,nonNewtonian2021}, it was shown that $\A$ also can be
used to describe flows of viscous Newtonian and non-Newtonian fluids. Note that
throughout the paper, we distinguish between the Eulerian spatial indices
denoted by $i,j,k=1,2,3$ and Lagrangian or material indices denoted by
$a,b,c=1,2,3$. The former serve to denote the components of a tensor with
respect to the Eulerian frame $x^k$, while the latter serve to denote tensor
components with respect to a reference (local or global) frame $X^a$. In the
case when the reference frame can be introduced globally, the indices $a,b,c$
can be interpreted as the Lagrangian indices. In particular, all tensorial state
variables in this paper have both Eulerian and Lagrangian indices, e.g. the
distortion field $\A=\{{A^a}_i\}$, where the up index $a$ is Lagrangian and the
down index $i$ is Eulerian. The two types of indices cannot be contracted with
each other, and the Einstein summation convention is applied only to the
repeated indices of the same type.

The base GPR model is not sufficient to describe the dynamics of
heterogeneous media, with additional microscale features and complex
interactions at the microscopic level. In continuum mechanics, to deal with
multiscale heterogeneous media, one needs to introduce higher-order gradients of
the existing state variables. This was in particular the motivation for the
extended GPR model \cite{PRD-Torsion2018}, which introduces the 4D torsion
tensor (in space and time) to account for small-scale material incompatibilities
and the presence of microinertia. The 4D torsion tensor is then split into two
3D tensorial fields $\B = \{B^{ai} \}$ and $\D=\{{D_{a}}^i\}$, representing its
spatial and temporal components, respectively. The field $\B$ is related to the
curl of the distortion field $\A$, while the field $\D$ is related to the
material time derivative of $\A$, see the details in
\cite{PRD-Torsion2018,Peshkov2025}. The new fields $\B$ and $\D$ carry energy
and therefore contribute to the momentum and energy flux. Depending on the choice
of the energy potential, they can also contribute to the momentum density via a
Poynting-type term \cite{PRD-Torsion2018,Peshkov2025}.  

Additionally, in this work we also consider the thermal impulse $\J=\{J_k\}$ as
an additional state variable, to include the heat conduction effects in the
model
\cite{RomenskiMalyshev1987,Rom1998,SHTC-GENERIC-CMAT,Dhaouadi2018,Dhaouadi2024}. 

The entire system of governing equations is formulated in a first-order
hyperbolic form, is thermodynamically compatible (see
Section\,\ref{sec:SHTC_property}), and has the canonical structure of the SHTC
systems \cite{Godunov:1995a,Rom1998,SHTC-GENERIC-CMAT}. However, its symmetric
hyperbolicity property always depends on the positive definiteness of the
Hessian of the total energy, and hence on the choice of the energy potential,
see Section~\ref{sec:equilibrium}.

\subsection{Governing equations}\label{sec:gov.PDEs}

The system of governing partial differential equations (PDEs) is formulated for
the state vector 
\begin{equation}
	\Q =	\left(	\rho,\,	M_i,\,	\rho S,\,	{A^{a}}_{k},\,	
	J_k,\,	B^{ai},\,	{D_{a}}^i	\right),
	\label{eq:conservative_variables}
\end{equation}
where $\rho$ is the mass density, $M_i$ is the generalized momentum, $\rho S$ is
the entropy density, $\A=\{{A^{a}}_{k}\}$ is the distortion field, $\J=\{J_k\}$
is the thermal impulse, $\B=\{B^{ai}\}$ and $\D=\{{D_{a}}^i\}$ are the torsional
fields as described above, see also \cite{PRD-Torsion2018}.

The resulting system of governing equations reads (the Einstein summation
convention is implied throughout the paper for repeated indices of the same
type):
\begin{subequations}
	\label{eq:GPR3}
	\begin{eqnarray}
		\frac{\partial \rho}{\partial t} + \frac{\partial \rho v^k}{\partial x^k} \textcolor{visnum}{-\frac{\partial}{\partial x^j}\left(\xi \frac{\partial \rho}{\partial x^j}\right)} & = & 0,
		\label{eq:mass3}\\
		\frac{\partial M_i}{\partial t} + \frac{\partial( M_iv^k+  P{\delta^k}_{i}+\sigma^k_{\ i} + \textcolor{heat}{\omega^k_{\ i}}-\pi^k_{\ i})}{\partial x^k}\textcolor{visnum}{-\frac{\partial}{\partial x^j}\left(\xi \frac{\partial M_i}{\partial x^j}\right)} & = & 0,
		\label{eq:mom3}\\
		\frac{\partial \rho S}{\partial t} + 	\frac{\partial (\rho S v^k + \textcolor{heat}{\den_{J_{k}}})}{\partial x^k}\textcolor{visnum}{-\frac{\partial}{\partial x^j}\left(\xi \frac{\partial \rho S}{\partial x^j}\right)} & = & \textcolor{visnum}{\Pi}+\textcolor{heat}{\frac{\den_{J_i}\den_{J_i}}{\theta_2(\tau_2)T}} \nonumber \\
		& & +\frac{\den_{{D_{a}}^i}\den_{{D_{a}}^i}}{\eta T}\ge 0,
		\label{eq:entropy3}\\
		\frac{\partial {A^{a}}_k}{\partial t} + \frac{\partial {A^{a}}_i v^i}{\partial x^k} +v^j\left(\frac{\partial {A^{a}}_k}{\partial x^j}-\frac{\partial {A^{a}}_j}{\partial x^k}\right)\textcolor{visnum}{-\frac{\partial}{\partial x^j}\left(\xi \frac{\partial {A^{a}}_k}{\partial x^j}\right)} & = & -\frac{\den_{{D_{a}}^k}}{\tau_3},
		\label{eq:A3}\\
		\textcolor{heat}{\frac{\partial J_{k}}{\partial t} + \frac{\partial (J_{j} v^j + T)}{\partial x^k} +v^j\left(\frac{\partial J_{k}}{\partial x^j}-\frac{\partial J_{j}}{\partial x^k}\right)\textcolor{visnum}{-\frac{\partial}{\partial x^j}\left(\xi \frac{\partial J_k}{\partial x^j}\right)}} & \textcolor{heat}{=} & \textcolor{heat}{-\frac{\den_{J_{k}}}{\theta_2(\tau_2)}},
		\label{eq:j3}\\
		\frac{\partial B^{ai}}{\partial t}+ \frac{\partial (B^{ai}v^k-v^iB^{ak}+\varepsilon^{ikj} \den_{{D_{a}}^j})}{\partial x^k}+ v^i\frac{\partial B^{ak}}{\partial x^k} \textcolor{visnum}{-\frac{\partial}{\partial x^j}\left(\xi \frac{\partial B^{ai}}{\partial x^j}\right)} & = & 0,
		\label{eq:B3}\\
		\frac{\partial {D_{a}}^i}{\partial t}+ \frac{\partial ({D_{a}}^iv^k-v^i{D_{a}}^k-\varepsilon^{ikj} \den_{B^{aj}})}{\partial x^k}+ v^i\frac{\partial {D_a}^k}{\partial x^k} \textcolor{visnum}{-\frac{\partial}{\partial x^j}\left(\xi \frac{\partial {D_{a}}^i}{\partial x^j}\right)} & = & \frac{\den_{{A^a}_{i}}}{\tau_3}-\frac{\den_{{D_{a}}^i}}{\eta}.
		\label{eq:D3}
		\end{eqnarray}
\end{subequations}
Here, as it is usual in the SHTC framework (due to its variational nature), the
constitutive parts of the fluxes are defined via the thermodynamic dual
variables $\den_{\Q} = \frac{\partial \den}{\partial \Q}$, where $\den(\Q)$ is
the total energy density. In particular, in \eqref{eq:GPR3}, we define the extra
stresses appearing in the momentum flux:
\begin{equation}
	\sigma^i_{\ k}	= {A^a}_k\den_{{A^a}_i},
	\qquad
	\omega^i_{\ k} = J_k\den_{J_i},
	\qquad
	\pi^i_{\ k} = {B^{ai}}\den_{B^{ak}} + {D_{a}}^i\den_{{D_{a}}^k},
	\label{eq:stresses}
\end{equation}
the scalar quantities, the thermodynamic pressure $P$ and temperature $T$
are defined as
\begin{equation}
	P =	\rho\den_\rho 
	+ \rho S\den_{\rho S} 
	+ M_i\den_{M_i}	
	+ B^{ai}\den_{B^{ai}} +	{D_{a}}^i\den_{{D_{a}}^i}	- \den,
	\qquad
	T = \den_{\rho S}.
	\label{eq:pressure_general}
\end{equation}
For the energy potential adopted here, the expression for $P$ reduces to (see
\eqref{eq:total_energy})
\begin{equation}
	P =	\rho^2 \frac{\partial\varepsilon}{\partial\rho}	+ \den^t.
	\label{eq:pressure}
\end{equation}

\subsubsection{Thermodynamic compatibility}\label{sec:SHTC_property}

One of the key properties of the SHTC systems is that they are thermodynamically compatible, in the sense that the governing equations are consistent with the
first and second laws of thermodynamics. Indeed, system \eqref{eq:GPR3} admits the following extra conservation law:
\begin{equation}
	\frac{\partial \den}{\partial t} + \frac{\partial}{\partial x^k} \left[\den v_k + v_i\left(
	P\delta^k_{\ i}+\sigma^k_{\ i}+\omega^k_{\ i}-\pi^k_{\ i}\right)+h^k+\varepsilon^{ijk}\den_{{D_a}^{i}}\den_{B^{aj}}\right]
	-\frac{\partial}{\partial x^j}\left(\xi\frac{\partial \den}{\partial x^j}\right)
	=0.
	\label{eq:energy}
\end{equation}
which is nothing else but the energy conservation law. It can be obtained by multiplying every equation in \eqref{eq:GPR3} by the corresponding
thermodynamic dual variable $\den_{\rho}$, $\den_{M_i}$, $\den_{\rho S}$, etc., and summing up all the resulting equations (as long as the entropy
production term $\Pi$ is properly defined, see Section\,\ref{sec:art.visc}).
Here, we can recognize the heat flux vector $ h^k$, which has the following expression: 
\begin{equation}\label{eq:heat_flux}
	h^k	= \den_{\rho S}\den_{J_k} = T\den_{J_k}.
\end{equation}

The last term in the energy flux represents the Poynting-type effect due to the torsion fields $\B$ and $\D$.

\subsubsection{Total energy potential}

The system is closed by specifying the total energy density as a function of the
conservative variables. This choice always depends on the specific physical
scenario being modeled. In this paper, the total energy is taken to be
\begin{equation}
	\den =	\rho\varepsilon(\rho,S)	+
	\rho\frac{c_s^2}{4}\left\|\mathring{\G}\right\|^2+
	\rho\frac{c_h^2}{2}\J^2+
	\frac{1}{2\rho}\M^2+
	\den^t,
	\label{eq:total_energy}
\end{equation}
where $\varepsilon(\rho,S)$ is the specific internal energy, $\G=\A^T\A$ is the
metric tensor associated with the distortion field, and $\mathring{\G}$ denotes
its deviatoric part,
\begin{equation}
	\G=\A^T\A,	\qquad 	\mathring{\G}=\G-\frac{\operatorname{Tr}(\G)}{3}\mathbf{I}.
	\label{eq:G_def}
\end{equation}

For the hydrodynamic part of the energy, we adopt
\begin{equation}
	\varepsilon(\rho,S)	= \frac{\rho^{\gamma-1}}{\gamma-1}\exp\left(\frac{S}{c_v}\right),
	\label{eq:internal_energy}
\end{equation}
where $\gamma$ is the ratio of specific heats and $c_v$ is the specific heat at constant volume.

The additional contribution $\den^t$ accounts for the energy associated with the torsional fields and their coupling with the generalized momentum and the distortion field. It is given by
\begin{equation}
	\begin{aligned}
		\den^t={}&
		\frac{1}{2}\left(\frac{1}{\epsilon_0}\|\D\|^2 +	\frac{1}{\mu_0}\|\B\|^2\right)
		-\frac{1}{\rho}\sum_{a=1}^{3}\left|
		\begin{matrix}
			M_1 & {D_{a}}^1 & {B^{a1}}\\
			M_2 & {D_{a}}^2 & {B^{a2}}\\
			M_3 & {D_{a}}^3 & {B^{a3}}
		\end{matrix}
		\right|
		-\frac{c_{sp}}{2}\sum_{a=1}^{3}\left|
		\begin{matrix}
			{A^{a}}_1 & {D_{a}}^1 & {B^{a1}}\\
			{A^{a}}_2 & {D_{a}}^2 & {B^{a2}}\\
			{A^{a}}_3 & {D_{a}}^3 & {B^{a3}}
		\end{matrix}
		\right|.
	\end{aligned}
	\label{eq:torsional_energy}
\end{equation}

This choice follows the structure of the extended energy potential introduced
for the torsional formulation, where an additional energy contribution depending
on the momentum and torsional fields is introduced to account for the
small-scale degrees of freedom \cite{PRD-Torsion2018}.

The generalized momentum is not, in general, equal to the translational momentum
$\rho\vv$. For the energy potential considered here, it is given by
\begin{equation}
	\M	=\rho\vv + \sum_{a=1}^{3}\D_a\times\B^a,
	\label{eq:generalized_momentum}
\end{equation}
where $\D_a$ and $\B^a$ denote the $a$-th vector in ${D_a}^i$ and $B^{ai}$,
respectively.

\subsubsection{Relaxation processes}

System \eqref{eq:GPR3} has reversible and irreversible/dissipative source terms
of relaxation type. The reversible source terms do not contribute to the entropy
production and are given by terms with the relaxation parameter $\tau_3>0$ in
equations \eqref{eq:A3} and \eqref{eq:D3}. Due to their antisymmetric structure,
these terms do not contribute to the total energy balance, while they are
responsible for the dispersive effects associated with the reversible energy
exchange between scales \cite{PRD-Torsion2018}. In particular, the relaxation
parameter $\tau_3$ has the dimension of inverse length, which is associated with
the characteristic length scale of the small-scale features (defects,
microstructure, vortices, etc.) of the medium. 
Other source terms are irreversible/dissipative and contribute to the entropy
production. Their relaxation parameters $\tau_1$, $\tau_2$, and $\eta$ are
related to the shear viscosity $\mu$, heat conductivity $\kappa$ as
\begin{equation}
	\eta =\frac{\tau_3^2}{\theta_1},
	\qquad
	\theta_1 =\rho\tau_1\frac{c_s^2}{3}(\det\A)^{-5/3},
	\qquad
	\tau_1 =\frac{6\mu}{\rho c_s^2},
	\label{eq:relaxation_eta}
\end{equation}
and
\begin{equation}
	\theta_2 = 	\tau_2\frac{c_h^2}{T},
	\qquad
	\tau_2 = \frac{\kappa}{c_h^2}.
	\label{eq:relaxation_theta2}
\end{equation}

For the present formulation, the entropy production associated with the
relaxation processes is explicitly given by
\begin{equation}
	\frac{\den_{J_i}\den_{J_i}}	{\theta_2 T} 
	+ \frac{\den_{{D_{a}}^i}\den_{{D_{a}}^i}}{\eta T}
	\geq 0,
	\label{eq:entropy_production_relax}
\end{equation}
which represents the second law of thermodynamics.

The relaxation source term of \eqref{eq:D3} can be written, with \eqref{eq:relaxation_eta}, as
\begin{equation}
	\frac{\den_{{A^a}_{i}}}{\tau_3}-\frac{\den_{{D_{a}}^i}}{\eta}
	= -\frac{1}{\eta}\left( \den_{{D_{a}}^i} - \frac{\tau_3}{\theta_1}\,\den_{{A^a}_{i}} \right).
	\label{eq:D_relaxation}
\end{equation}
For small $\eta$ the field $\D$ therefore relaxes to the quasi-equilibrium $\den_{{D_{a}}^i} = \frac{\tau_3}{\theta_1}\den_{{A^a}_{i}}$, and inserting it into \eqref{eq:A3} gives the strain relaxation source term $-\den_{{A^a}_k}/\theta_1$ of the original GPR model \cite{HPR2016,DPRZ2016}. If, in addition, $\tau_3$ is small, then $\D\approx0$ and $\B\approx0$, and system \eqref{eq:GPR3} reduces to the base GPR model, whose stiff relaxation limit $\tau_1, \tau_2 \to 0$ is given by the compressible Navier-Stokes-Fourier equations with the shear viscosity $\mu$ and the heat conductivity $\kappa$ of \eqref{eq:relaxation_eta} and \eqref{eq:relaxation_theta2} \cite{DPRZ2016}.

\subsubsection{Vanishing viscosity regularization}\label{sec:art.visc}

As in \cite{HTCGPR,busto2024new,abgrall2023simple,Thomann2023}, every equation of \eqref{eq:GPR3} contains the parabolic vanishing viscosity term
\begin{equation}
	\mathbf{g} = -\frac{\partial}{\partial x^m}
	\left(
	\xi\frac{\partial \Q}{\partial x^m}
	\right),
	\label{eq:artificial_viscosity_general}
\end{equation}
with a scalar coefficient $\xi\geq 0$, which is not related to the physical dissipation of the model, since the latter stems from the relaxation source terms. The coefficient $\xi$ is either a constant or it is chosen in the spirit of the Rusanov flux as
\begin{equation}
	\xi = \frac{1}{2}s_{\max}\Delta x,
	\label{eq:artificial_viscosity}
\end{equation}
with the characteristic mesh spacing $\Delta x$ and the maximum signal speed $s_{\max}$ of the system, see Section~\ref{sec:equilibrium}, so that the regularization vanishes under mesh refinement. The dot product of \eqref{eq:artificial_viscosity_general} with the thermodynamic  dual variables $\den_\Q$ gives
\begin{equation}
	-\den_\Q \cdot \frac{\partial}{\partial x^m}\left(\xi\frac{\partial \Q}{\partial x^m}\right)
	= -\frac{\partial}{\partial x^m}\left(\xi\frac{\partial \den}{\partial x^m}\right)
	+ \xi \, \frac{\partial \Q}{\partial x^m} \cdot \left(\nabla^2_{\Q}\den\right) \frac{\partial \Q}{\partial x^m},
	\label{eq:artificial_viscosity_energy}
\end{equation}
hence the regularized system satisfies the energy conservation law \eqref{eq:energy}, with the diffusive energy flux $-\xi \, \partial \den / \partial x^j$, if the entropy equation \eqref{eq:entropy3} contains the entropy production term
\begin{equation}
	\Pi = \frac{\xi}{T}\frac{\partial \Q}{\partial x^m} \cdot \left(\nabla^2_{\Q}\den\right) \frac{\partial \Q}{\partial x^m}.
	\label{eq:Pi_av}
\end{equation}
For a positive temperature, $T>0$, and a convex total energy density $\den(\Q)$, i.e. a positive semidefinite Hessian $\nabla^2_{\Q}\den$, one has $\Pi \geq 0$. The conditions under which the energy potential \eqref{eq:total_energy} is convex at the equilibrium state, and the fact that it is not convex in a whole neighbourhood of this state, are discussed in Section~\ref{sec:equilibrium}.
In the limit $\xi \to 0$ the regularized system tends to the underlying first order hyperbolic SHTC model. The model therefore contains four different mechanisms: the hyperbolic part describes the reversible macroscopic dynamics, the relaxation terms with the parameter $\tau_3$ the reversible energy exchange between the scales (dispersion), the other relaxation terms the irreversible processes (viscosity and heat conduction), while the coefficient $\xi$ controls the artificial parabolic regularization of the governing equations and the associated entropy production which are necessary to capture shock waves properly.

\subsection{Equilibrium state, characteristic speeds and convexity}\label{sec:equilibrium}

The characteristic structure of the model is described at the equilibrium state
\begin{equation}
	\vv=0,	\qquad \A=\mathbf{I}, \qquad \J=0, \qquad \B=0, \qquad \D=0.
	\label{eq:rest_state}
\end{equation}
In the $x$ direction the eigenvalues of system \eqref{eq:GPR3} at this state include the shear wave speeds
\begin{equation}
	\lambda=\pm c_s,
	\label{eq:shear_speeds}
\end{equation}
the characteristic speeds associated with the torsion fields
\begin{equation}
	\lambda=\pm\frac{1}{\sqrt{\epsilon_0\mu_0}},
	\qquad
	\lambda=-\frac{c_{sp}}{2}\pm\frac{1}{\sqrt{\epsilon_0\mu_0}},
	\label{eq:torsional_speeds}
\end{equation}
and the speeds of the coupled acoustic and thermal waves
\begin{equation}
	\lambda	= \pm\frac{1}{\sqrt{2}}	\sqrt{C\pm\sqrt{C^2	- 4\frac{c_h^2T}{c_v}\left(\frac{4}{3}c_s^2 + c_v(\gamma-1)T\right)}},
	\label{eq:eigvals}
\end{equation}
where
\begin{equation}
	C = \frac{4}{3}c_s^2 + c_{ac}^2 + \frac{c_h^2T}{c_v}, \qquad c_{ac}^2= \gamma\rho^{\gamma-1}\exp\left(\frac{S}{c_v}\right).
	\label{eq:eigvals_C}
\end{equation}
In the numerical scheme, the maximum signal speed $s_{\max}$ in a given direction $\mathbf{n}$, which enters the numerical viscosity \eqref{eq:artificial_viscosity} and the time step, is computed in every cell as the largest absolute value of the speeds \eqref{eq:shear_speeds}--\eqref{eq:eigvals}, shifted by the normal velocity $\vv\cdot\mathbf{n}$ and evaluated with the local values of $\rho$, $S$ and $T$, where the speeds $-\frac{c_{sp}}{2}\pm\frac{1}{\sqrt{\epsilon_0\mu_0}}$ are bounded in absolute value by $\frac{c_{sp}}{2}+\frac{1}{\sqrt{\epsilon_0\mu_0}}$.

The thermodynamic compatibility of the numerical scheme of Section~\ref{sec:semidisc} relies on the convexity of $\den$. At the equilibrium state \eqref{eq:rest_state} all mixed second derivatives of $\den$ between $(\D,\B)$ and the other state variables vanish, since they are proportional to $\M$, $\D$ or $\B$, and the second derivatives of the term $-\frac{1}{\rho}\sum_a \det(\M,\D_a,\B^a)$ of \eqref{eq:torsional_energy} with respect to $\D$ and $\B$ vanish as well, since $\M=0$. The only coupling between $\D$ and $\B$ in the Hessian therefore stems from the last term of \eqref{eq:torsional_energy}, which can be written as $-\frac{c_{sp}}{2}\sum_a \A^a \cdot \left( \D_a \times \B^a \right)$, with $\A^a$ the vector of the components ${A^a}_k$. For every $a$, the block of the Hessian with respect to $\D_a$ and $\B^a$ reads
\begin{equation}
	\left( \begin{array}{cc}
		\epsilon_0^{-1}\,\mathbf{I} & -\frac{c_{sp}}{2}\,\mathbf{K}_a \\[1mm]
		-\frac{c_{sp}}{2}\,\mathbf{K}_a^T & \mu_0^{-1}\,\mathbf{I}
	\end{array} \right),
	\qquad
	\left( \mathbf{K}_a \right)_{ij} = \varepsilon^{kij} {A^a}_k,
	\label{eq:hessian_DB}
\end{equation}
where $\mathbf{K}_a$ is the cross product matrix of $\A^a$. At $\A=\mathbf{I}$ the vector $\A^a$ is a unit vector, the singular values of $\mathbf{K}_a$ are $1$, $1$ and $0$, and the remaining blocks of the Hessian are positive semidefinite. The Hessian of $\den$ is therefore positive semidefinite at the equilibrium state \eqref{eq:rest_state} if and only if
\begin{equation}
	\frac{c_{sp}}{2} \leq \frac{1}{\sqrt{\epsilon_0\mu_0}},
	\label{eq:convexity}
\end{equation}
i.e. if and only if the torsional speed $-\frac{c_{sp}}{2}+\frac{1}{\sqrt{\epsilon_0\mu_0}}$ in \eqref{eq:torsional_speeds} is not negative.

The condition \eqref{eq:convexity} concerns the equilibrium state only. For $\B=\D=0$, the energy \eqref{eq:total_energy} is invariant under rotations $\A\to\mathbf{R}\A$ of the distortion field. It is not convex in any neighbourhood of $\A=\mathbf{I}$, since the shear energy $\rho\frac{c_s^2}{4}\|\mathring{\G}\|^2$ vanishes for $\A=\mathbf{I}$ and for every rotation $\A=\mathbf{R}$, while it equals $\rho c_s^2\sin^4(\varphi/2)/6>0$ for the mean value $\A=\frac{1}{2}(\mathbf{I}+\mathbf{R})$, where $\varphi$ is the angle of the rotation $\mathbf{R}$. The convexity of $\den$ assumed in the cell entropy inequality of Section~\ref{sec:semidisc} (Theorem~\ref{thm:entropy}) therefore does not hold in general for the energy potential of this paper, while the total energy conservation (Theorem~\ref{thm:energy}) does not require it.

\section{Numerical discretization}\label{sec:semidisc}

\subsection{HTC scheme in one space dimension}

For the sake of clarity we first present the scheme in one space dimension, with $x=x^1$, before extending it to the multidimensional case. In one space dimension, system \eqref{eq:GPR3} can be written as
\begin{equation}
	\frac{\partial \Q}{\partial t} + \frac{\partial \flux(\Q)}{\partial x}+ \Nflux(\Q)\frac{\partial \Q}{\partial x} - \frac{\partial}{\partial x}\left(\xi\frac{\partial \Q}{\partial x}\right)= \Source(\Q) + \P,
	\label{eq:PDEoned}
\end{equation}
with the physical flux $\flux$, the matrix $\Nflux$ of the nonconservative products, the vector $\Source$ of all algebraic relaxation source terms, reversible and irreversible, and the vector $\P = (0,0,\Pi,0,0,0,0)^T$, which contains the entropy production \eqref{eq:Pi_av} of the vanishing viscosity in the entropy equation. Since the energy conservation law \eqref{eq:energy} is the sum of all equations of \eqref{eq:GPR3} multiplied by their dual variables, the source terms satisfy
\begin{equation}
	\dual\cdot\Source(\Q) = 0, \qquad \dual = \partial_\Q\den,
	\label{eq:sourcecomp}
\end{equation}
pointwise, as can be checked directly in \eqref{eq:GPR3}: the reversible terms with $\tau_3$ in \eqref{eq:A3} and \eqref{eq:D3} cancel each other, while the irreversible terms in \eqref{eq:j3} and \eqref{eq:D3} cancel with the corresponding entropy production terms in \eqref{eq:entropy3}, multiplied by $T$.

With the control volumes $\Omega^\ell = [x^{\ell-\half},x^{\ell+\half}]$ of size $\Delta x = x^{\ell+\half}-x^{\ell-\half}$ and the cell averages $\Q^\ell(t)$, the semi-discrete finite volume scheme for \eqref{eq:PDEoned} reads
\begin{equation}
	\frac{d \Q^\ell}{dt}+ \frac{\numf^{\ell+\half}-\numf^{\ell-\half}}{\Delta x}+\frac{\numnonf^{\ell+\half}+\numnonf^{\ell-\half}}{\Delta x}-\frac{\numpar^{\ell+\half}-\numpar^{\ell-\half}}{\Delta x}=\P^\ell+\Source(\Q^\ell),
	\label{eq:semidiscrete}
\end{equation}
with the numerical flux $\numf$, the fluctuations $\numnonf$ of the nonconservative products, the numerical dissipative flux $\numpar$ and the discrete entropy production $\P^\ell = (0,0,\Pi^\ell, 0, 0, 0, 0)^T$. In order to obtain a discrete total energy conservation law as a consequence of \eqref{eq:semidiscrete}, we proceed as at the continuous level and compute the dot product of the discrete dual variables $\dual^\ell=\partial_\Q\den(\Q^\ell)$ with \eqref{eq:semidiscrete}. With \eqref{eq:sourcecomp} we obtain for the total energy density $\den^\ell = \den(\Q^\ell)$
\begin{equation}
	\frac{d\den^\ell}{dt} = -\dual^\ell\cdot\frac{\numf^{\ell+\half}-\numf^{\ell-\half}+\numnonf^{\ell+\half}+\numnonf^{\ell-\half}}{\Delta x} + \dual^\ell\cdot\left(\frac{\numpar^{\ell+\half}-\numpar^{\ell-\half}}{\Delta x} + \P^\ell\right),
	\label{eq:HTCprop}
\end{equation}
and we now choose the numerical fluxes so that both terms on the right hand side become differences of numerical energy fluxes.

\paragraph{Conservative fluxes and nonconservative products}
Adding and subtracting the physical flux $\flux(\Q^\ell)$, we introduce the energy fluctuations
\begin{equation}
	\R_{-}^{\ell+\half}= \dual^\ell\cdot\left(\numf^{\ell+\half}-\flux(\Q^\ell)+\numnonf^{\ell+\half}\right), \qquad
	\R_{+}^{\ell-\half}= \dual^\ell\cdot\left(\flux(\Q^\ell)-\numf^{\ell-\half}+\numnonf^{\ell-\half}\right),
	\label{eq:fluxcom}
\end{equation}
so that the first term on the right hand side of \eqref{eq:HTCprop} equals $-(\R_{-}^{\ell+\half}+\R_{+}^{\ell-\half})/\Delta x$. The fluctuations can be written as $\R_{-}^{\ell+\half} = F^{\ell+\half}-F(\Q^\ell)$ and $\R_{+}^{\ell+\half} = F(\Q^{\ell+1})-F^{\ell+\half}$ with a numerical energy flux $F^{\ell+\half}$ that is the same when seen from the cells $\ell$ and $\ell+1$, if and only if
\begin{equation}
	\R_{+}^{\ell+\half} + \R_{-}^{\ell+\half} = F(\Q^{\ell+1})-F(\Q^\ell),
	\label{eq:flucprop}
\end{equation}
where $F(\Q)$ is the non-dissipative total energy flux of \eqref{eq:energy} in the $x$ direction. Following the general framework of Abgrall \cite{Abgrall2018} and its application to SHTC systems in \cite{abgrall2023simple,busto2024new,Thomann2023}, condition \eqref{eq:flucprop} is imposed by correcting the central flux with a multiple of the jump of the dual variables,
\begin{equation}
	\numf^{\ell+\half} = \tilde{\numf}^{\ell+\half}-\alpha^{\ell+\half}\left(\dual^{\ell+1}-\dual^\ell\right), \qquad
	\tilde{\numf}^{\ell+\half} = \half\left(\flux(\Q^\ell)+\flux(\Q^{\ell+1})\right).
	\label{eq:numflux}
\end{equation}
Inserting \eqref{eq:numflux} into \eqref{eq:flucprop} yields the scalar correction factor
\begin{eqnarray}
	\alpha^{\ell+\half} &=& \frac{1}{\Vert\dual^{\ell+1}-\dual^\ell\Vert^2} \Big[ F(\Q^{\ell+1})-F(\Q^\ell)+ \tilde{\numf}^{\ell+\half}\cdot\left(\dual^{\ell+1}-\dual^\ell\right) \nonumber \\
	&& \qquad -\left(\dual^{\ell+1}\cdot\flux(\Q^{\ell+1})-\dual^\ell\cdot\flux(\Q^\ell)\right) - \left(\dual^{\ell}+\dual^{\ell+1}\right)\cdot\numnonf^{\ell+\half} \Big].
	\label{eq:alpha}
\end{eqnarray}
For equal states, both sides of \eqref{eq:flucprop} vanish. If distinct states have equal dual variables, we assume that \eqref{eq:flucprop} holds. In either case we set $\alpha^{\ell+\half}=0$. The nonconservative products are discretized with a path-conservative scheme \cite{Castro2006,Pares2006} based on the straight segment path in the conservative variables and on the midpoint rule,
\begin{equation}
	\numnonf^{\ell+\half}= \half\Nflux\left(\bar{\Q}^{\ell+\half}\right)\left(\Q^{\ell+1}-\Q^\ell\right), \qquad \bar{\Q}^{\ell+\half} = \half\left(\Q^{\ell+1}+\Q^\ell\right),
	\label{eq:numnonf}
\end{equation}
i.e. each of the two cells adjacent to the interface receives one half of the fluctuation.

\paragraph{Dissipative fluxes and entropy production}
The numerical dissipative flux is
\begin{equation}
	\numpar^{\ell+\half}=\xi^{\ell+\half}\frac{\Q^{\ell+1}-\Q^\ell}{\Delta x }=\xi^{\ell+\half}\frac{\Delta\Q^{\ell+\half}}{\Delta x },
	\label{eq:dissG}
\end{equation}
with a constant coefficient $\xi^{\ell+\half} = \xi$ or with $\xi^{\ell+\half}=\half\Delta x \, s_{\max}^{\ell+\half}$, where $s_{\max}^{\ell+\half}$ is the maximum signal speed at the interface, see \eqref{eq:artificial_viscosity}. Writing $\dual^\ell = \half(\dual^\ell+\dual^{\ell+1}) - \half \Delta\dual^{\ell+\half}$ in the term of the right interface and $\dual^\ell = \half(\dual^{\ell-1}+\dual^\ell) + \half \Delta\dual^{\ell-\half}$ in the term of the left interface, with $\Delta\dual^{\ell+\half} = \dual^{\ell+1}-\dual^\ell$, gives
\begin{eqnarray}
	\dual^\ell\cdot\frac{\numpar^{\ell+\half}-\numpar^{\ell-\half}}{\Delta x} &=& \frac{1}{\Delta x}\left(\xi^{\ell+\half}\frac{\Delta\tilde{\den}^{\ell+\half}}{\Delta x}-\xi^{\ell-\half}\frac{\Delta\tilde{\den}^{\ell-\half}}{\Delta x}\right) \nonumber \\
	&& - \frac{1}{2\Delta x^2}\left( \xi^{\ell+\half}\Delta\dual^{\ell+\half}\cdot\Delta\Q^{\ell+\half} + \xi^{\ell-\half}\Delta\dual^{\ell-\half}\cdot\Delta\Q^{\ell-\half} \right),
	\label{eq:pdotdiffusive}
\end{eqnarray}
where
\begin{equation}
	\Delta\tilde{\den}^{\ell+\half} = \half\left(\dual^\ell+\dual^{\ell+1}\right)\cdot\Delta\Q^{\ell+\half}
	\label{eq:trapezoidal}
\end{equation}
is the approximation of the jump of the total energy density
\begin{equation}
	\Delta\den^{\ell+\half} = \den^{\ell+1}-\den^\ell = \int_{\Q^\ell}^{\Q^{\ell+1}} \partial_\Q\den \cdot d\Q
\end{equation}
obtained with the trapezoidal rule along the straight segment path. The production term is now defined so that it compensates the second line of \eqref{eq:pdotdiffusive}, i.e.
\begin{equation}
	\dual^\ell\cdot\P^\ell = T^\ell\Pi^\ell = \frac{1}{2\Delta x^2}\left( \xi^{\ell+\half}\Delta\dual^{\ell+\half}\cdot\Delta\Q^{\ell+\half} + \xi^{\ell-\half}\Delta\dual^{\ell-\half}\cdot\Delta\Q^{\ell-\half} \right).
	\label{eq:production1d}
\end{equation}
If $\den$ is convex, its gradient $\dual = \partial_\Q \den$ is monotone, i.e. $\Delta\dual^{\ell+\half}\cdot\Delta\Q^{\ell+\half} \geq 0$, hence $\Pi^\ell\geq 0$ for $T^\ell>0$. Independently of the convexity,
\begin{equation}
	\dual^\ell\cdot\left(\frac{\numpar^{\ell+\half}-\numpar^{\ell-\half}}{\Delta x} + \P^\ell\right) = \frac{1}{\Delta x}\left(\xi^{\ell+\half}\frac{\Delta\tilde{\den}^{\ell+\half}}{\Delta x}-\xi^{\ell-\half}\frac{\Delta\tilde{\den}^{\ell-\half}}{\Delta x}\right).
	\label{eq:pdotdiffusive2}
\end{equation}

\paragraph{Semi-discrete energy conservation}
Inserting \eqref{eq:fluxcom}, \eqref{eq:flucprop} and \eqref{eq:pdotdiffusive2} into \eqref{eq:HTCprop} yields the semi-discrete total energy conservation law
\begin{equation}
	\frac{d\den^\ell}{dt} + \frac{F_d^{\ell+\half}-F_d^{\ell-\half}}{\Delta x} = 0, \qquad
	F_d^{\ell+\half} = F^{\ell+\half} - \xi^{\ell+\half}\frac{\Delta\tilde{\den}^{\ell+\half}}{\Delta x},
	\label{eq:HTCprop3}
\end{equation}
which is a conservative discretization of \eqref{eq:energy} with the numerical energy flux $F_d^{\ell+\half}$, which contains the convective and the dissipative contributions. Since $F_d^{\ell+\half}$ is unique at every interface, summation over all cells gives the telescopic sum
\begin{equation}
	\sum_\ell \Delta x \frac{d\den^\ell}{dt} = -\sum_\ell \left(F_d^{\ell+\half}-F_d^{\ell-\half}\right)=0
	\label{eq:HTCprop2}
\end{equation}
for periodic boundary conditions or for vanishing energy fluxes at the boundary. The entropy equation of \eqref{eq:semidiscrete} contains the non-negative production $\Pi^\ell$ and the non-negative relaxation production terms of $\Source$, so that the scheme also satisfies a cell entropy inequality, see Theorem~\ref{thm:entropy} below for the multidimensional case.

\subsection{HTC scheme in multiple space dimensions}

The one-dimensional scheme is applied along the normal direction of every face of a multidimensional mesh. The computational domain $\Omega\subset\mathbb{R}^d$ is covered by control volumes $\Omega^\ell$, which in this paper are uniform Cartesian cells, with barycentres $\mathbf{x}^\ell$. The set of neighbours $\Omega^r$ of $\Omega^\ell$ is denoted by $\mathcal{N}_\ell$, the common face of $\Omega^\ell$ and $\Omega^r$ by $\partial\Omega^{\ell r}$, its area by $|\partial\Omega^{\ell r}|$ and its unit normal vector, which points from $\Omega^\ell$ to $\Omega^r$, by $\mathbf{n}^{\ell r}$, so that $\mathbf{n}^{r\ell}=-\mathbf{n}^{\ell r}$. With the physical flux $\flux_k$ and the matrix $\Nflux_k$ of the nonconservative products in the $k$-th direction, the semi-discrete scheme reads
\begin{equation}
	\frac{d\Q^\ell}{dt} = -\frac{1}{|\Omega^\ell|} \sum_{\Omega^r\in\mathcal{N}_\ell} |\partial\Omega^{\ell r}| \left( \numf^{\ell r} + \numnonf^{\ell r} - \numpar^{\ell r} - \P^{\ell r} \right) + \Source(\Q^\ell),
	\label{eq:multidimensional-complete-scheme}
\end{equation}
with the numerical flux, the fluctuation, the dissipative flux and the production term
\begin{eqnarray}
	\numf^{\ell r} &=& \tilde{\numf}^{\ell r} -\alpha^{\ell r}\left(\dual^r-\dual^\ell\right), \qquad
	\tilde{\numf}^{\ell r} = \frac{1}{2}\left( \flux_k(\Q^\ell) + \flux_k(\Q^r) \right) n_k^{\ell r},
	\label{eq:multidimensional-abgrall-flux} \label{eq:multidimensional-central-flux} \\
	\numnonf^{\ell r} &=& \frac{1}{2}\Nflux_k\left(\bar{\Q}^{\ell r}\right)\left(\Q^r-\Q^\ell\right)n_k^{\ell r},
	\qquad
	\bar{\Q}^{\ell r} = \frac{1}{2}\left(\Q^\ell+\Q^r\right),
	\label{eq:multidimensional-nonconservative} \\
	\numpar^{\ell r} &=& \xi^{\ell r}	\frac{\Q^r-\Q^\ell}{\delta^{\ell r}},
	\qquad
	\delta^{\ell r}	= \|\mathbf{x}^r-\mathbf{x}^\ell\|,
	\label{eq:multidimensional-diffusive-flux} \\
	\P^{\ell r} &=& \left(0,0,\Pi^{\ell r},0,0,0,0\right)^T, \qquad
	\Pi^{\ell r} = \frac{\xi^{\ell r}}{2\,T^{\ell}} \, \frac{\left(\dual^r-\dual^\ell\right)\cdot\left(\Q^r-\Q^\ell\right)}{\delta^{\ell r}},
	\label{eq:multidimensional-production}
\end{eqnarray}
where summation over the repeated index $k$ is understood, $\dual^\ell=\partial_\Q\den(\Q^\ell)$ and $\xi^{\ell r}$ is the numerical viscosity at the face. The numerical flux is antisymmetric, $\numf^{r\ell} = -\numf^{\ell r}$, while the fluctuation is symmetric, $\numnonf^{r\ell} = \numnonf^{\ell r}$, so that the condition that replaces \eqref{eq:flucprop} reads
\begin{equation}
	\dual^\ell\cdot\left( \numf^{\ell r} - \flux_k(\Q^\ell)n_k^{\ell r} + \numnonf^{\ell r} \right)
	+ \dual^r\cdot\left( \flux_k(\Q^r)n_k^{\ell r} - \numf^{\ell r} + \numnonf^{\ell r} \right)
	= \left(F_k(\Q^r)-F_k(\Q^\ell)\right)n_k^{\ell r},
	\label{eq:multidimensional-compatibility}
\end{equation}
with the total energy flux $F_k$ of \eqref{eq:energy} in the $k$-th direction, without the dissipative terms. As in one space dimension, \eqref{eq:multidimensional-compatibility} yields the correction factor
\begin{eqnarray}
	\alpha^{\ell r} &=& \frac{1}{\|\dual^r-\dual^\ell\|^2} \Big[
	\left(F_k(\Q^r)-F_k(\Q^\ell)\right)n_k^{\ell r}
	+\tilde{\numf}^{\ell r} \cdot\left(\dual^r-\dual^\ell\right) \nonumber \\
	&& \qquad -\left(\dual^r\cdot\flux_k(\Q^r)-\dual^\ell\cdot\flux_k(\Q^\ell)\right)n_k^{\ell r}
	-\left(\dual^\ell+\dual^r\right)\cdot\numnonf^{\ell r} \Big],
	\label{eq:multidimensional-alpha}
\end{eqnarray}
with $\alpha^{\ell r}=0$ if $\dual^r=\dual^\ell$. The production term \eqref{eq:multidimensional-production} is the multidimensional counterpart of \eqref{eq:production1d}: on a Cartesian mesh the factor $|\partial\Omega^{\ell r}|/|\Omega^\ell|$ in \eqref{eq:multidimensional-complete-scheme} equals $1/\Delta x$, so that $\Pi^{\ell r}$ contains $\delta^{\ell r}$ only once, and the temperature $T^\ell$ of the cell is required for the compatibility with the energy equation, see the proof of Theorem~\ref{thm:energy}. Finally, the algebraic source terms satisfy the compatibility condition
\begin{equation}
	\dual^\ell\cdot\Source(\Q^\ell)=0
	\label{eq:multidimensional-source-compatibility}
\end{equation}
pointwise by \eqref{eq:sourcecomp}. We now show that the scheme \eqref{eq:multidimensional-complete-scheme}--\eqref{eq:multidimensional-alpha} satisfies a cell entropy inequality and a total energy conservation law.

\begin{theorem}[Cell entropy inequality]
	\label{thm:entropy}
	Assume a positive temperature $T^\ell>0$ in all cells, a convex total energy density $\den$, $\xi^{\ell r}\geq 0$ and $\theta_2>0$, $\eta>0$. Then the semi-discrete scheme \eqref{eq:multidimensional-complete-scheme} satisfies the cell entropy inequality
	\begin{equation}
		\frac{d (\rho S)^\ell}{dt} + \frac{1}{|\Omega^\ell|} \sum_{\Omega^r\in\mathcal{N}_\ell} |\partial\Omega^{\ell r}| \left( \numf_{\rho S}^{\ell r} - \numpar_{\rho S}^{\ell r} \right) \geq 0,
		\label{eq:cell_entropy}
	\end{equation}
	where $\numf_{\rho S}^{\ell r}$ and $\numpar_{\rho S}^{\ell r}$ denote the components of $\numf^{\ell r}$ and $\numpar^{\ell r}$ that belong to the entropy equation.
\end{theorem}
\begin{proof}
	The entropy equation \eqref{eq:entropy3} contains no nonconservative products, hence the entropy component of $\numnonf^{\ell r}$ vanishes and the entropy component of \eqref{eq:multidimensional-complete-scheme} reads
	\begin{equation}
		\frac{d (\rho S)^\ell}{dt} + \frac{1}{|\Omega^\ell|} \sum_{\Omega^r\in\mathcal{N}_\ell} |\partial\Omega^{\ell r}| \left( \numf_{\rho S}^{\ell r} - \numpar_{\rho S}^{\ell r} \right) = \frac{1}{|\Omega^\ell|} \sum_{\Omega^r\in\mathcal{N}_\ell} |\partial\Omega^{\ell r}| \, \Pi^{\ell r} + \frac{\den_{J_i}\den_{J_i}}{\theta_2 T^\ell} + \frac{\den_{{D_{a}}^i}\den_{{D_{a}}^i}}{\eta T^\ell},
	\end{equation}
	where the last two terms are evaluated with $\Q^\ell$ and are non-negative. Since $\den$ is convex, its gradient is monotone, $\left(\dual^r-\dual^\ell\right)\cdot\left(\Q^r-\Q^\ell\right)\geq 0$, hence $\Pi^{\ell r}\geq 0$ by \eqref{eq:multidimensional-production}, which proves \eqref{eq:cell_entropy}.
\end{proof}

\begin{theorem}[Total energy conservation]
	\label{thm:energy}
	Assume that the compatibility condition \eqref{eq:multidimensional-compatibility} holds on every face where $\dual^\ell=\dual^r$. Then the semi-discrete scheme \eqref{eq:multidimensional-complete-scheme} with \eqref{eq:multidimensional-abgrall-flux}--\eqref{eq:multidimensional-alpha} satisfies the total energy conservation law
	\begin{equation}
		\frac{d\den^\ell}{dt} = -\frac{1}{|\Omega^\ell|} \sum_{\Omega^r\in\mathcal{N}_\ell} |\partial\Omega^{\ell r}| \left( \mathcal{H}^{\ell r} - \numpar_{\den}^{\ell r} \right),
		\label{eq:energy_semidiscrete}
	\end{equation}
	with the numerical energy fluxes
	\begin{equation}
		\mathcal{H}^{\ell r} = F_k(\Q^\ell)n_k^{\ell r} + \dual^\ell\cdot\left( \numf^{\ell r} - \flux_k(\Q^\ell)n_k^{\ell r} + \numnonf^{\ell r} \right), \qquad
		\numpar_{\den}^{\ell r} = \frac{\xi^{\ell r}}{\delta^{\ell r}} \, \half\left(\dual^\ell+\dual^r\right)\cdot\left(\Q^r-\Q^\ell\right),
		\label{eq:energy_fluxes}
	\end{equation}
	which satisfy $\mathcal{H}^{r\ell} = -\mathcal{H}^{\ell r}$ and $\numpar_{\den}^{r\ell} = -\numpar_{\den}^{\ell r}$. Under periodic boundary conditions, the semi-discrete scheme is therefore nonlinearly stable in the sense that it conserves the total energy $\sum_\ell |\Omega^\ell|\,\den^\ell$.
\end{theorem}
\begin{proof}
	The dot product of $\dual^\ell$ with the left hand side of \eqref{eq:multidimensional-complete-scheme} is $d\den^\ell/dt$, while $\dual^\ell\cdot\Source(\Q^\ell)=0$ by \eqref{eq:multidimensional-source-compatibility}. Since $\sum_{r} |\partial\Omega^{\ell r}| \, \mathbf{n}^{\ell r} = 0$ for every cell, the terms $\dual^\ell\cdot\flux_k(\Q^\ell)n_k^{\ell r}$ and $F_k(\Q^\ell)n_k^{\ell r}$ vanish after summation over the faces of $\Omega^\ell$, hence
	\begin{equation}
		\sum_{\Omega^r\in\mathcal{N}_\ell} |\partial\Omega^{\ell r}| \, \dual^\ell\cdot\left( \numf^{\ell r} + \numnonf^{\ell r} \right) = \sum_{\Omega^r\in\mathcal{N}_\ell} |\partial\Omega^{\ell r}| \, \mathcal{H}^{\ell r}.
	\end{equation}
	With $\numf^{r\ell} = -\numf^{\ell r}$, $\numnonf^{r\ell} = \numnonf^{\ell r}$ and $\mathbf{n}^{r\ell}=-\mathbf{n}^{\ell r}$ one has $\mathcal{H}^{\ell r}+\mathcal{H}^{r\ell} = F_k(\Q^\ell)n_k^{\ell r} - F_k(\Q^r)n_k^{\ell r} + \dual^\ell\cdot\left( \numf^{\ell r} - \flux_k(\Q^\ell)n_k^{\ell r} + \numnonf^{\ell r} \right) + \dual^r\cdot\left( \flux_k(\Q^r)n_k^{\ell r} - \numf^{\ell r} + \numnonf^{\ell r} \right)$, which vanishes by \eqref{eq:multidimensional-compatibility}. For the dissipative terms, writing $\dual^\ell = \half(\dual^\ell+\dual^r) - \half(\dual^r-\dual^\ell)$ and using \eqref{eq:multidimensional-production} together with $\dual^\ell\cdot\P^{\ell r} = T^\ell\Pi^{\ell r}$ gives
	\begin{eqnarray}
		\dual^\ell\cdot\left(\numpar^{\ell r}+\P^{\ell r}\right) &=& \frac{\xi^{\ell r}}{\delta^{\ell r}} \, \half\left(\dual^\ell+\dual^r\right)\cdot\left(\Q^r-\Q^\ell\right) - \frac{\xi^{\ell r}}{2\delta^{\ell r}} \left(\dual^r-\dual^\ell\right)\cdot\left(\Q^r-\Q^\ell\right) + T^\ell\Pi^{\ell r} \nonumber \\
		&=& \numpar_{\den}^{\ell r},
		\label{eq:energy_dissipative}
	\end{eqnarray}
	which is antisymmetric in $\ell$ and $r$. This proves \eqref{eq:energy_semidiscrete}. Summation of \eqref{eq:energy_semidiscrete}, multiplied by $|\Omega^\ell|$, over all cells finally gives
	\begin{equation}
		\sum_\ell |\Omega^\ell| \frac{d\den^\ell}{dt} = -\sum_{\partial\Omega^{\ell r}} |\partial\Omega^{\ell r}| \left( \mathcal{H}^{\ell r} + \mathcal{H}^{r\ell} - \numpar_{\den}^{\ell r} - \numpar_{\den}^{r\ell} \right) = 0,
	\end{equation}
	where the last sum runs over all faces of the periodic mesh.
\end{proof}

For a constant numerical viscosity $\xi$ the scheme is a central discretization of the regularized system \eqref{eq:GPR3} and therefore at most second order accurate on uniform Cartesian meshes, while for $\xi^{\ell r}$ chosen according to \eqref{eq:artificial_viscosity} it is first order accurate. The above results hold at the semi-discrete level. With the Runge-Kutta and IMEX schemes of the following section the total energy is conserved only up to time discretization errors, see \cite{HTCGPR} for a quantitative study of these errors. Since the energy potential of this paper is not convex in a whole neighbourhood of the equilibrium state, see Section~\ref{sec:equilibrium}, the production $\Pi^{\ell r}$ of \eqref{eq:multidimensional-production} can be negative at some faces. In our implementation $\Pi^{\ell r}$ is set to zero at such faces, which preserves the cell entropy inequality \eqref{eq:cell_entropy} but violates the energy balance \eqref{eq:energy_semidiscrete} by the amount of the neglected negative production. In the Riemann problem RP5 of Section~\ref{sec:RP}, the total energy remains constant up to round-off errors, so that this modification has no measurable effect there.

\subsection{Time discretization}

The semi-discrete scheme \eqref{eq:multidimensional-complete-scheme} is a system of ordinary differential equations of the form
\begin{equation}
	\frac{d\Q}{dt} = \mathcal{L}_h(\Q) + \Source(\Q),
	\label{eq:imex_split}
\end{equation}
where the operator $\mathcal{L}_h$ contains the numerical fluxes, the fluctuations, the dissipative fluxes and the production terms, and $\Source$ the algebraic relaxation source terms. The time scales of the source terms are given by $\tau_3$, $\theta_2$ and $\eta$, which can be much smaller than the time step allowed by the explicit discretization of $\mathcal{L}_h$, in particular in the Navier-Stokes limit, in which the fast relaxation of $\D$ and $\J$ produces the viscous stress and the heat flux, see Section~\ref{sec:goveq}.

If all relaxation times are large compared to the time step, both terms of \eqref{eq:imex_split} are integrated explicitly with the seventh order Runge-Kutta method of Butcher \cite{butcher} with nine stages, whose Butcher tableau is
\begin{equation}
	\label{eq:RK7_butcher}
	\begin{array}{c|ccccccccc}
		0
		&
		0 & 0 & 0 & 0 & 0 & 0 & 0 & 0 & 0
		\\[1mm]
		\frac{1}{6}
		&
		\frac{1}{6} & 0 & 0 & 0 & 0 & 0 & 0 & 0 & 0
		\\[1mm]
		\frac{1}{3}
		&
		0 & \frac{1}{3} & 0 & 0 & 0 & 0 & 0 & 0 & 0
		\\[1mm]
		\frac{1}{2}
		&
		\frac{1}{8} & 0 & \frac{3}{8} & 0 & 0 & 0 & 0 & 0 & 0
		\\[1mm]
		\frac{2}{11}
		&
		\frac{148}{1331} & 0 & \frac{150}{1331}
		& -\frac{56}{1331} & 0 & 0 & 0 & 0 & 0
		\\[1mm]
		\frac{2}{3}
		&
		-\frac{404}{243} & 0 & -\frac{170}{27}
		& \frac{4024}{1701} & \frac{10648}{1701}
		& 0 & 0 & 0 & 0
		\\[1mm]
		\frac{6}{7}
		&
		\frac{2466}{2401} & 0 & \frac{1242}{343}
		& -\frac{19176}{16807} & -\frac{51909}{16807}
		& \frac{1053}{2401}
		& 0 & 0 & 0
		\\[1mm]
		0
		&
		\frac{5}{154} & 0 & 0
		& \frac{96}{539} & -\frac{1815}{20384}
		& -\frac{405}{2464} & \frac{49}{1144}
		& 0 & 0
		\\[1mm]
		1
		&
		-\frac{113}{32} & 0 & -\frac{195}{22}
		& \frac{32}{7} & \frac{29403}{3584}
		& -\frac{729}{512} & \frac{1029}{1408}
		& \frac{21}{16} & 0
		\\ \hline
		&
		0 & 0 & 0
		& \frac{32}{105}
		& \frac{1771561}{6289920}
		& \frac{243}{2560}
		& \frac{16807}{74880}
		& \frac{77}{1440}
		& \frac{11}{270}
	\end{array}
\end{equation}
The high order of the time integrator keeps the time discretization errors small compared to the spatial ones, in particular the error of the total energy, which is conserved exactly only at the semi-discrete level.

If the source terms are stiff, the explicit time step would have to resolve the smallest relaxation time. In this case we use implicit-explicit (IMEX) Runge-Kutta schemes, in which $\mathcal{L}_h$ is treated explicitly and $\Source$ implicitly. With the coefficients $\tilde{a}_{ij}$, $\tilde{b}_i$ of the explicit and $a_{ij}$, $b_i$ of the implicit Butcher tableau of a scheme with $s$ stages, stage $i$ and the new solution read
\begin{eqnarray}
	\Q^{(i)} &=& \Q^n + \Delta t \sum_{j=1}^{i-1}\tilde{a}_{ij}\,\mathcal{L}_h\!\left(\Q^{(j)}\right) + \Delta t \sum_{j=1}^{i}a_{ij}\, \Source\!\left(\Q^{(j)}\right), \qquad i = 1, \ldots, s, \nonumber \\
	\Q^{n+1} &=& \Q^n + \Delta t \sum_{i=1}^{s}\tilde{b}_{i}\,\mathcal{L}_h\!\left(\Q^{(i)}\right) + \Delta t \sum_{i=1}^{s} b_{i}\, \Source\!\left(\Q^{(i)}\right).
	\label{eq:imex_stages}
\end{eqnarray}
We use two such schemes. The first one is the third order scheme IMEX-SSP3(4,3,3) of Pareschi and Russo \cite{PareschiRusso2005}, with $s=4$ and the explicit (left) and the implicit (right) Butcher tableaux
\begin{equation}
	\label{eq:IMEX_tableaux}
	\renewcommand{\arraystretch}{1.25}
	\begin{array}{c|cccc}
		0   & 0 & 0 & 0 & 0 \\[1mm]
		0   & 0 & 0 & 0 & 0 \\[1mm]
		1   & 0 & 1 & 0 & 0 \\[1mm]
		\frac{1}{2}
		& 0 & \frac{1}{4} & \frac{1}{4} & 0
		\\ \hline
		& 0 & \frac{1}{6} & \frac{1}{6} & \frac{2}{3}
	\end{array}
	\qquad\qquad
	\begin{array}{c|cccc}
		\alpha_1
		& \alpha_1 & 0 & 0 & 0 \\[1mm]
		0
		& -\alpha_1 & \alpha_1 & 0 & 0 \\[1mm]
		1
		& 0 & 1-\alpha_1 & \alpha_1 & 0 \\[1mm]
		\frac{1}{2}
		& \alpha_2 & \alpha_3 & \alpha_4 & \alpha_1
		\\ \hline
		& 0 & \frac{1}{6} & \frac{1}{6} & \frac{2}{3}
	\end{array}
\end{equation}
the coefficients
\begin{equation}
	\alpha_1 = 0.24169426078821,
	\qquad
	\alpha_2  = 0.06042356519705,
	\qquad
	\alpha_3   = 0.12915286960590
	\label{eq:IMEX_coefficients}
\end{equation}
and $\alpha_4 = \frac{1}{2}-\alpha_1-\alpha_2-\alpha_3$.
The explicit part is the third order strong stability preserving Runge-Kutta scheme with three stages, the implicit part a third order L-stable diagonally implicit Runge-Kutta scheme with four stages, which explains the name IMEX-SSP3(4,3,3) \cite{PareschiRusso2005}. The second one is the second order scheme ARS(2,2,2) of Ascher, Ruuth and Spiteri \cite{AscherRuuthSpiteri1997}, with $s=3$ and the Butcher tableaux
\begin{equation}
	\label{eq:ARS_tableaux}
	\renewcommand{\arraystretch}{1.25}
	\begin{array}{c|ccc}
		0        & 0      & 0        & 0 \\[1mm]
		\gamma   & \gamma & 0        & 0 \\[1mm]
		1        & \delta & 1-\delta & 0
		\\ \hline
		         & \delta & 1-\delta & 0
	\end{array}
	\qquad\qquad
	\begin{array}{c|ccc}
		0        & 0      & 0        & 0 \\[1mm]
		\gamma   & 0      & \gamma   & 0 \\[1mm]
		1        & 0      & 1-\gamma & \gamma
		\\ \hline
		         & 0      & 1-\gamma & \gamma
	\end{array}
	\qquad\qquad
	\gamma = 1-\frac{1}{\sqrt{2}}, \qquad \delta = 1-\frac{1}{2\gamma},
\end{equation}
whose implicit part is L-stable and which is globally stiffly accurate, i.e. the new solution is the last stage. In both schemes the source terms contain no spatial derivatives, hence the implicit equation of every stage is a local nonlinear system in every cell. It is solved with Newton's method, whose Jacobian is approximated by central finite differences, and the iteration is stopped when the Euclidean norm of the residual falls below $10^{-12}$, but after at most $30$ iterations.

For all time integrators, the time step is chosen as follows 
\begin{equation}
	\Delta t = \textnormal{CFL} \, \min_{\ell} \left( \frac{s^{\ell}_{x}}{\Delta x} + \frac{s^{\ell}_{y}}{\Delta y} + \frac{2\xi}{\Delta x^2} + \frac{2\xi}{\Delta y^2} \right)^{-1},
	\label{eq:timestep}
\end{equation}
with the maximum signal speeds $s^{\ell}_{x}$ and $s^{\ell}_{y}$ of cell $\Omega^\ell$ in the $x$ and in the $y$ direction, see Section~\ref{sec:equilibrium}, and the constant numerical viscosity $\xi$, which vanishes when the Rusanov-type viscosity \eqref{eq:artificial_viscosity} is used. With the IMEX schemes the time step therefore does not depend on the relaxation times, while with the explicit Runge-Kutta method the relaxation times have to be large compared to $\Delta t$.

\section{Numerical results}\label{sec:numericalresults}

In this section we apply the HTC scheme of Section~\ref{sec:semidisc} to a set of test problems for the extended GPR model \eqref{eq:GPR3} and, in Section~\ref{sec:band_gap}, for the model with two distortion fields of \ref{app:2dist}. The first test is a numerical convergence study for a smooth wave in which all processes of the model are active. The next two tests concern plane waves of small amplitude and the dispersion relation, i.e. a regime in which the torsion fields $\B$ and $\D$ are active. The following tests concern the solid and the fluid limit of the model, a stationary viscous shock, five Riemann problems, the last of which contains a jump of the torsion field, and a solid rotor problem. The one-dimensional problems are computed on two-dimensional Cartesian meshes with a few cells in the $y$ direction. In all tests the time step is given by \eqref{eq:timestep}; unless stated otherwise, the time integration is carried out with the seventh order Runge-Kutta method and $\textnormal{CFL}=0.9$. In the initial data and in the figures, $p$ denotes the pressure $P$ of \eqref{eq:pressure}, which differs from the hydrodynamic pressure $\rho^2\,\partial\varepsilon/\partial\rho = \rho^{\gamma}\exp(S/c_v)$ by the torsional energy density $\den^t$ and coincides with it for $\B=\D=0$.

\subsection{Numerical convergence study}\label{sec:convergence}

To verify the order of accuracy of the scheme we consider a smooth wave of small amplitude around the equilibrium state \eqref{eq:rest_state} with $\rho_0 = p_0 = 1$. The model parameters are $\gamma=1.4$, $c_v = c_s = c_h = 1$, $c_{sp}=1$ and $\epsilon_0=\mu_0=1$, and the relaxation parameters are $\tau_1 = 0.3$, i.e. $\mu = 0.05$ according to \eqref{eq:relaxation_eta}, and $\tau_2=\tau_3=0.1$. Hence all processes of the model are active, the system is hyperbolic and the Hessian of the energy is positive semidefinite at the equilibrium state, since $c_{sp}/2 = 1/2 < 1/\sqrt{\epsilon_0\mu_0} = 1$, see \eqref{eq:convexity}. On the domain $\Omega=[-0.5,0.5]^2$ with periodic boundary conditions, the initial data read
\begin{eqnarray}
	&& \rho = 1 + \delta \sin(2\pi x), \qquad p = 1 + \delta \cos(2\pi x), \qquad \A = \rho^{1/3}\,\mathbf{I}, \nonumber \\
	&& \vv = \delta \left( \sin(2\pi x), \cos(2\pi x), \sin(2\pi x) \right), \qquad \J = \left( \delta \sin(2\pi x), 0, 0 \right), \nonumber \\
	&& B^{22} = {D_{3}}^{2} = \delta \cos(2\pi x), \qquad B^{33} = {D_{2}}^{3} = \delta \sin(2\pi x),
	\label{eq:convergence_ic}
\end{eqnarray}
with $\delta = 10^{-3}$, while all other components of $\B$ and $\D$ vanish. In this way the acoustic, thermal, shear and torsional waves of Section~\ref{sec:equilibrium} are excited at the same time. The scheme is run without numerical viscosity, $\xi = 0$, up to $t=0.2$ on a sequence of meshes with $N\times 2$ cells. Since no exact solution is available, the errors are measured with respect to a reference solution computed with the same scheme on a mesh of $4096\times 2$ cells. Owing to the seventh order Runge-Kutta method, the errors are dominated by the spatial discretization. Table~\ref{tab:convergence} shows the $L^2$ errors and the observed orders of accuracy for a set of variables, one for each type of wave. Without numerical viscosity, the HTC scheme with the central flux and the Abgrall correction is second order accurate in space, and this order is observed for all variables, also for those not listed in the table, and in the $L^1$ and $L^\infty$ norms. In all runs, the total energy remains constant up to 14 significant digits, in agreement with Theorem~\ref{thm:energy}, the time discretization error of the seventh order Runge-Kutta method in the total energy being below the round-off level.
\begin{table}[!h]
	\centering
	\small
	\setlength{\tabcolsep}{4pt}
	\renewcommand{\arraystretch}{1.15}
	\begin{tabular}{r|cc|cc|cc|cc|cc}
		\hline
		$N$ & $\rho$ & $\mathcal{O}$ & $v^2$ & $\mathcal{O}$ & $J^1$ & $\mathcal{O}$ & $B^{22}$ & $\mathcal{O}$ & ${D_{2}}^{3}$ & $\mathcal{O}$ \\
		\hline
		32  & $1.56 \cdot 10^{-6}$ & --   & $3.39 \cdot 10^{-6}$ & --   & $1.28 \cdot 10^{-6}$ & --   & $2.18 \cdot 10^{-6}$ & --   & $1.74 \cdot 10^{-6}$ & --   \\
		64  & $3.95 \cdot 10^{-7}$ & 1.98 & $8.49 \cdot 10^{-7}$ & 2.00 & $3.21 \cdot 10^{-7}$ & 2.00 & $5.47 \cdot 10^{-7}$ & 1.99 & $4.34 \cdot 10^{-7}$ & 2.00 \\
		128 & $9.90 \cdot 10^{-8}$ & 2.00 & $2.12 \cdot 10^{-7}$ & 2.00 & $8.01 \cdot 10^{-8}$ & 2.00 & $1.37 \cdot 10^{-7}$ & 2.00 & $1.08 \cdot 10^{-7}$ & 2.00 \\
		256 & $2.47 \cdot 10^{-8}$ & 2.00 & $5.29 \cdot 10^{-8}$ & 2.00 & $2.00 \cdot 10^{-8}$ & 2.00 & $3.41 \cdot 10^{-8}$ & 2.00 & $2.70 \cdot 10^{-8}$ & 2.00 \\
		512 & $6.10 \cdot 10^{-9}$ & 2.02 & $1.31 \cdot 10^{-8}$ & 2.02 & $4.93 \cdot 10^{-9}$ & 2.02 & $8.43 \cdot 10^{-9}$ & 2.02 & $6.67 \cdot 10^{-9}$ & 2.02 \\
		\hline
	\end{tabular}
	\caption{Numerical convergence study: $L^2$ errors with respect to the reference solution on $4096 \times 2$ cells and observed orders of accuracy $\mathcal{O}$ of the HTC scheme without numerical viscosity at $t=0.2$ on meshes with $N\times 2$ cells.}
	\label{tab:convergence}
\end{table}

\subsection{Plane waves}\label{sec:planewave}

For small perturbations of an equilibrium state the dispersion relation of the model follows from the linearized equations. In terms of the primitive variables $ \V = (\rho, \vv, p, \A, \J, \B, \D)^T $, system \eqref{eq:GPR3} without the vanishing viscosity reads in one space dimension
\begin{equation}
	\frac{\partial \V}{\partial t} + \mathbf{C}(\V)\frac{\partial \V}{\partial x}= \tilde{\mathbf{S}}(\V),
	\qquad
	\mathbf{C}=\frac{\partial \V}{\partial \Q}\left(\frac{\partial \flux}{\partial \V} + \Nflux\frac{\partial \Q}{\partial \V}\right),
	\qquad
	\tilde{\mathbf{S}}(\V)= \frac{\partial \V}{\partial \Q}\Source(\Q).
	\label{eq:primitivePDEs}
\end{equation}
At the homogeneous equilibrium state $\V_0$ given by
\begin{equation}
	\rho = \rho_0, \qquad \vv=0, \qquad p=p_0, \qquad \A = \mathbf{I}, \qquad \J=\B=\D=0,
	\label{eq:V0}
\end{equation}
the source vanishes, $\tilde{\mathbf{S}}(\V_0) =0$, and the linearization of \eqref{eq:primitivePDEs} reads
\begin{equation}
	\frac{\partial \V}{\partial t} + \mathbf{C}(\V_0)\frac{\partial \V}{\partial x}= \E(\V_0)(\V-\V_0),
	\qquad
	\E(\V_0)=\left.\frac{\partial\tilde{\mathbf{S}}}{\partial\V}\right|_{\V=\V_0}.
	\label{eq:primitivelinPDEs}
\end{equation}
The plane-wave ansatz
\begin{equation}
	\V(x,t)= \V_0 + \hat{\V}e^{i(kx-\omega t)},
	\label{eq:ansazt}
\end{equation}
with the constant amplitude vector $\hat{\V}$, the wave number $k$, the angular frequency $\omega$ and the imaginary unit $i$, leads to the eigenvalue problem
\begin{equation}
	\left[\mathbf{C}(\V_0) + \frac{i}{k}\E(\V_0) -z\mathbf{I}\right]\hat{\V}=0
	\label{eq:eigProblem}
\end{equation}
for the complex phase velocity $z=\omega/k$, whose eigenvalues as functions of $k$ constitute the dispersion relation of the model. In terms of the conservative variables, the plane wave reads
\begin{equation}
	\Q(x,t)= \Q(\V_0) + \left.\frac{\partial\Q}{\partial\V}\right|_{\V=\V_0}\hat{\V}e^{i(kx-\omega t)}.
	\label{eq:ansazt2}
\end{equation}

\begin{figure}[htpb]
	\centering
	\includegraphics[trim= 12 11 16 11,clip,width=0.5\textwidth]{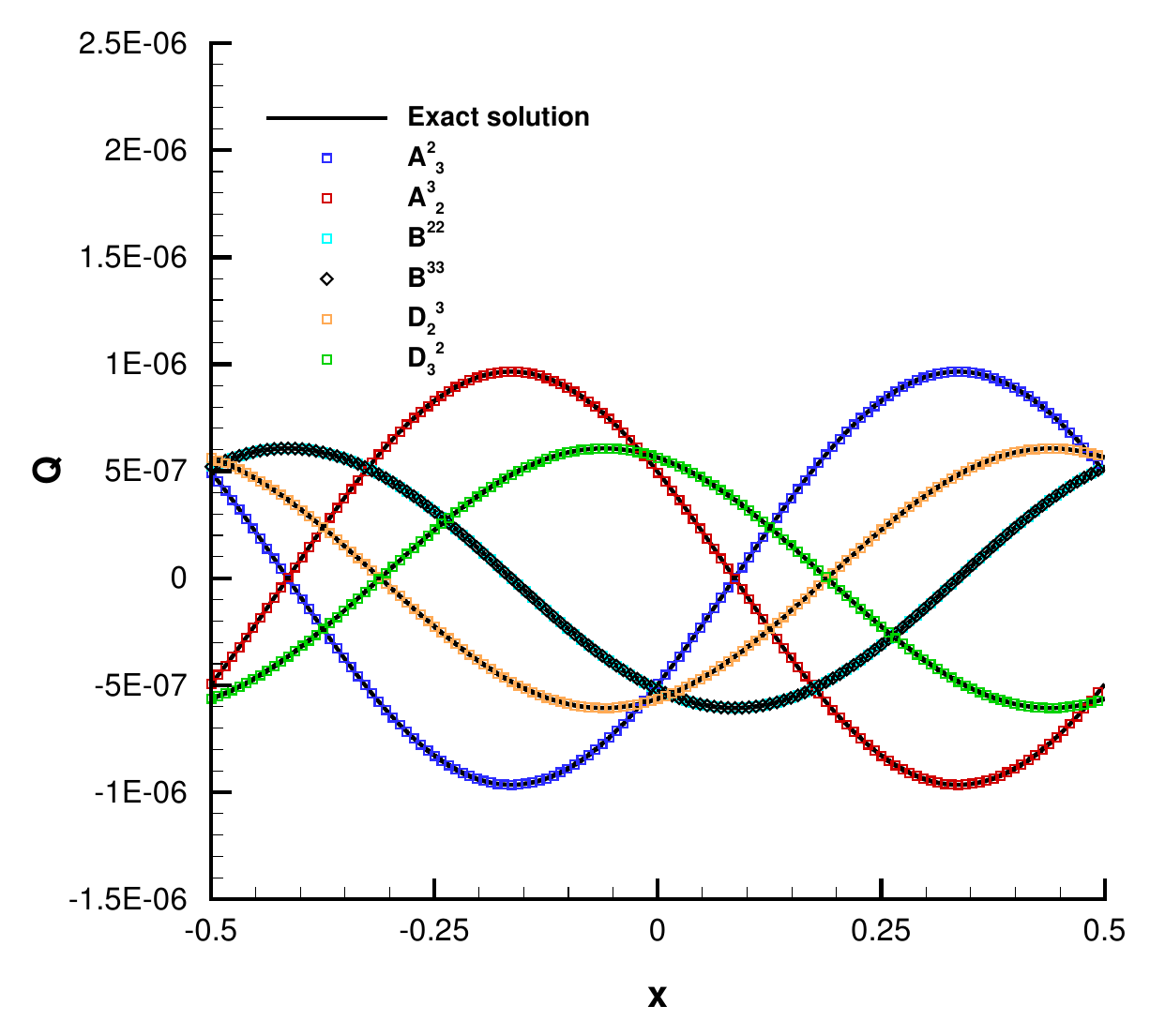}
	\caption{Plane wave: numerical solution obtained with the HTC scheme for the extended GPR model (symbols) and analytical solution \eqref{eq:ansazt2} (lines) at $t=0.1$ on a mesh of $1024\times8$ cells, for the components of $\A$, $\B$ and $\D$ that are perturbed by the selected mode. The components $B^{22}$ and $B^{33}$ coincide.}
	\label{fig:planewave}
\end{figure}

We compute a plane wave on the domain $ \Omega = [-0.5, 0.5]^2 $ with a mesh of $ 1024\times 8 $ cells. The model parameters are $\gamma=1.4$, $c_v=c_s=\rho_0=1$, $c_h = 0$, $c_{sp}=4$ and $\epsilon_0=\mu_0=1$, the relaxation parameters are $\tau_1=0.3$, i.e. $\mu=0.05$ according to \eqref{eq:relaxation_eta}, and $\tau_2=\tau_3=0.1$, and the equilibrium state has $\rho_0 = p_0 = 1$. We select the eigenmode of \eqref{eq:eigProblem} with $k=2\pi$ and
\begin{equation}
	z = -\frac{i}{2k\epsilon_0\eta} - \sqrt{\frac{1}{\epsilon_0\mu_0}-\frac{1}{(2k\epsilon_0\eta)^2}},
	\label{eq:planewave_mode}
\end{equation}
i.e. a damped wave of the torsion fields, scale its amplitude by $10^{-6}$ and use the real part of \eqref{eq:ansazt2} at $t=0$ as initial condition. The scheme is run without numerical viscosity, $\xi = 0$, with the seventh order Runge-Kutta method and periodic boundary conditions up to $t=0.1$. Figure~\ref{fig:planewave} shows that the numerical solution agrees with the analytical plane wave \eqref{eq:ansazt2} in all components of $\A$, $\B$ and $\D$ that are perturbed by the selected mode. We note that with $c_{sp}=4$ and $\epsilon_0=\mu_0=1$ the convexity condition \eqref{eq:convexity} is violated at the equilibrium state, $c_{sp}/2 = 2 > 1/\sqrt{\epsilon_0\mu_0} = 1$, so that this test lies outside the range covered by the analysis of Section~\ref{sec:semidisc}. Nevertheless, the characteristic speeds \eqref{eq:shear_speeds}--\eqref{eq:eigvals} at this state are real, the torsional ones being $\pm 1$, $-1$ and $-3$, and the selected mode \eqref{eq:planewave_mode} is damped.

\subsection{Numerical validation of the dispersion relation}\label{sec:band_gap}

While in the previous test the numerical solution is compared with a prescribed plane wave, here the frequency of plane waves is determined from the numerical solution and compared with the dispersion relation. We use the model with two distortion fields of \ref{app:2dist}, whose dispersion relation exhibits a frequency band gap. For a prescribed wave number $k$, the eigenvector $\hat{\V}$ of one eigenmode of the linearized system is used to define the initial condition
\begin{equation}
	\Q(x,0)	= \Q(\V_0)+\delta_0 \left.\frac{\partial\Q}{\partial\V}\right|_{\V=\V_0}\hat{\V}e^{ikx},
	\label{eq:dispersion_ic}
\end{equation}
with the small amplitude $\delta_0=10^{-4}$, of which the real part is used. The numerical solution is evolved up to the final time $t_{\mathrm{End}}$, its Fourier coefficient at the wave number $k$ is recorded in every time step, and the frequency $\omega^{\mathrm{num}}$ of the numerical wave is determined from the time series of this coefficient. It gives the point $(k,\omega^{\mathrm{num}})$ of the numerical dispersion diagram.

\begin{figure}[htbp]
	\centering
		\includegraphics[trim= 12 11 15 11,clip,width=0.3\textwidth]{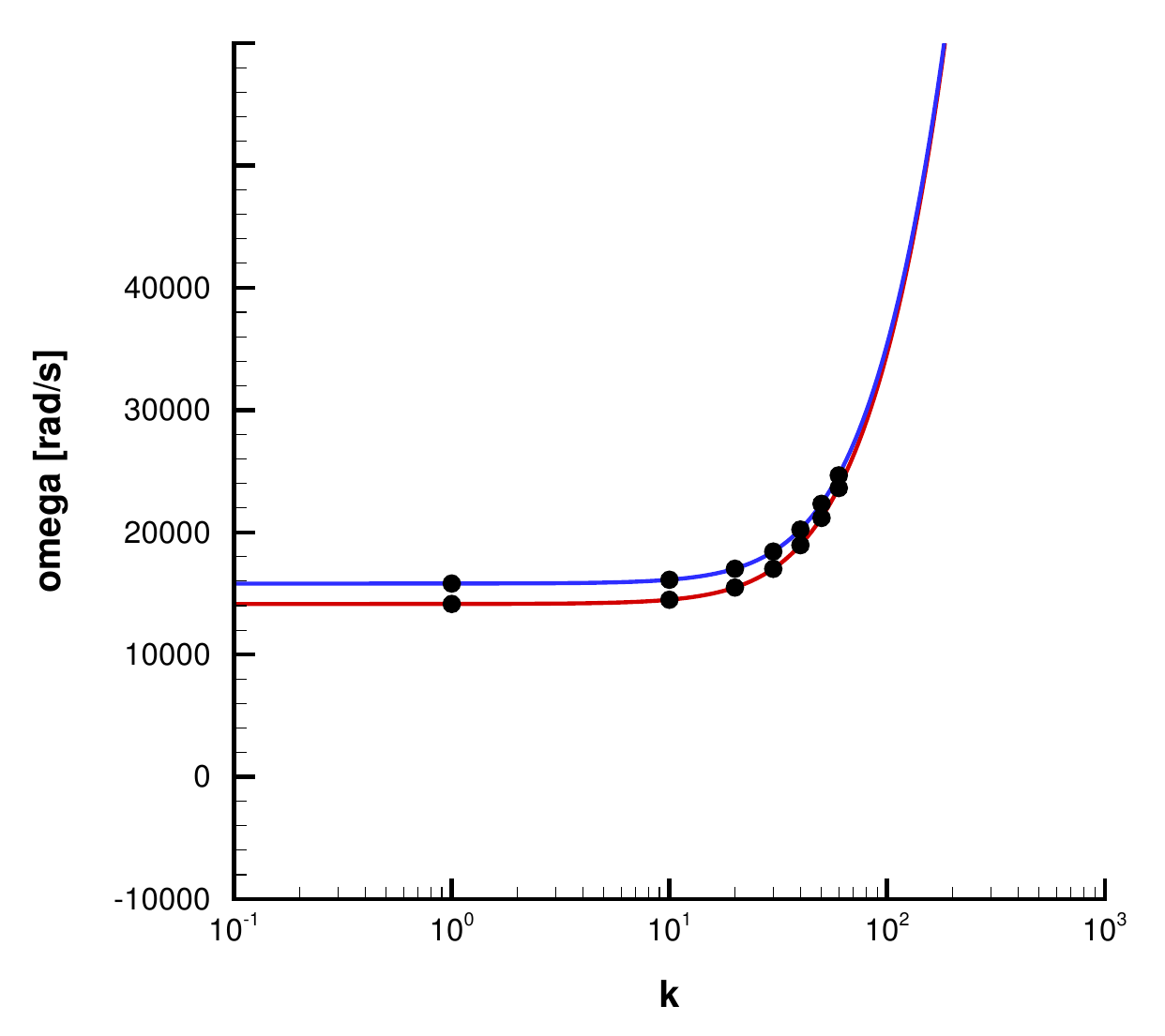}
		\quad
		\includegraphics[trim= 12 11 15 11,clip,width=0.3\textwidth]{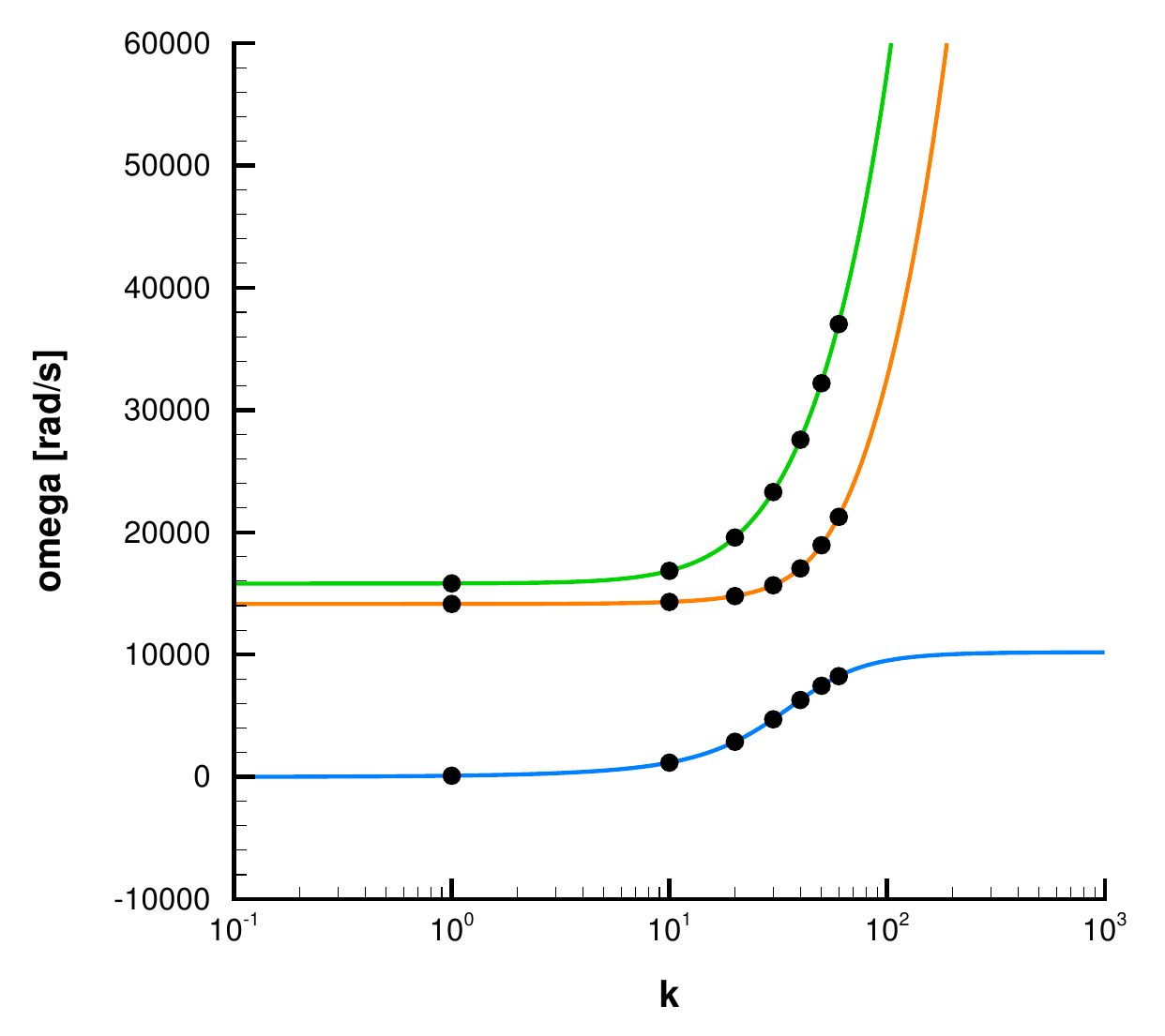}
		\quad
		\includegraphics[trim= 12 11 15 11,clip,width=0.3\textwidth]{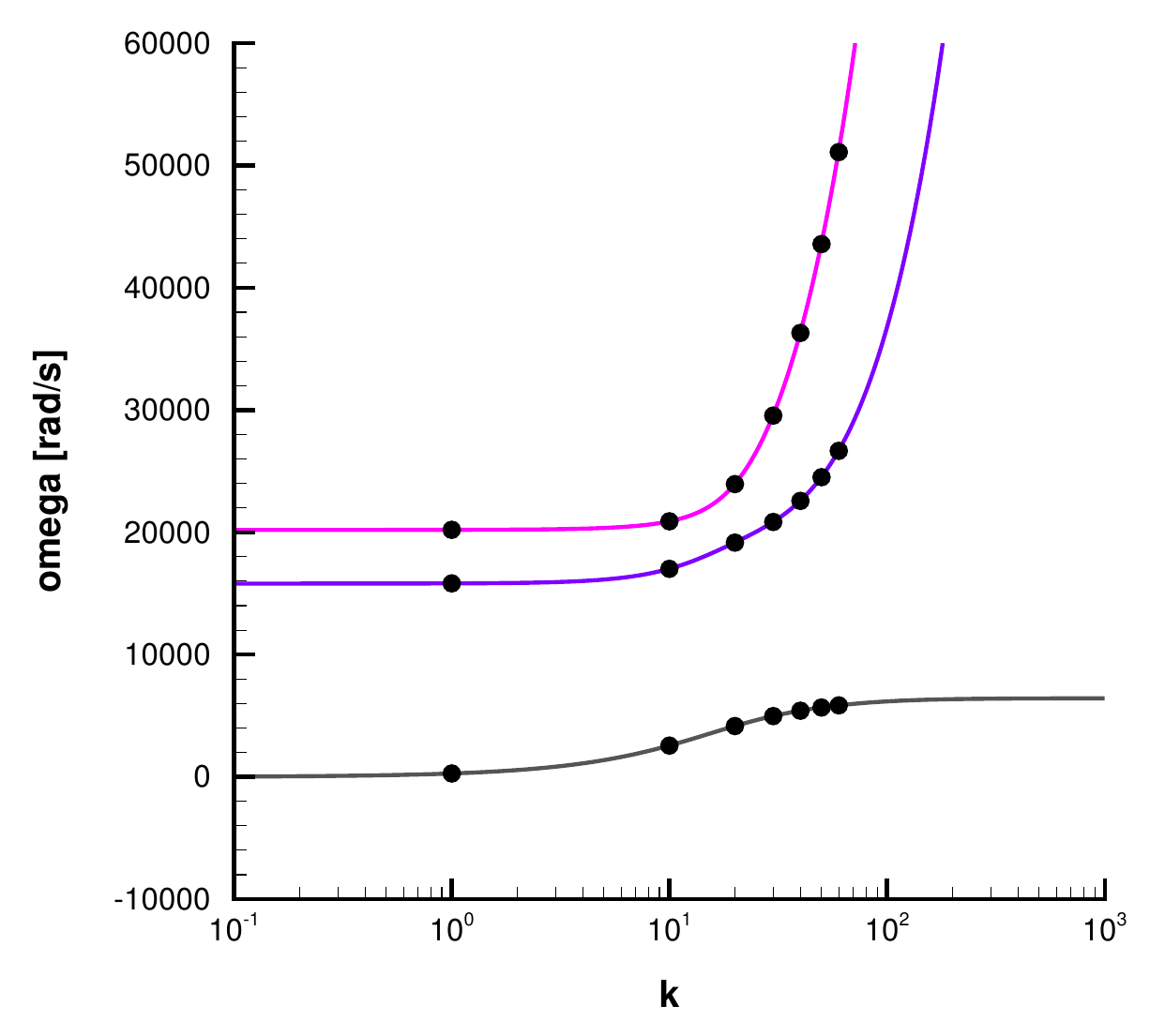}
	\caption{Dispersion relation of the model with two distortion fields of \ref{app:2dist}: analytical branches $\omega(k)$ (lines) and frequencies $\omega^{\mathrm{num}}$ obtained from the numerical solutions for $k=1$, $10$, $20$, $30$, $40$, $50$ and $60$ (symbols), for different branches (left, center, right).}
	\label{fig:dispersion_validation}
\end{figure}

The computational domain is $\Omega=[-2\pi,2\pi]$ with periodic boundary conditions, the numerical viscosity is $\xi=0$, and the time integration is carried out with the seventh order Runge-Kutta method with a CFL number of $0.9$ up to $t_{\mathrm{End}}=0.001$; for $k=1$ the time step is in addition limited to $10^{-5}$, so that also the fastest modes are resolved in time. The model parameters are
\begin{equation}
	\begin{aligned}
		&C_{S}=550, \qquad c_{s}=100, \qquad
		\rho_0=2000, \qquad b_0=500, \\
		&C_{0}=500, \qquad c_{0}=300, \qquad
		\epsilon_0=2\cdot 10^{-5}, \qquad
		\mu_0=5\cdot 10^{-1},
	\end{aligned}
	\label{eq:disp_parameters}
\end{equation}
and the relaxation parameter is
\begin{equation}
	\tau_3=\frac{1}{\ell}, \qquad \ell=0.002.
	\label{eq:disp_tau3}
\end{equation}
We consider the seven wave numbers
\begin{equation}
	k=1,\ 10,\ 20,\ 30,\ 40,\ 50,\ 60
	\label{eq:disp_k}
\end{equation}
on meshes with $50$ cells per wavelength, i.e. with $100\,k$ cells. Figure~\ref{fig:dispersion_validation} shows the branches of the analytical dispersion relation, obtained from the eigenvalue problem \eqref{eq:eigProblem} of the model of \ref{app:2dist}, together with the numerical frequencies $\omega^{\mathrm{num}}$. For all wave numbers the numerical frequencies lie on the analytical branches, including those branches whose frequency saturates for large $k$ and which are separated by the band gap from the upper branches. The relative deviation from the analytical branches is at most $0.34\%$, in agreement with the dispersion error of the second order scheme on a mesh with $50$ cells per wavelength.

\subsection{Simple shear motion in solids}\label{sec:shear}

\begin{figure}[htpb]
	\centering
	\includegraphics[trim= 22 15 58 53,clip,width=0.5\textwidth]{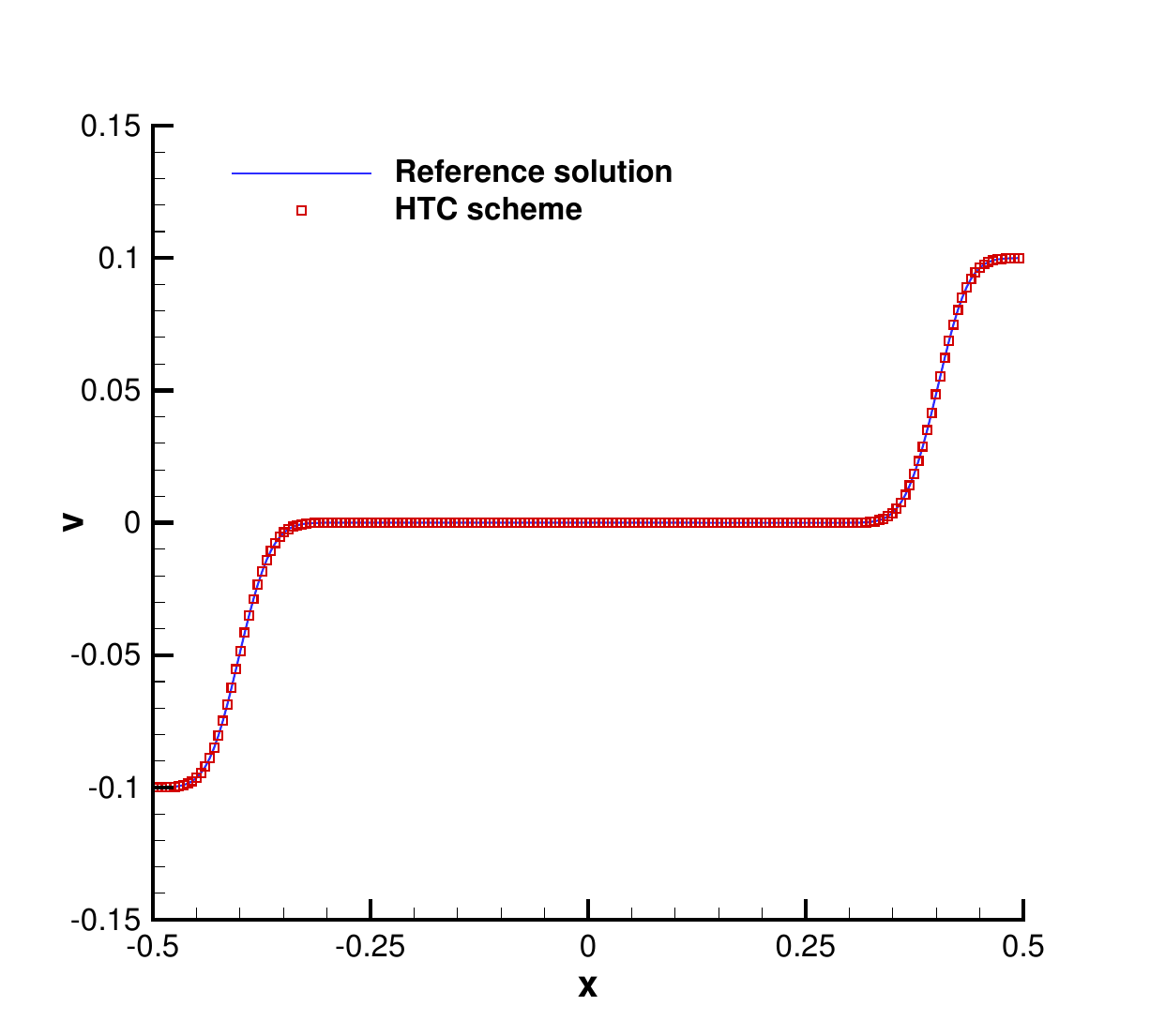}
	\caption{Simple shear motion in an elastic solid: velocity component $v^2$ obtained with the HTC scheme on a mesh of $ 1024 \times 8 $ cells (symbols) and reference solution of \cite{HTCGPR} (line) at $ t = 0.4 $.}
	\label{fig:shearsolid}
\end{figure}

We now consider the simple shear motion of an elastic solid of \cite{HTCGPR}, i.e. the elastic limit of the model with $\tau_1$, $\tau_2$, $\tau_3 \to \infty$. On $ \Omega = [-0.5, +0.5]^2 $ the initial data are $ \rho = 1 $, $ p = 1 $, $ \A = \mathbf{I}$, $\J = 0$, $\D = 0$, $\B = 0$, $ v^1 = v^3 = 0 $, and $ v^2 = -v_0 $ for $ x < 0 $ and $ v^2 = +v_0 $ for $ x \geq 0 $, with $ v_0 = 0.1$. The model parameters are $ \gamma = 1.4$, $c_v = c_s = \rho_0 = 1$, $c_h = c_{sp} = 0$ and $\epsilon_0 = \mu_0 = 10^{20}$, so that the torsion fields remain inactive. Transmissive boundary conditions are imposed on all boundaries. The initial discontinuity of $v^2$ decays into two shear waves that travel to the left and to the right with the speed $c_s$. The computation is carried out on a mesh of $1024\times 8$ cells up to $t=0.4$ with the seventh order Runge-Kutta method and the Rusanov-type numerical viscosity \eqref{eq:artificial_viscosity}. Figure~\ref{fig:shearsolid} shows that the numerical solution agrees with the reference solution of \cite{HTCGPR}.

\subsection{First problem of Stokes}\label{sec:stokes}

\begin{figure}[htpb]
	\centering
	\includegraphics[trim= 12 10 15 20,clip,width=0.3\textwidth]{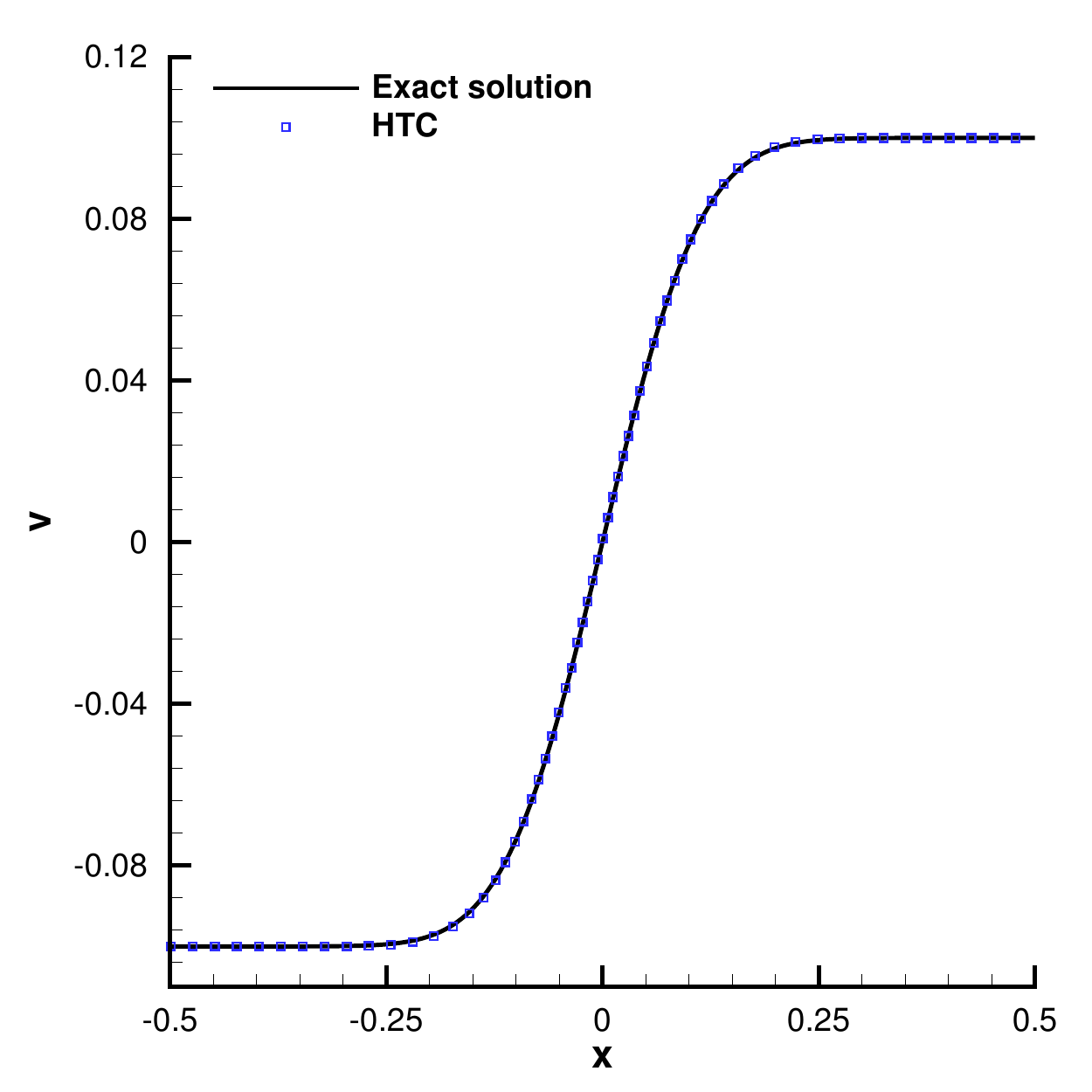}\qquad
	\includegraphics[trim= 12 10 15 20,clip,width=0.3\textwidth]{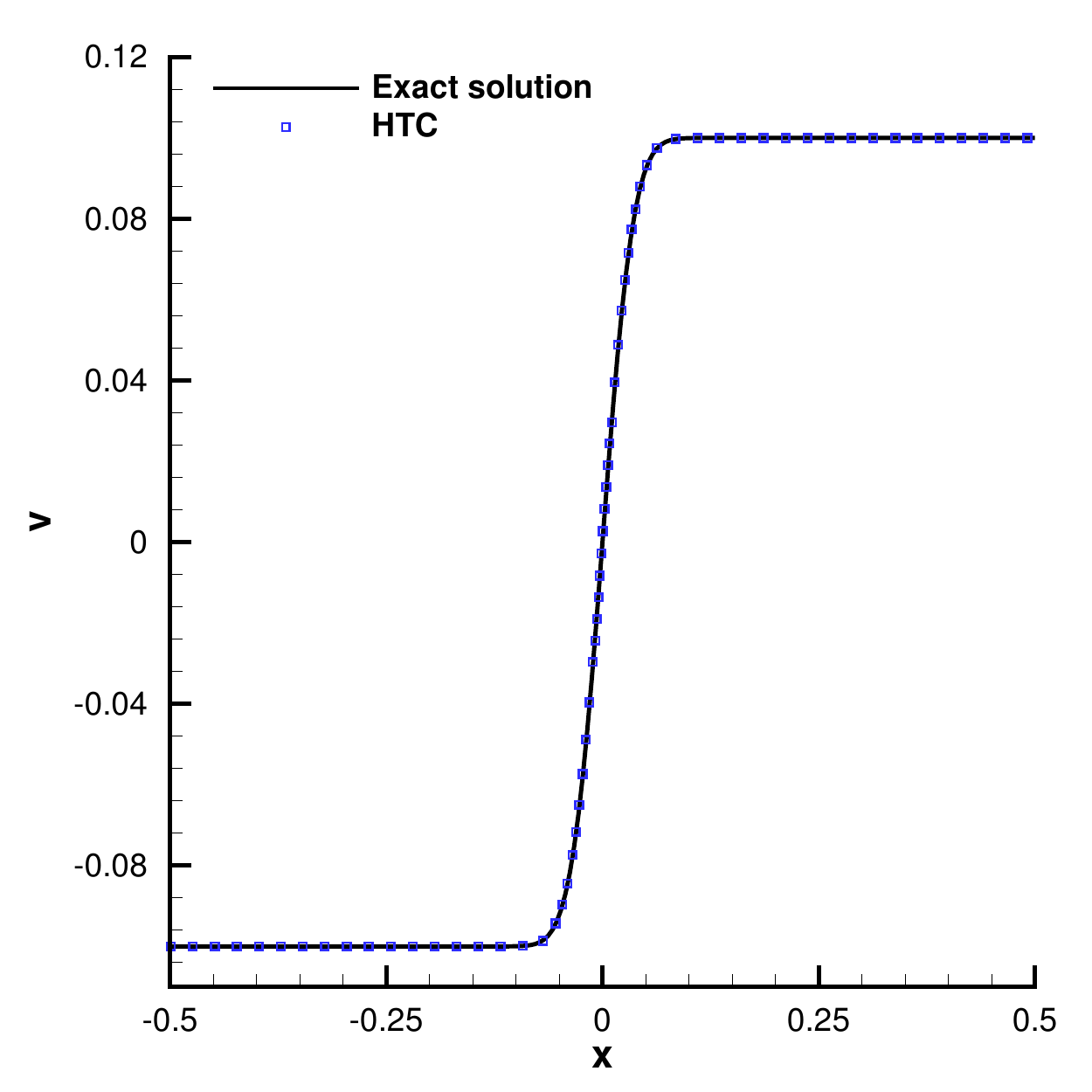}\qquad
	\includegraphics[trim= 12 10 15 20,clip,width=0.3\textwidth]{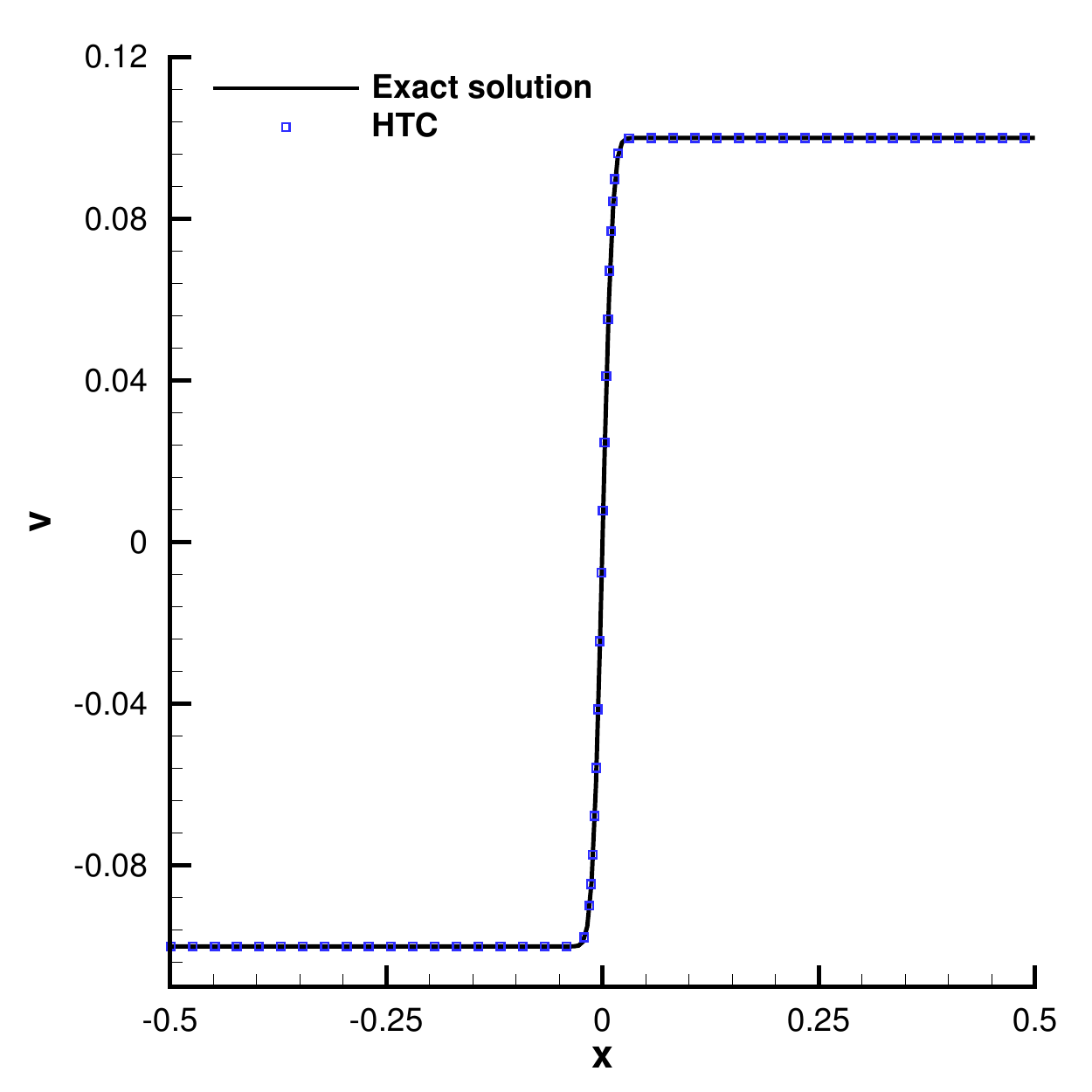}
	\caption{First problem of Stokes: velocity component $v^2$ obtained with the HTC scheme and IMEX-SSP3(4,3,3) on a mesh of $1024\times 8$ cells (symbols) and analytical solution of the incompressible Navier-Stokes equations (lines) at $t=0.4$, for $\mu=10^{-2}$ (left), $\mu=10^{-3}$ (center) and $\mu=10^{-4}$ (right).}
	\label{fig:FS}
\end{figure}

In the fluid limit, the same initial data lead to the first problem of Stokes, which has an analytical solution for the incompressible Navier-Stokes equations, see e.g. \cite{DPRZ2016,HTCGPR,SIGPR,Hybrid1,FourSplit}. According to Section~\ref{sec:goveq}, the extended model approaches this limit if the relaxation of $\D$ is fast, i.e. for small $\tau_3$, and if $\tau_1$ is small. We use the domain, the initial data and the boundary conditions of Section~\ref{sec:shear}, the parameters $\gamma = 1.4$, $c_v = c_s = \rho_0 = c_{sp} = 1$, $c_h = 0$ and $\epsilon_0=\mu_0=1$, the three viscosities $\mu = 10^{-2}$, $10^{-3}$ and $10^{-4}$ with $\tau_1 = 6\mu/(\rho_0 c_s^2)$ according to \eqref{eq:relaxation_eta}, $\tau_3 = 10^{-6}\,\tau_1 c_s^2/3$ and $\tau_2 = 10^{20}$, and no numerical viscosity, $\xi = 0$. Since the relaxation source terms are stiff, the scheme is integrated with the IMEX scheme IMEX-SSP3(4,3,3) with a CFL number of $0.45$ on a mesh of $1024\times 8$ cells up to $t=0.4$. Figure~\ref{fig:FS} shows that the numerical solutions agree well with the analytical solution for all three viscosities.

\subsection{Viscous shock wave}\label{sec:viscousshock}

\begin{figure}[htpb]
	\centering
	\includegraphics[trim= 14 10 27 12,clip,width=0.3\textwidth]{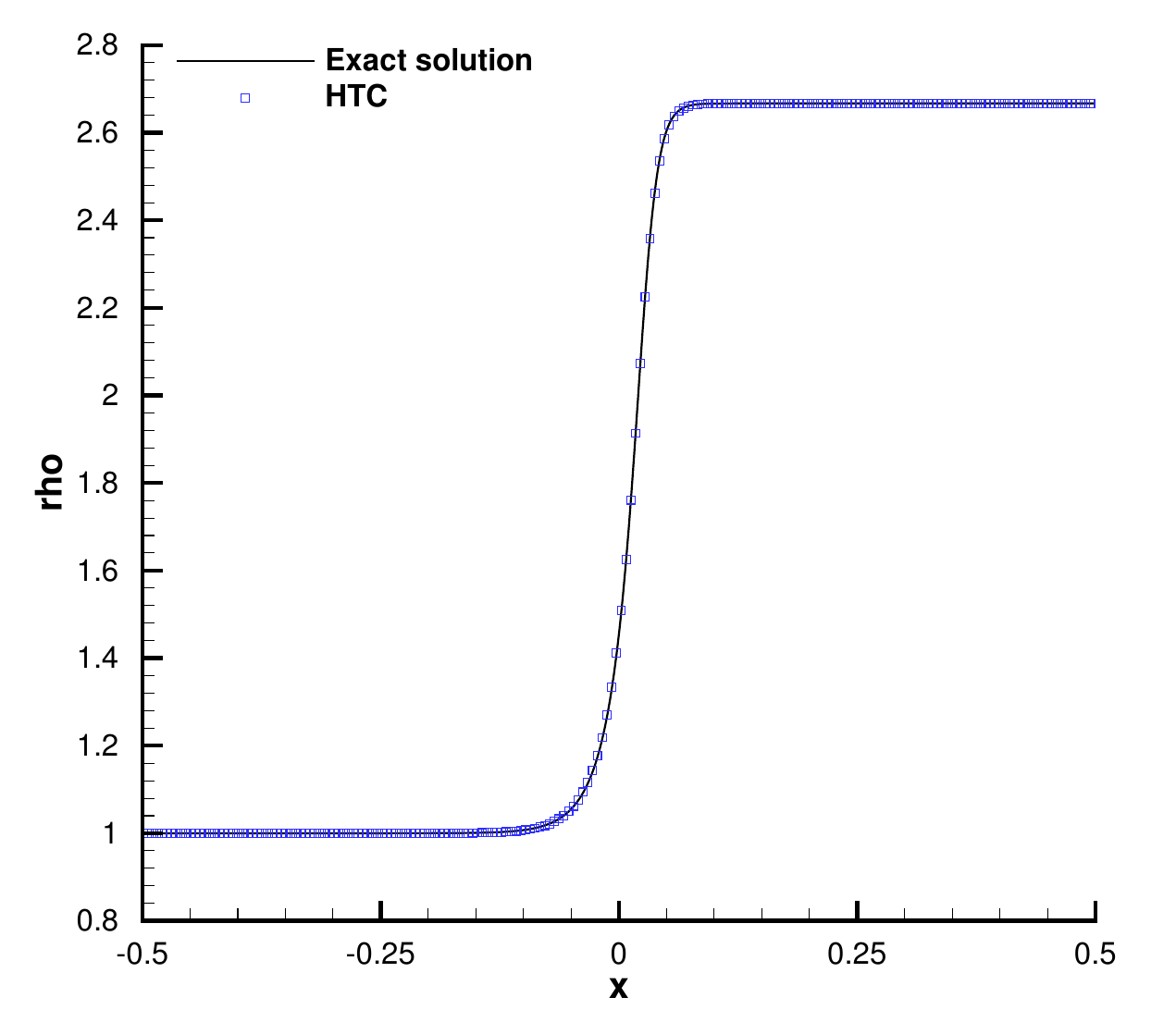}\qquad
	\includegraphics[trim= 14 10 27 12,clip,width=0.3\textwidth]{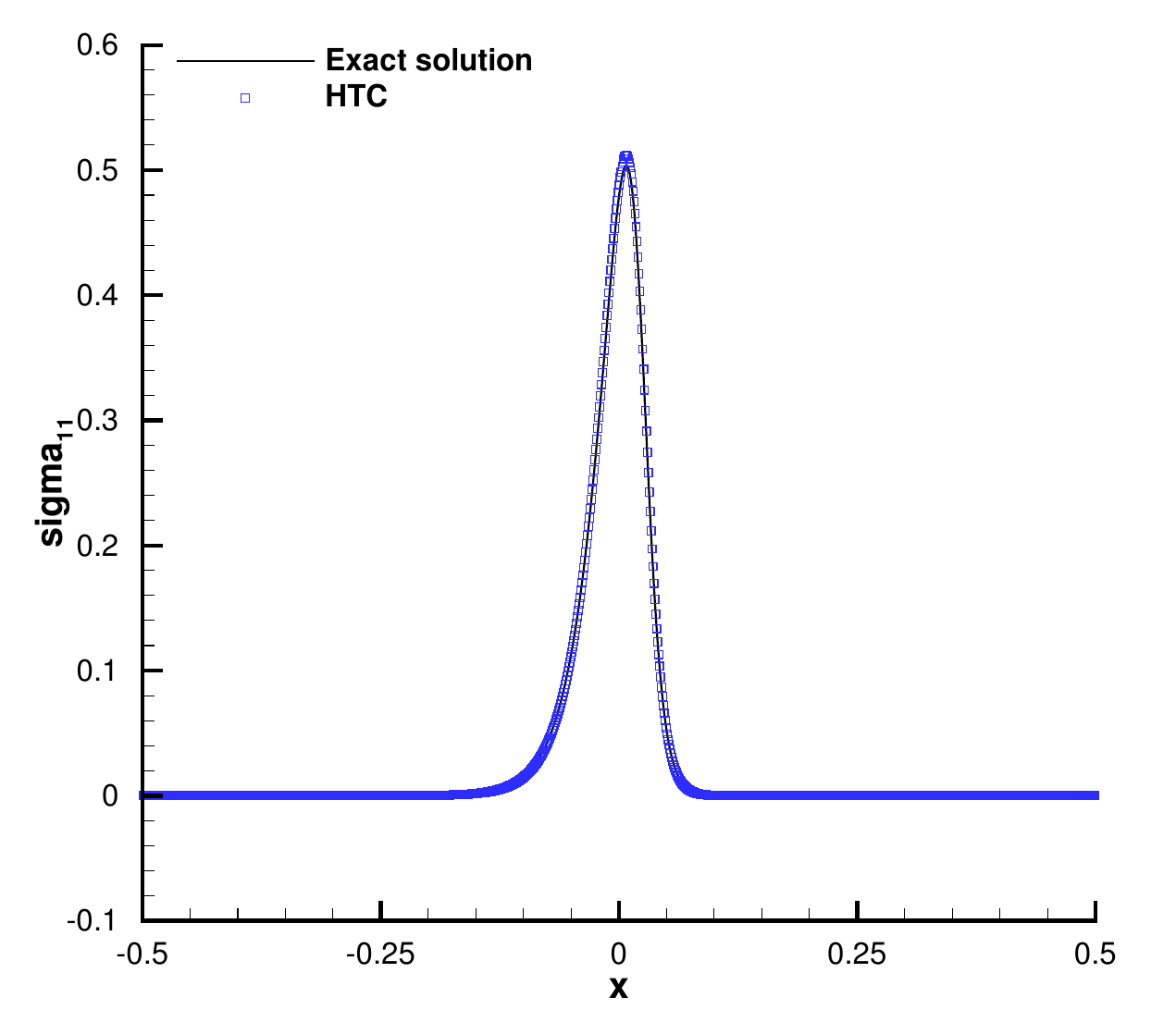}\qquad
	\includegraphics[trim= 14 10 27 12,clip,width=0.3\textwidth]{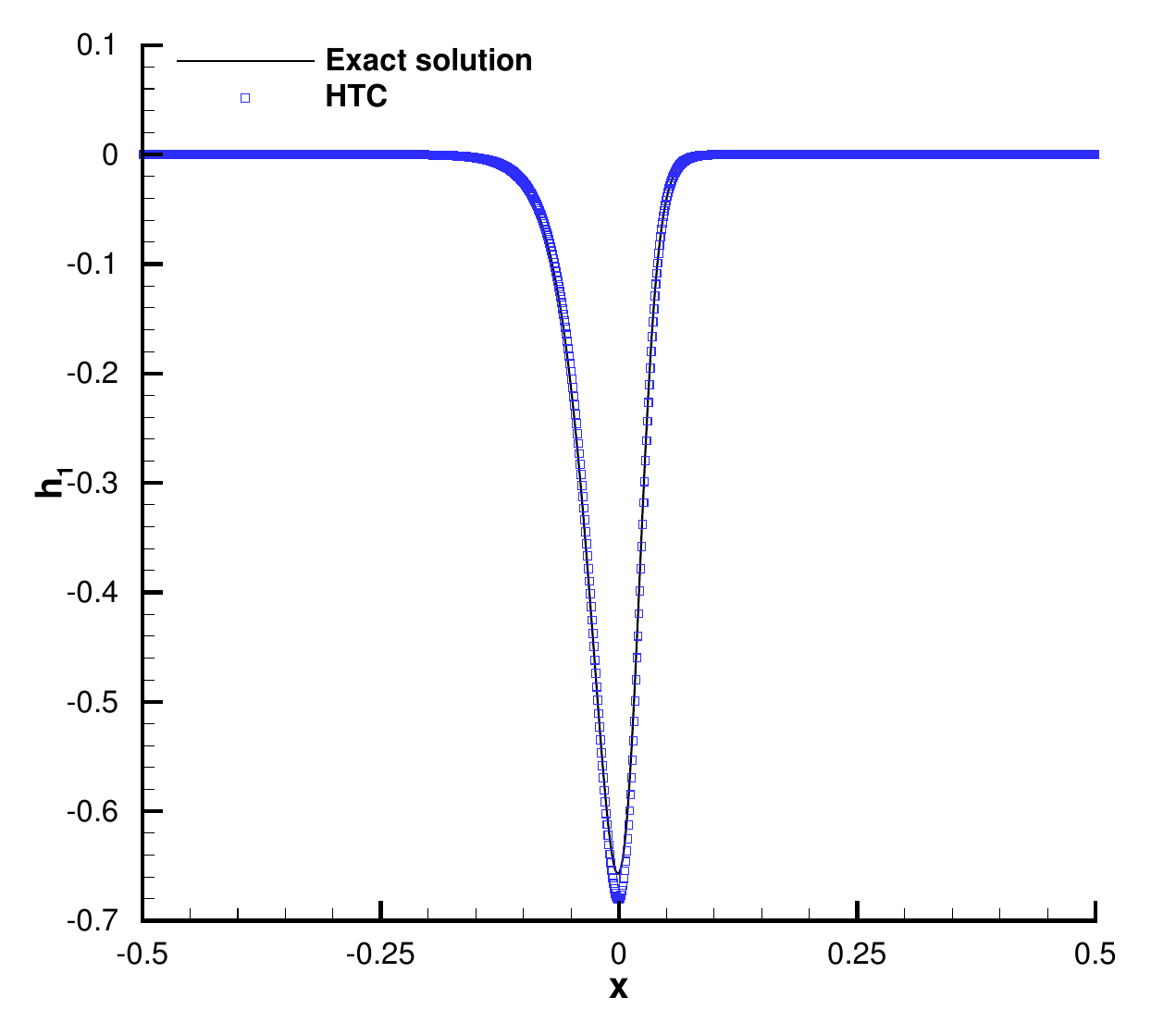}
	\caption{Viscous shock wave with $M_s=2$, $\mathrm{Re}_s=100$ and $\mathrm{Pr}=0.75$: density $\rho$ (left), stress component $\sigma^1_{\ 1}$ (center) and heat flux $h^1$ (right) at $t=0.25$, obtained with the HTC scheme on a mesh of $1024\times4$ cells and compared with the exact solution of the compressible Navier-Stokes equations.}
	\label{fig:VS}
\end{figure}

As a second test in the fluid limit we consider a stationary viscous shock wave with the shock Mach number $M_s = 2$ and the Prandtl number $\mathrm{Pr} = 0.75$, for which an exact solution of the compressible Navier-Stokes equations is available \cite{Becker1923}. The domain $\Omega = [-0.5, 0.5]^2$ is covered by $1024 \times 4$ cells, and the shock wave is centered at $x^1 = 0$. The fluid moves from left to right; the upstream state ($x^1 < 0$) is $\rho_L = 1$, $v^1_L = 2$, $v^2_L = v^3_L = 0$ and $p_L = 1/\gamma$, while the downstream state ($x^1 > 0$) follows from the Rankine-Hugoniot conditions as $\rho_R = 8/3$, $v^1_R = 0.75$, $v^2_R = v^3_R = 0$ and $p_R = 9/(2\gamma)$. At $t = 0$, $\rho$, $\mathbf{v}$ and $p$ are given by the exact Navier-Stokes profile, while $\mathbf{A} = \sqrt[3]{\rho}\,\mathbf{I}$ and $\mathbf{D} = \mathbf{B} = \mathbf{J} = 0$. The model parameters are $\gamma = 1.4$, $c_v = 2.5$, $c_s = c_h = 10$, $c_{sp} = \epsilon_0 = \mu_0 = 1$, $\rho_0 = 1$ and $\mu = 0.02$, which with the upstream sound speed $c_L = 1$ and the reference length $L=1$ gives the shock Reynolds number $\mathrm{Re}_s = \rho_L c_L M_s L/\mu = 100$. The relaxation parameters are $\tau_1 = 6\mu/(\rho_0\,c_s^2)$, $\tau_2 = \kappa/c_h^2$ with the heat conductivity $\kappa = \gamma\,c_v\mu/\mathrm{Pr}$, and $\tau_3 = 10^{-6}\tau_1$, and a constant numerical viscosity $\xi = 10^{-5}$ is used. The computation is carried out up to $t = 0.25$ with ARS(2,2,2) and a CFL number of $0.25$.
Figure~\ref{fig:VS} compares the numerical solution with the exact solution of the compressible Navier-Stokes equations for the density, the stress and the heat flux. 

\subsection{Riemann problems}\label{sec:RP}

We now consider five Riemann problems, which test the scheme on nonlinear waves in the fluid and in the solid limit of the model and, in the last case, with active torsion fields. All problems are computed on $\Omega=[-0.5,0.5]^2$ with transmissive boundary conditions. The initial discontinuity lies on the line $x = x_c$, with $x_c=-0.2$ for RP1 and $x_c=0$ otherwise. The initial states are given in Table~\ref{tab:iniRP} and the model parameters in Table~\ref{tab:parRP}; in all cases $\rho_0=1$, $\gamma=1.4$ and $c_s=1$. The remaining state variables are $\J=\B=\D=0$, apart from the component $B^{23}$ of RP5, which is $0.25$ in the left and $-0.25$ in the right state, and $\A=\rho^{1/3}\mathbf{I}$ for RP1--RP3, while $\A=\mathbf{I}$ in both states of RP4 and RP5; in all cases the initial states are therefore free of shear stress. RP1, RP2 and RP3 concern the fluid limit of the model, with $\tau_1 = 6\mu/(\rho_0 c_s^2)$ and the viscosity $\mu$ of Table~\ref{tab:parRP}, i.e. $\tau_1 = 6\cdot 10^{-6}$ for RP1 and RP2 and $\tau_1 = 3\cdot 10^{-4}$ for RP3, and with $\tau_3 = 10^{-6}\,\tau_1$; the heat conduction is switched off in RP1 and RP2, $c_h=0$ and $\tau_2=10^{20}$, while $\tau_2=10^{-6}$ in RP3. These three problems are integrated with ARS(2,2,2) and $\textnormal{CFL}=0.9$. RP4 and RP5 concern the solid limit, with $\tau_1 = 6\mu/(\rho_0 c_s^2) = 6\cdot 10^{20}$ and $\tau_2=\tau_3=10^{20}$, and they are integrated with the seventh order Runge-Kutta method and $\textnormal{CFL}=0.5$. In RP2 and RP4 the torsion fields are switched off, $c_{sp}=0$ and $\epsilon_0=\mu_0=10^{20}$.
\begin{table}[!h]
	\centering
	\begin{tabular}{l|cccccccc}
		\hline
		RP& $ \rho^L $ & $ u^L $ & $ v^L $ & $ p^L $ & $ \rho^R $ & $ u^R $ & $ v^R $ & $ p^R $\\
		\hline
		RP1 & 1 & 0.75 & 0  & 1 & 0.125 & 0 & 0 & 0.1\\
		RP2 & 1 & -2 & 0 & 0.4 & 1 & 2 & 0 & 0.4\\
		RP3 & 1 & 0 &-0.2 & 1 & 0.5 & 0 & 0.2& 0.5\\
		RP4 & 1 & 0 &-0.2 & 1 & 0.5 & 0 & 0.2& 0.5\\
		RP5 & 1 & 0 &-0.2 & 1 & 0.5 & 0 & 0.2& 0.5\\
		\hline
	\end{tabular}
	\caption{Initial left (L) and right (R) states of the density $ \rho$, of the velocity $ \vv=(v^1,v^2,v^3)=(u,v,0) $ and of the pressure $ p $ of the five Riemann problems.}
	\label{tab:iniRP}
\end{table}
\begin{table}[!h]
\centering
\begin{tabular}{l|ccccccc}
	\hline
	RP& $ \mu $ & $ c_v $  & $ c_h $ & $ c_{sp} $ & $ \epsilon_0 $ & $ \mu_0 $ & $ \xi $\\
	\hline
	RP1 & $ 10^{-6} $ & 1 & 0 & 1 & 1 & 1 & $2.5\cdot 10^{-4}$\\
	RP2 & $ 10^{-6} $ & 3.5 & 0 & 0 & $10^{20}$ & $10^{20}$ & $10^{-5}$\\
	RP3 & $ 5\cdot 10^{-5} $ & 1 &1 & 1 & 1 & 1 & $1.25\cdot 10^{-4}$\\
	RP4 & $ 10^{20} $ & 1 & 1 & 0 & $10^{20}$ & $10^{20}$ & $10^{-4}$\\
	RP5 & $ 10^{20} $ & 1 & 1 & 3 & 3/8 & 3/8 & $10^{-4}$\\
	\hline
\end{tabular}
\caption{Model parameters and constant numerical viscosity $\xi$ of the five Riemann problems.}
\label{tab:parRP}
\end{table}

\begin{figure}[htpb]
	\centering
	\includegraphics[trim= 12 11 16 11,clip,width=0.45\textwidth]{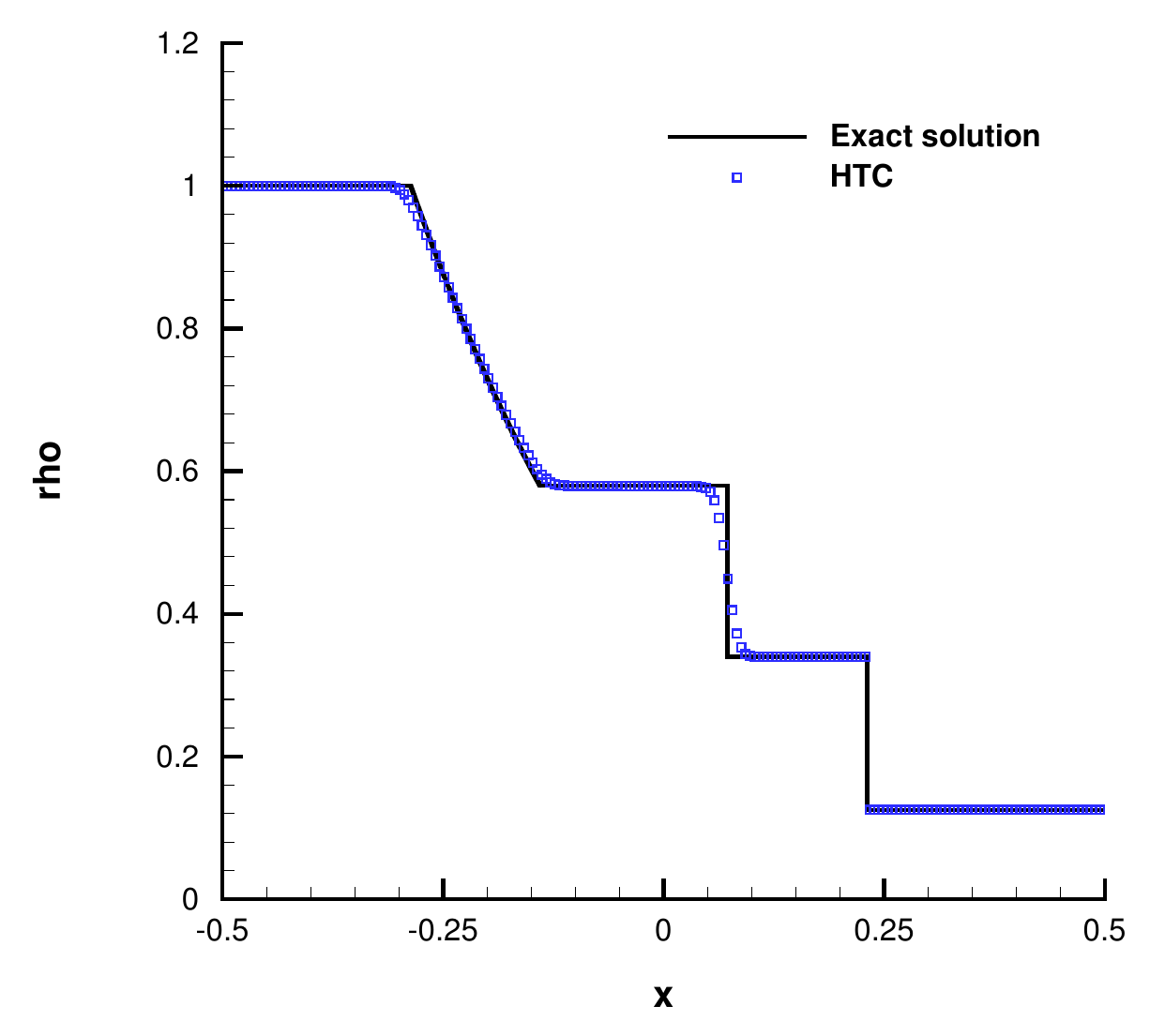}\qquad
	\includegraphics[trim= 12 11 16 11,clip,width=0.45\textwidth]{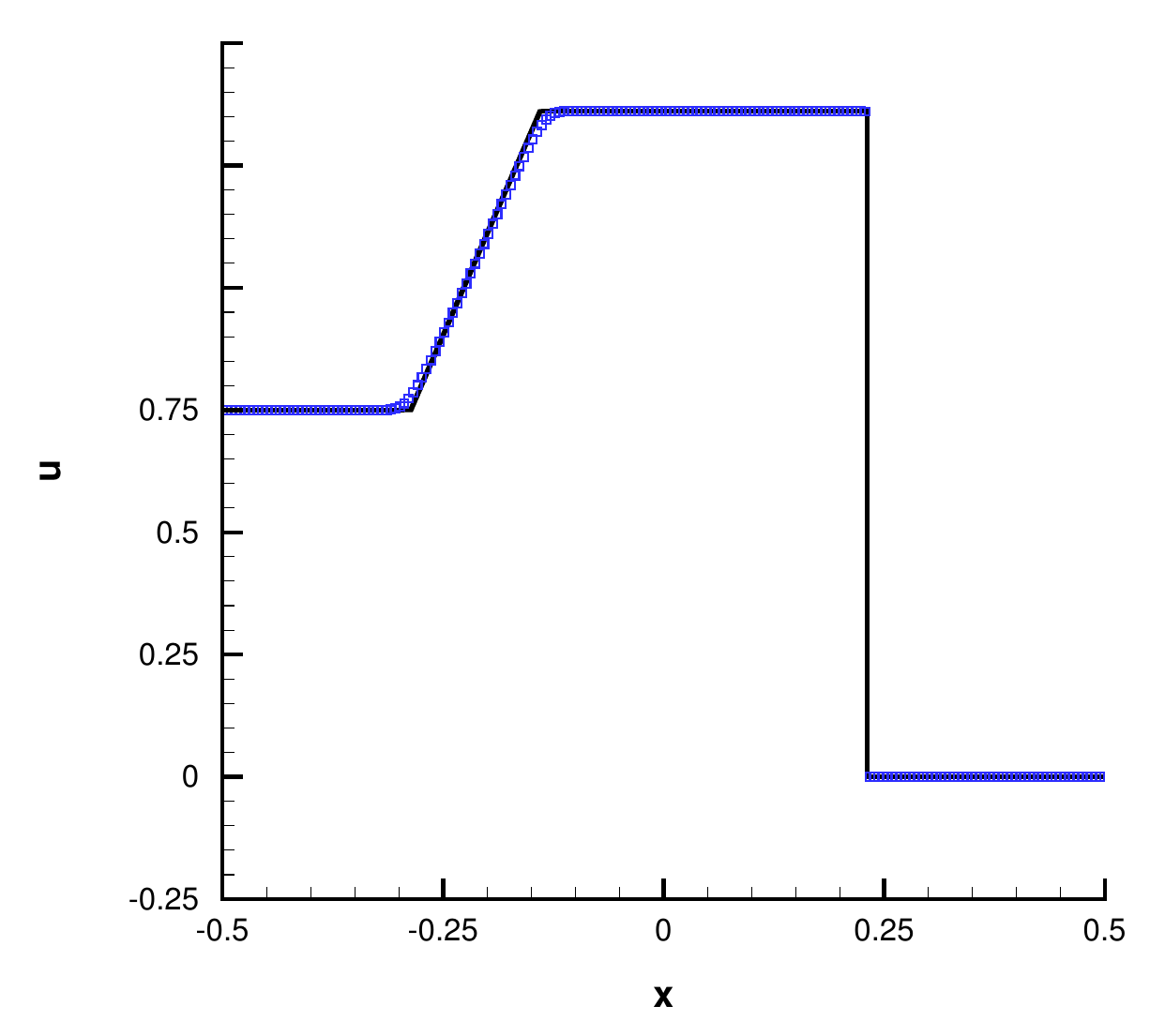}\\
	\includegraphics[trim= 12 11 16 11,clip,width=0.45\textwidth]{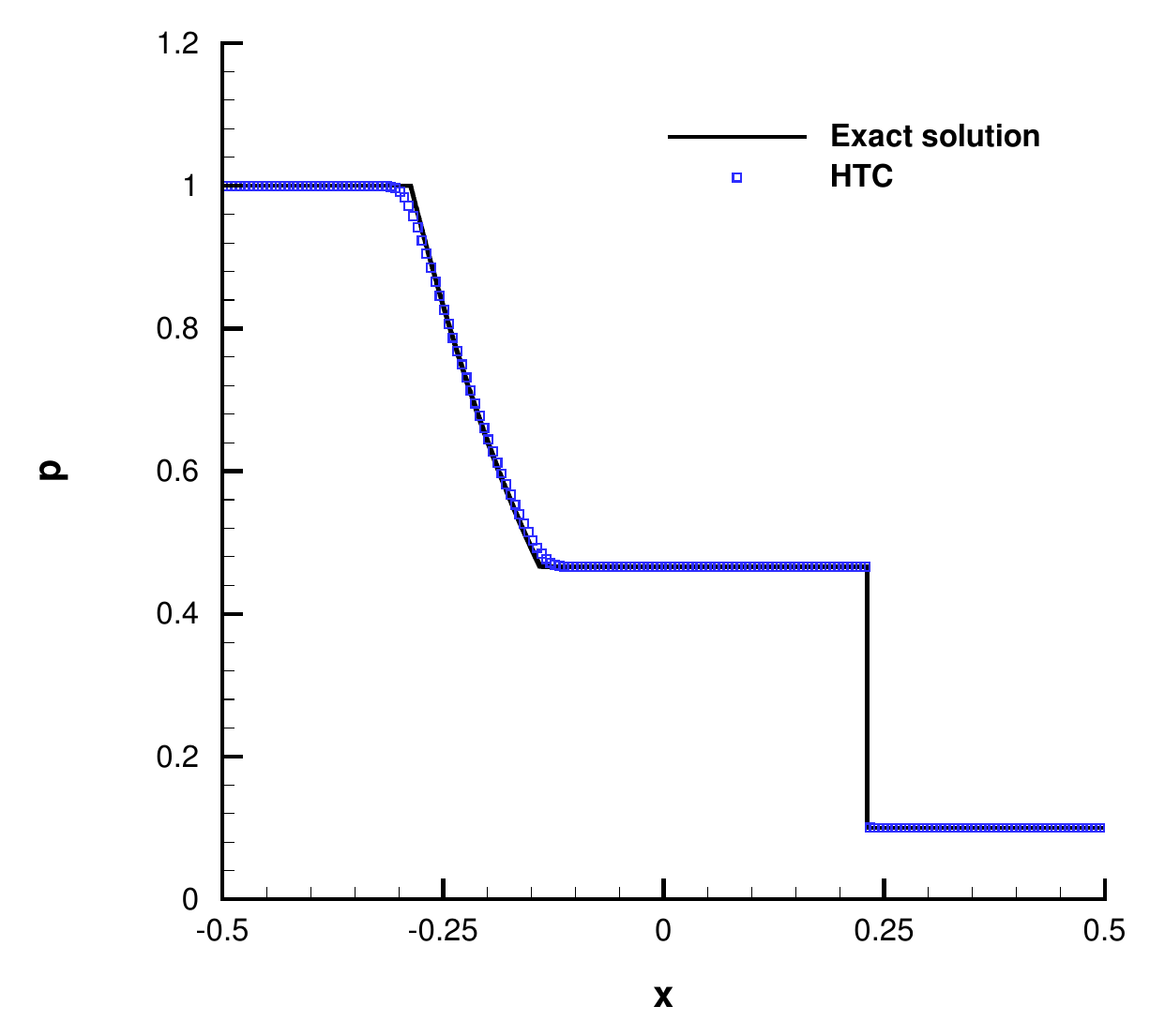}\qquad
	\includegraphics[trim= 12 11 16 11,clip,width=0.45\textwidth]{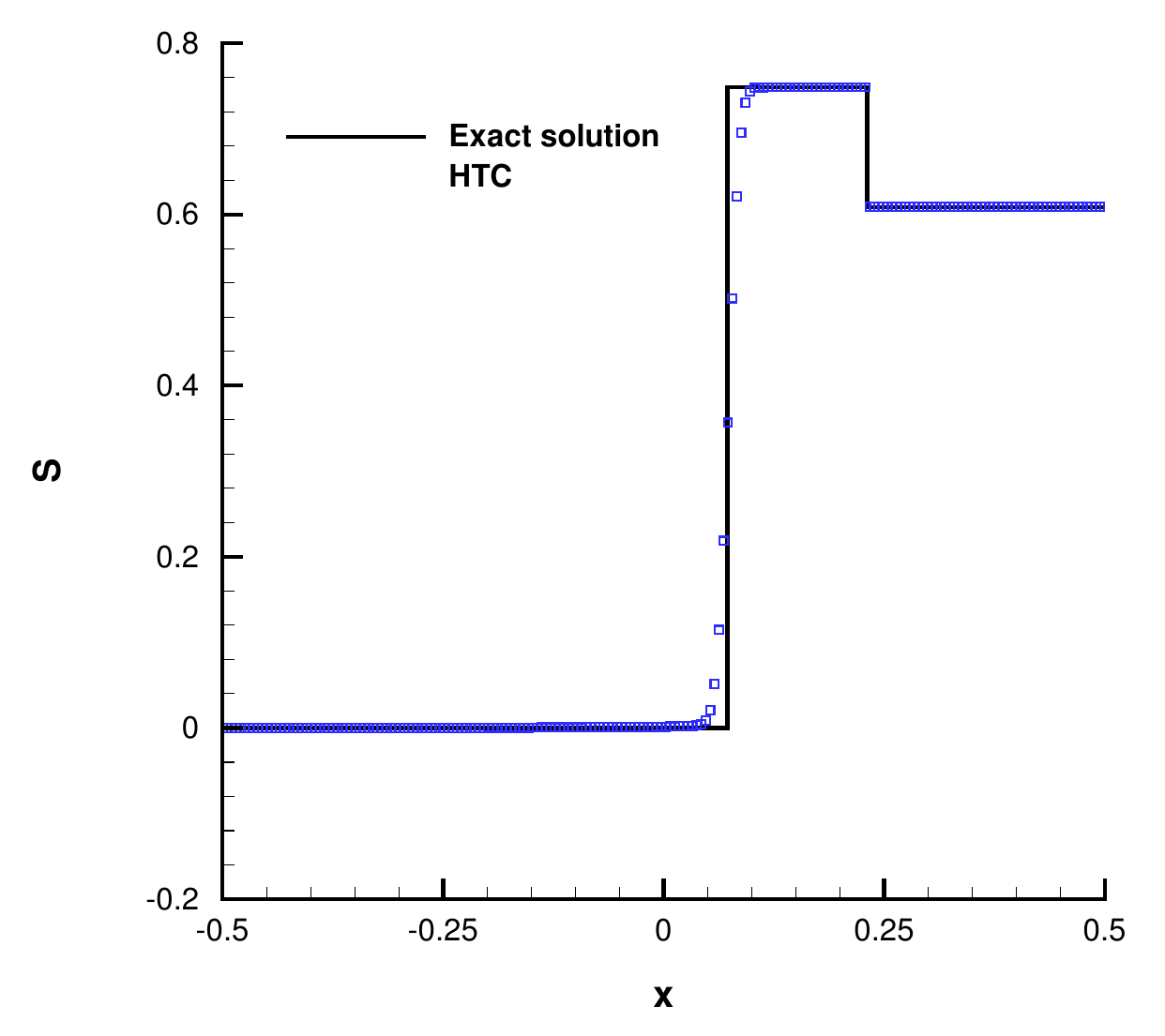}
	\caption{Riemann problem RP1: numerical solution of the extended GPR model obtained with the HTC scheme and ARS(2,2,2) on a mesh of $ 4096\times4 $ cells (symbols) and exact solution of the compressible Euler equations (lines) at $ t=0.2 $. Density $ \rho $ (top left), velocity component $ v^1 $ (top right), pressure $ p $ (bottom left) and entropy $ S $ (bottom right).}
	\label{fig:RPsonic}
\end{figure}

\begin{figure}[htpb]
	\centering
	\includegraphics[trim= 12 11 16 11,clip,width=0.3\textwidth]{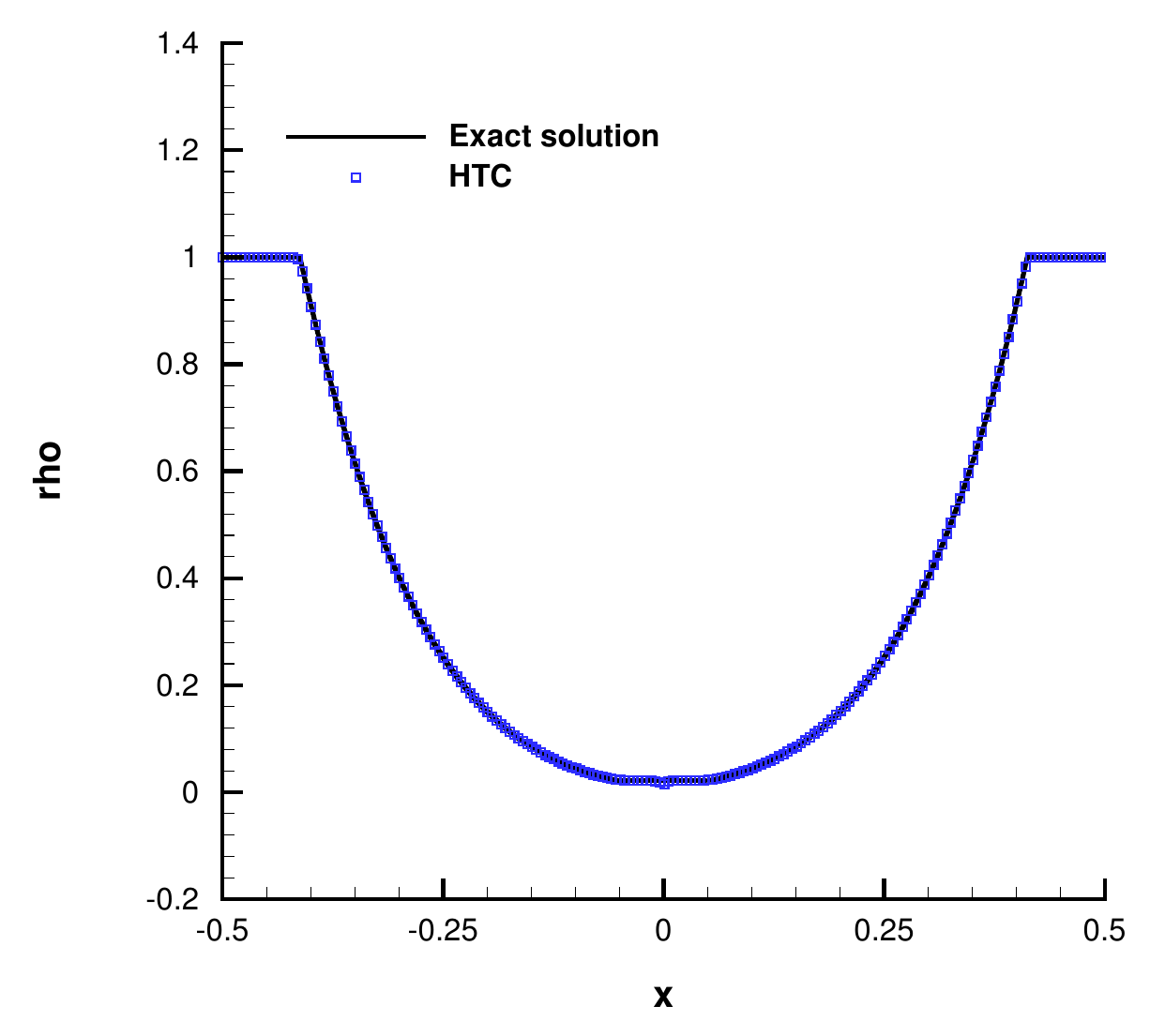}\qquad
	\includegraphics[trim= 12 11 16 11,clip,width=0.3\textwidth]{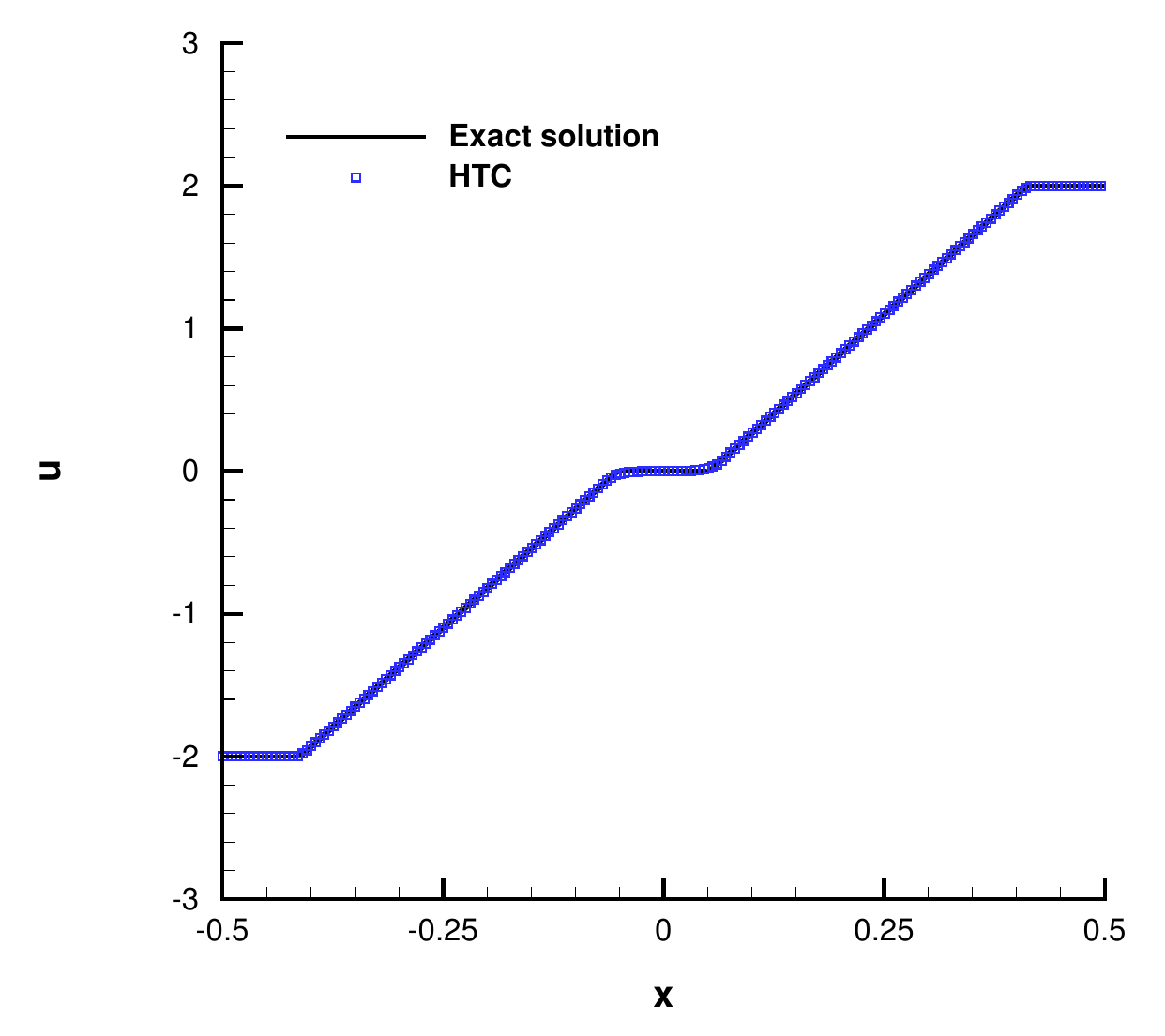}\qquad
	\includegraphics[trim= 12 11 16 11,clip,width=0.3\textwidth]{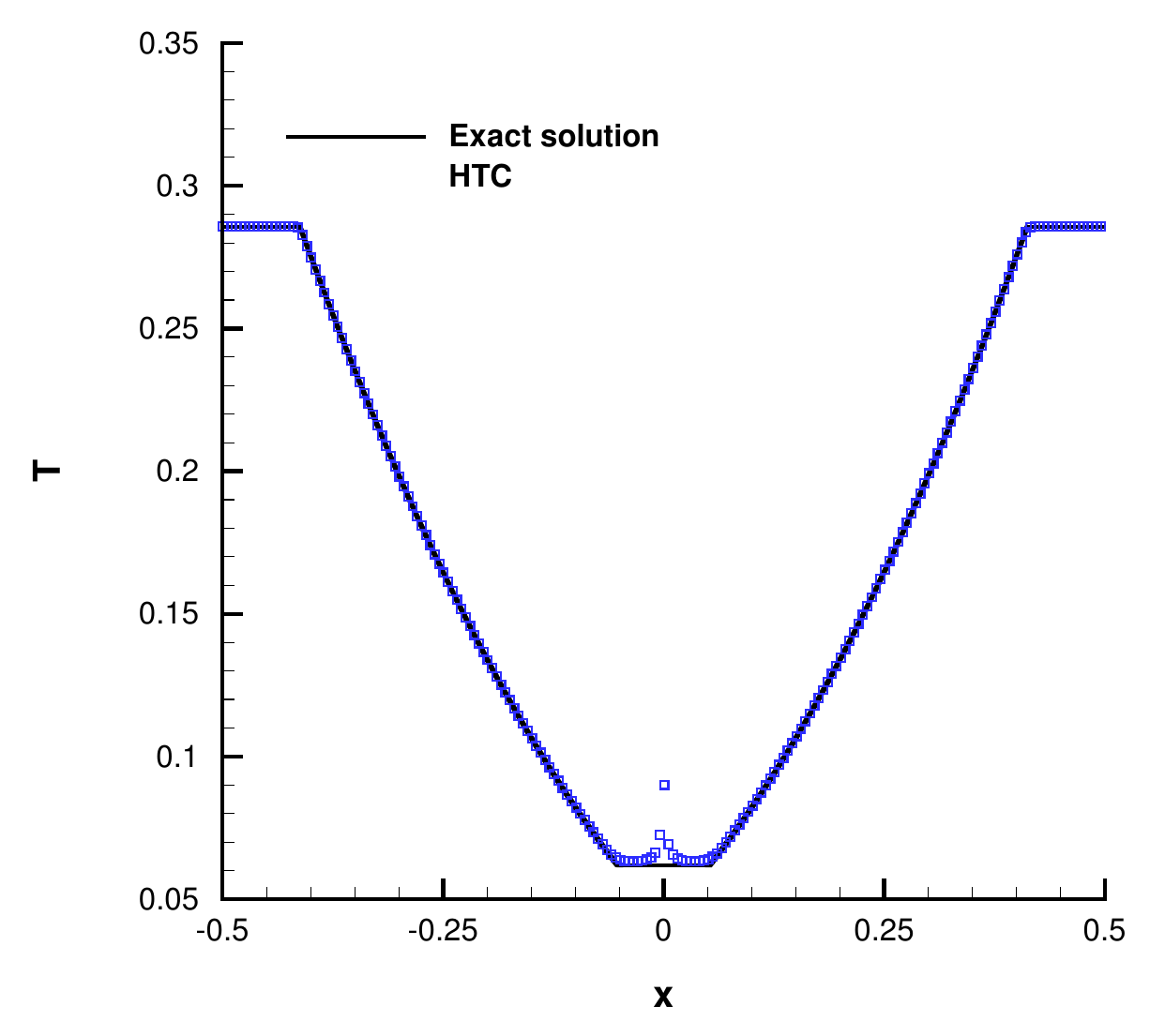}
	\caption{Riemann problem RP2 (123 problem): numerical solution of the extended GPR model obtained with the HTC scheme and ARS(2,2,2) on a mesh of $ 8192\times4 $ cells (symbols) and exact solution of the compressible Euler equations (lines) at $ t=0.15 $. Density $ \rho $ (left), velocity component $ v^1 $ (center) and temperature $ T $ (right).}
	\label{fig:RP123}
\end{figure}

RP1 is the Riemann problem with a sonic rarefaction of Toro \cite{ToroBook} and RP2 is the classical 123 problem. Since $\tau_1$ and $\tau_3$ are small, both are compared with the exact solution of the Riemann problem of the compressible Euler equations \cite{ToroBook}, see Figures~\ref{fig:RPsonic} and~\ref{fig:RP123}.

\begin{figure}[htpb]
	\centering
	\includegraphics[trim= 12 11 16 11,clip,width=0.3\textwidth]{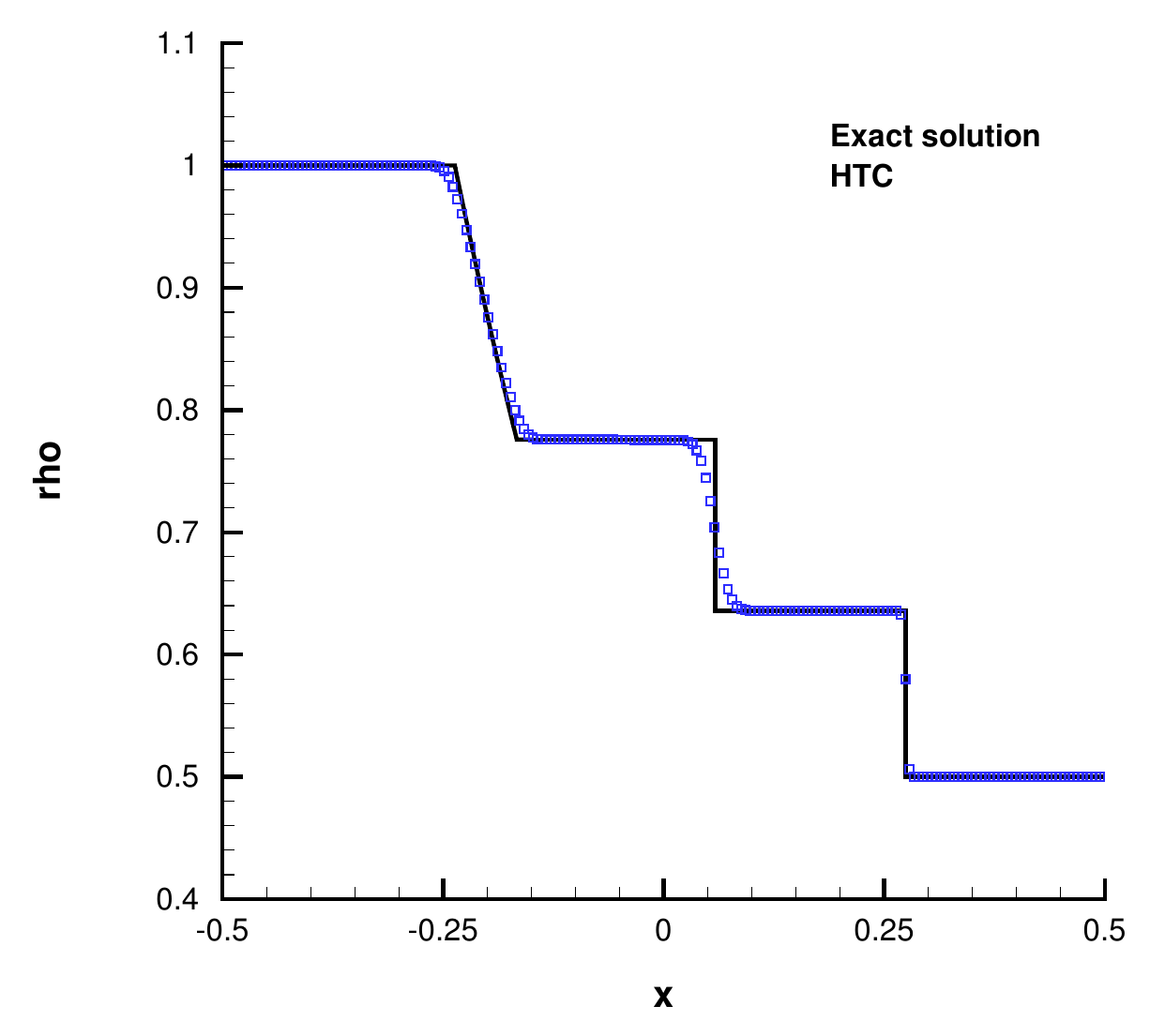}\qquad
	\includegraphics[trim= 12 11 16 11,clip,width=0.3\textwidth]{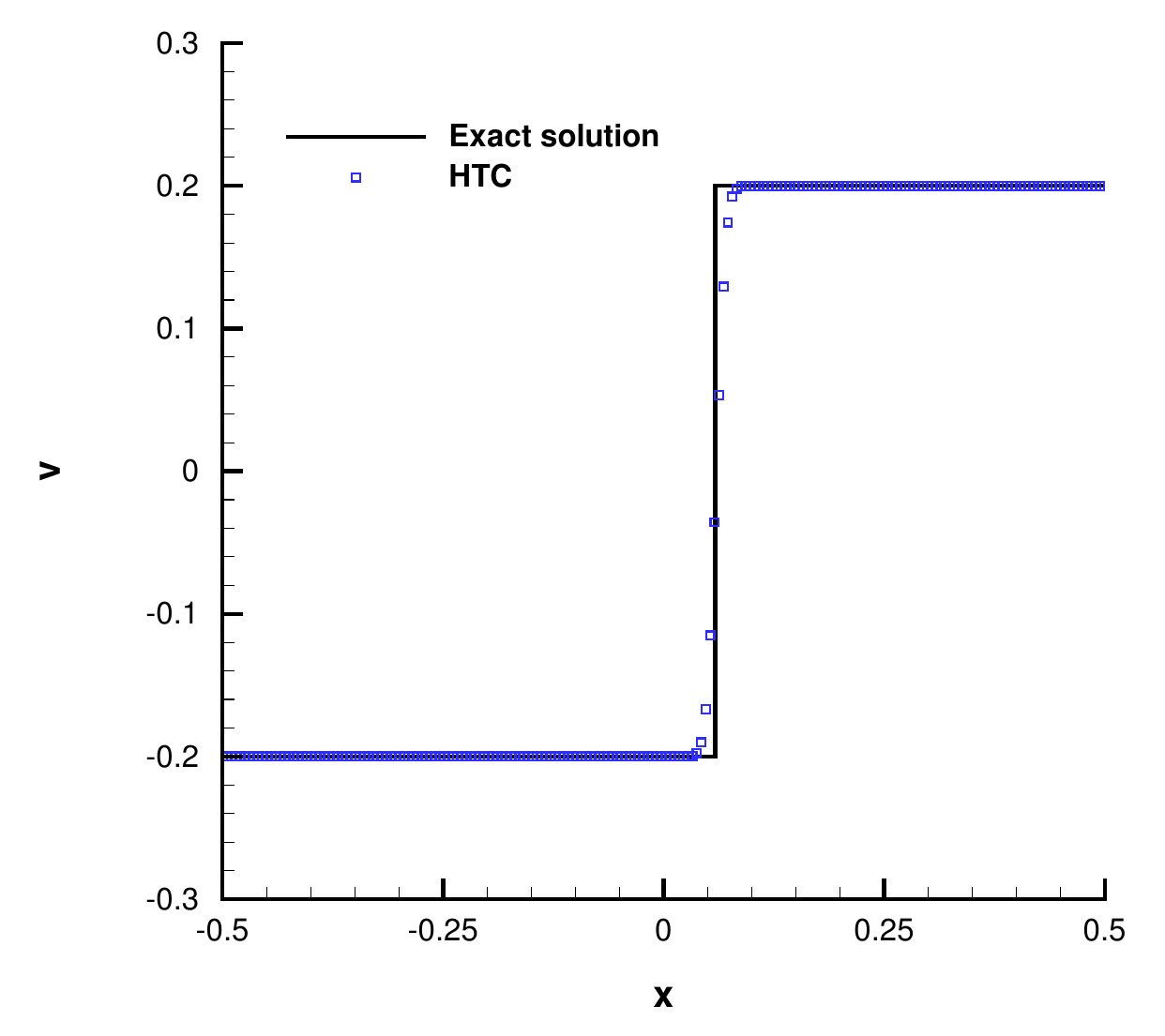}\qquad
	\includegraphics[trim= 12 11 16 11,clip,width=0.3\textwidth]{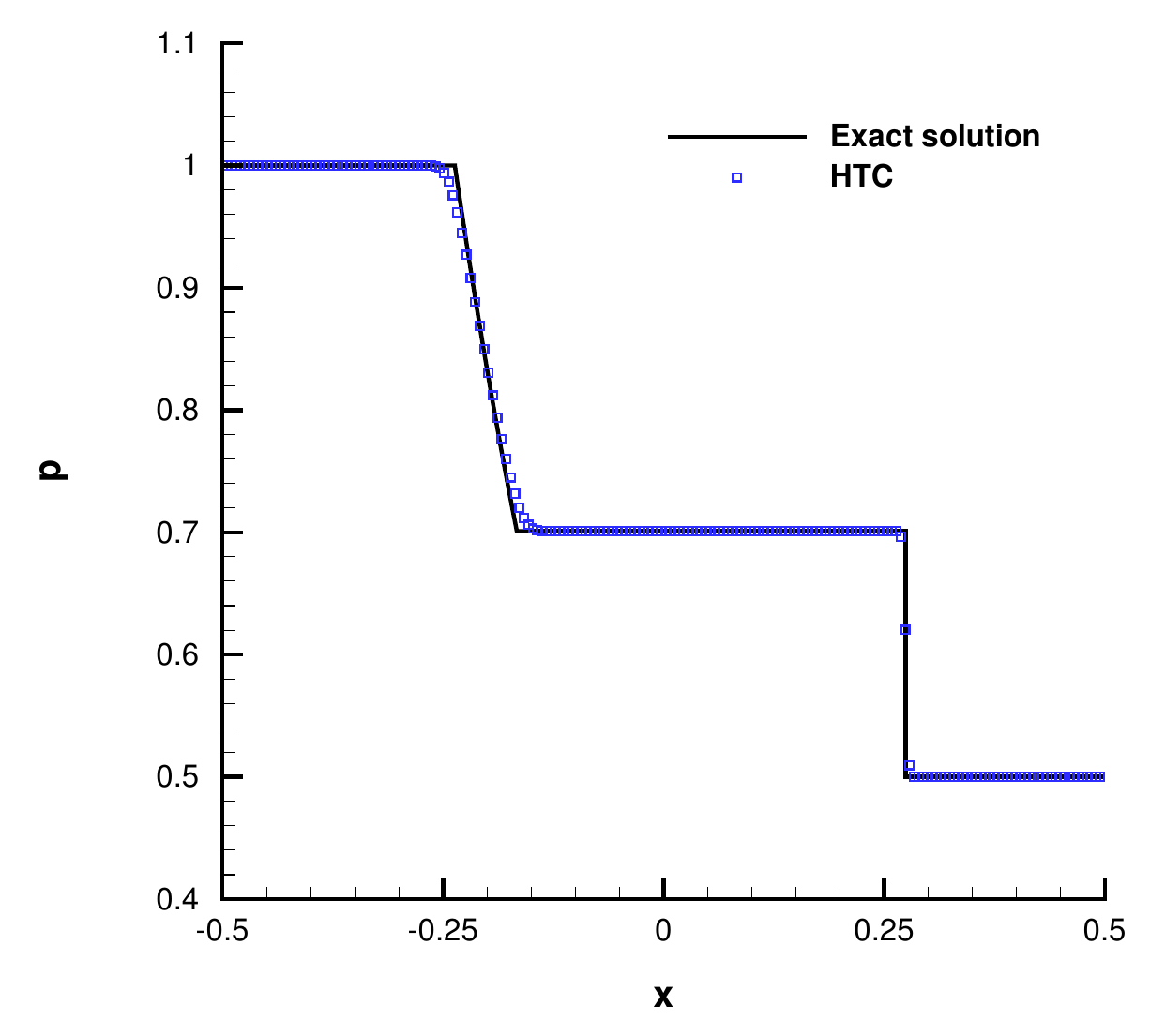}
	\caption{Riemann problem RP3 in the fluid limit with the viscosity $ \mu =5\cdot 10^{-5} $: numerical solution obtained with the HTC scheme and ARS(2,2,2) on a mesh of $ 8192\times8 $ cells (symbols) and exact solution of the compressible Euler equations (lines) at $ t=0.2 $. Density $ \rho $ (left), velocity component $ v $ (center) and pressure $ p $ (right).}
	\label{fig:RPfluid}
\end{figure}

\begin{figure}[htpb]
	\centering
	\includegraphics[trim= 12 11 16 11,clip,width=0.3\textwidth]{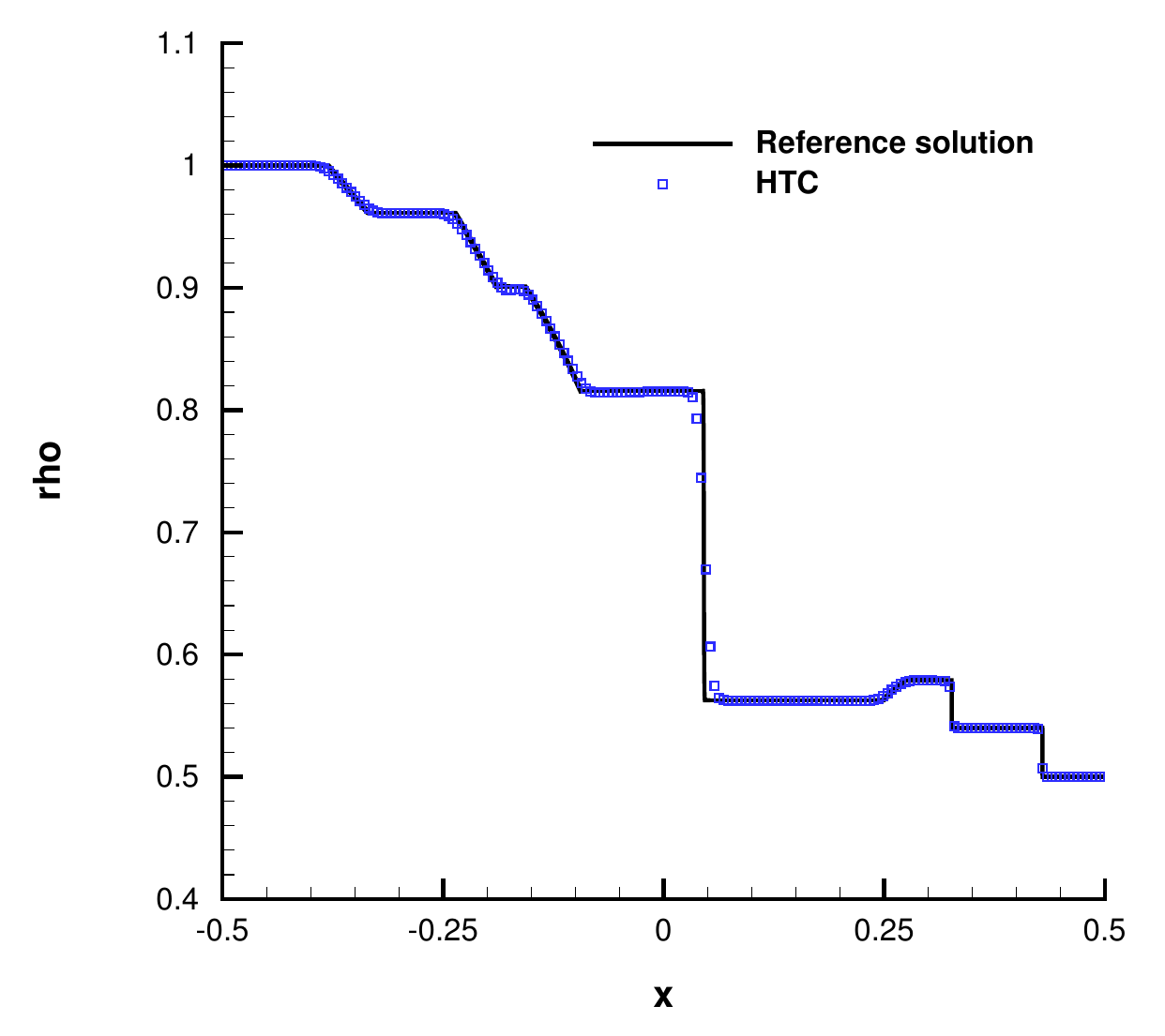}\qquad
	\includegraphics[trim= 12 11 16 11,clip,width=0.3\textwidth]{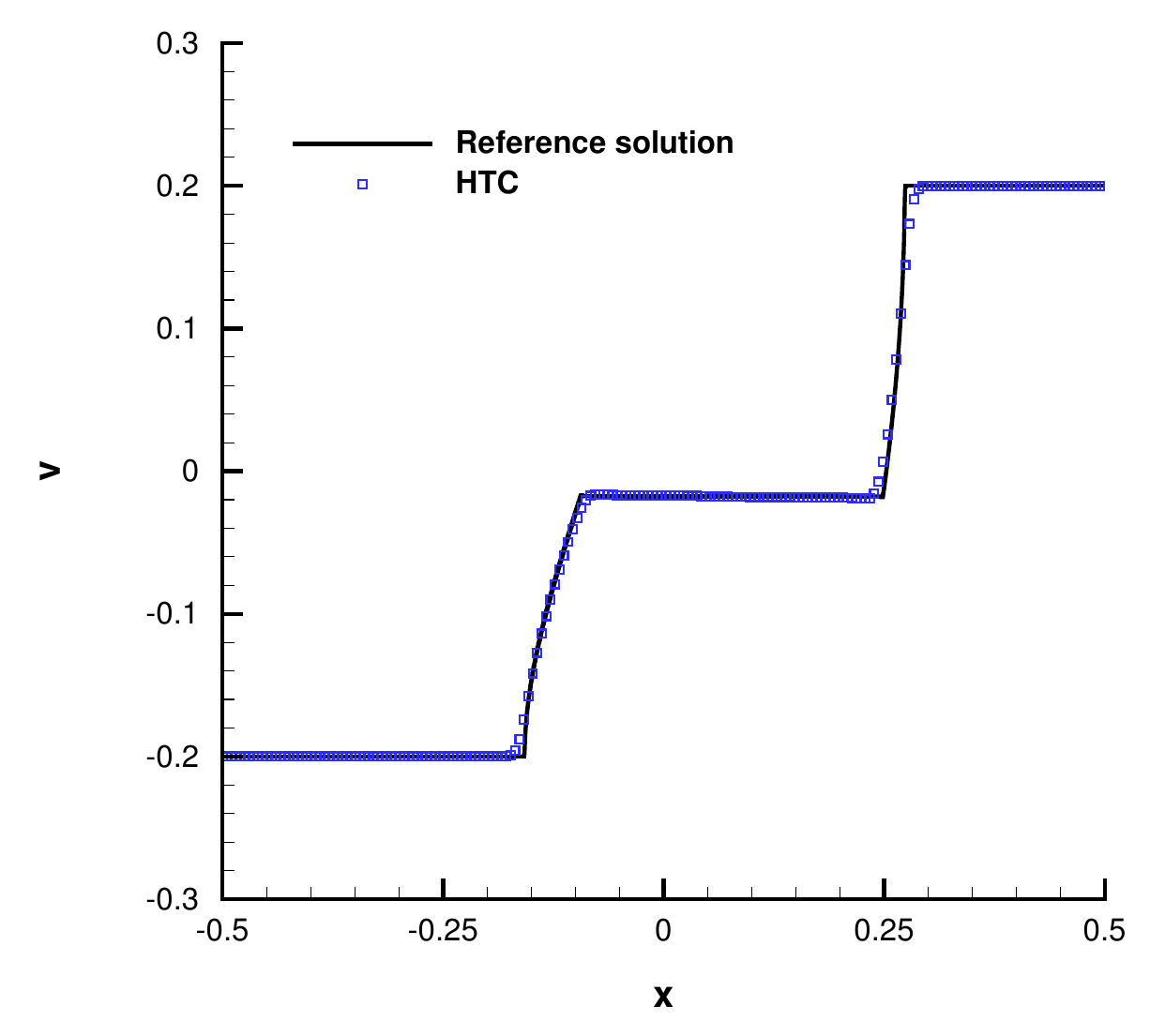}\qquad
	\includegraphics[trim= 12 11 16 11,clip,width=0.3\textwidth]{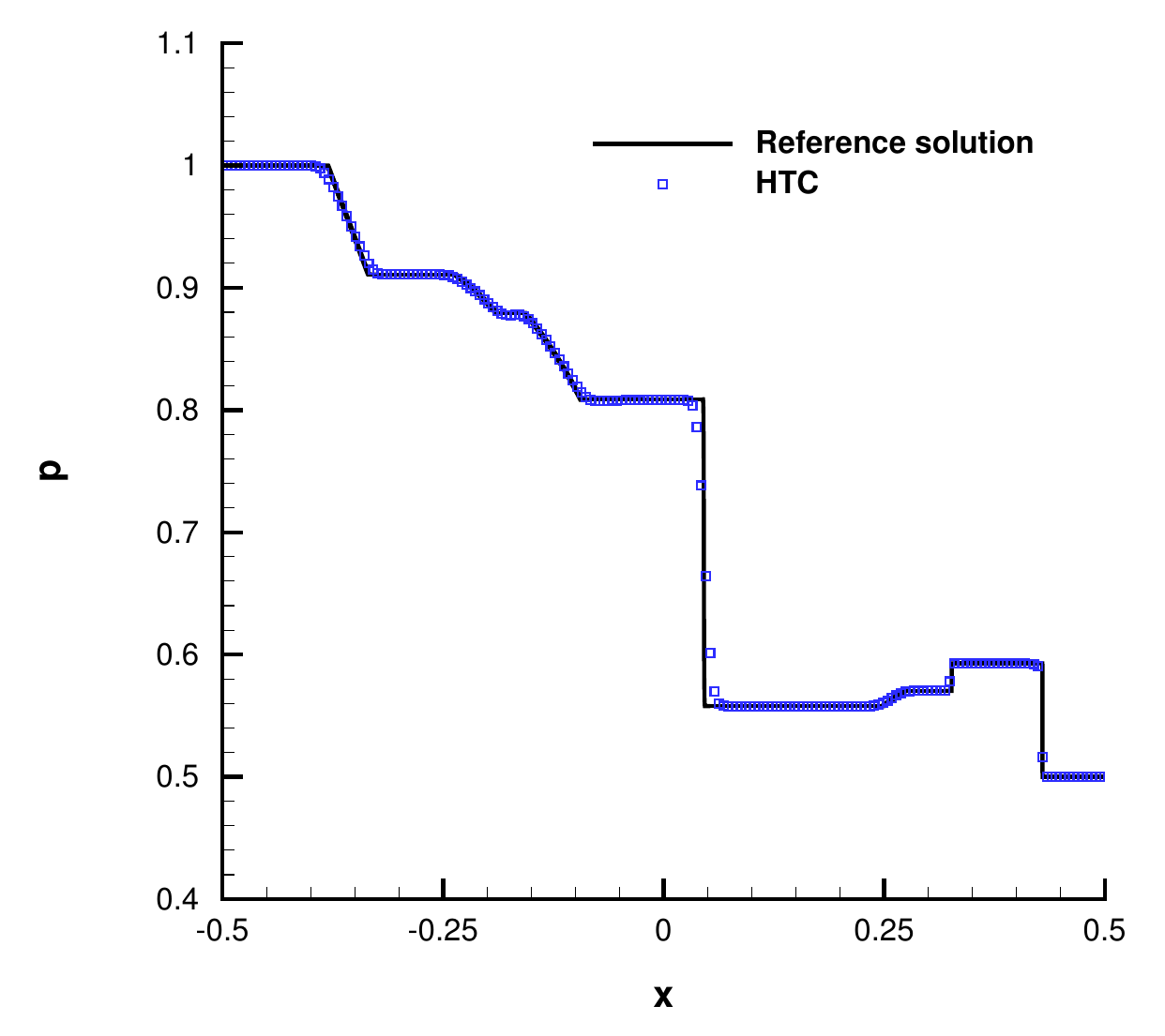}
	\caption{Riemann problem RP4 in the solid limit: numerical solution obtained with the HTC scheme and the seventh order Runge-Kutta method on a mesh of $ 2048\times8 $ cells (symbols) and reference solution computed with a MUSCL-Hancock scheme on a mesh of $128000$ cells (lines) at $ t=0.2 $. Density $ \rho $ (left), velocity component $ v $ (center) and pressure $ p $ (right).}
	\label{fig:RPsolid}
\end{figure}

RP3 and RP4 are the same Riemann problem with shear velocities, computed in the fluid limit (RP3) and in the solid limit (RP4). The reference solution of RP4 is the numerical solution of the homogeneous model, $\tau_{1,2,3} \to \infty$, obtained with a completely independent method, a classical second order MUSCL-Hancock finite volume scheme \cite{HTCGPR}, on a fine mesh of $128000$ cells, while RP3 is compared with the exact solution of the Riemann problem of the compressible Euler equations, in which the tangential velocity $v$ is a passive scalar, see Figures~\ref{fig:RPfluid} and~\ref{fig:RPsolid}.

\begin{figure}[htpb]
	\centering
	\includegraphics[trim= 12 11 16 11,clip,width=0.3\textwidth]{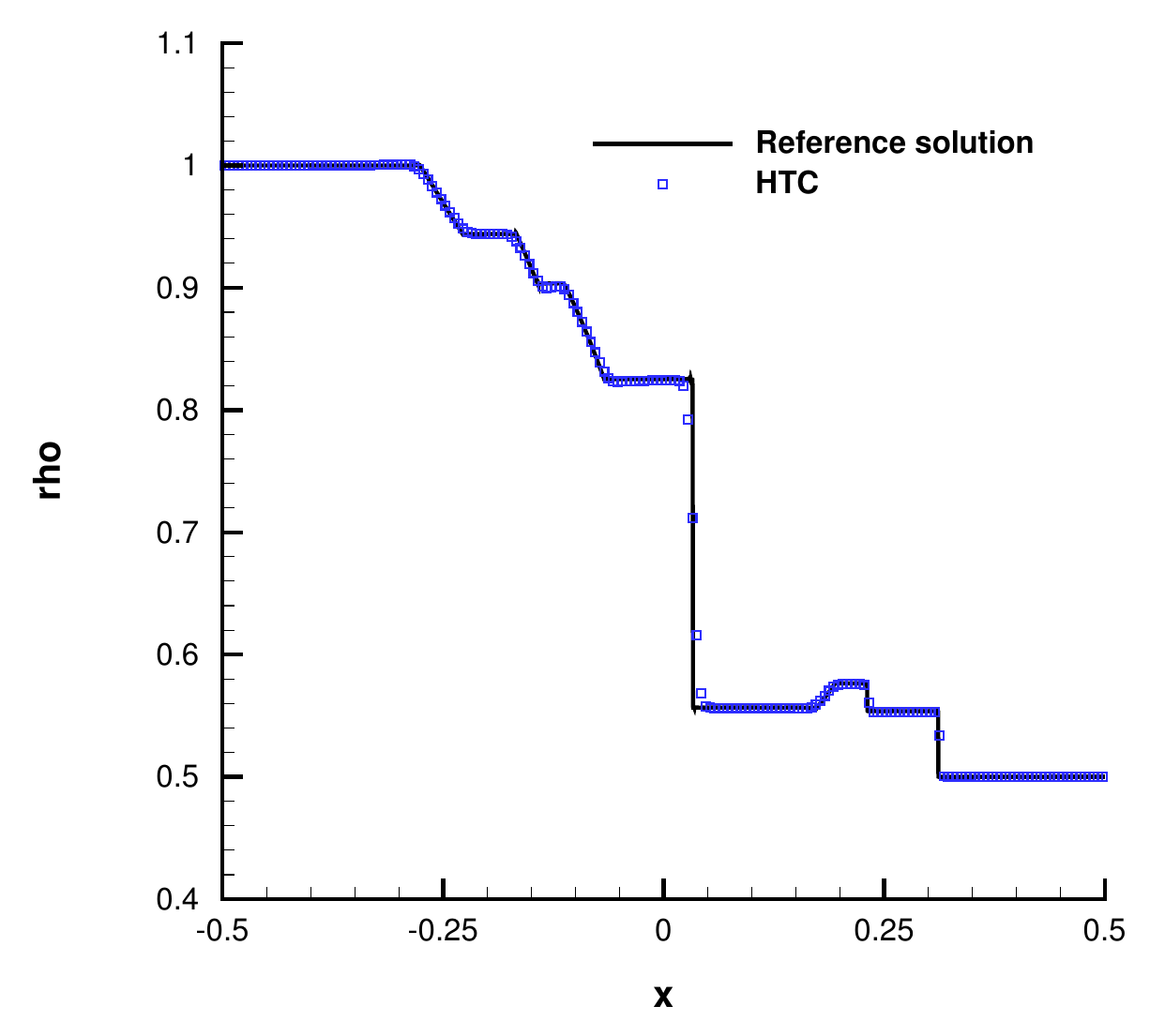}\qquad
	\includegraphics[trim= 12 11 16 11,clip,width=0.3\textwidth]{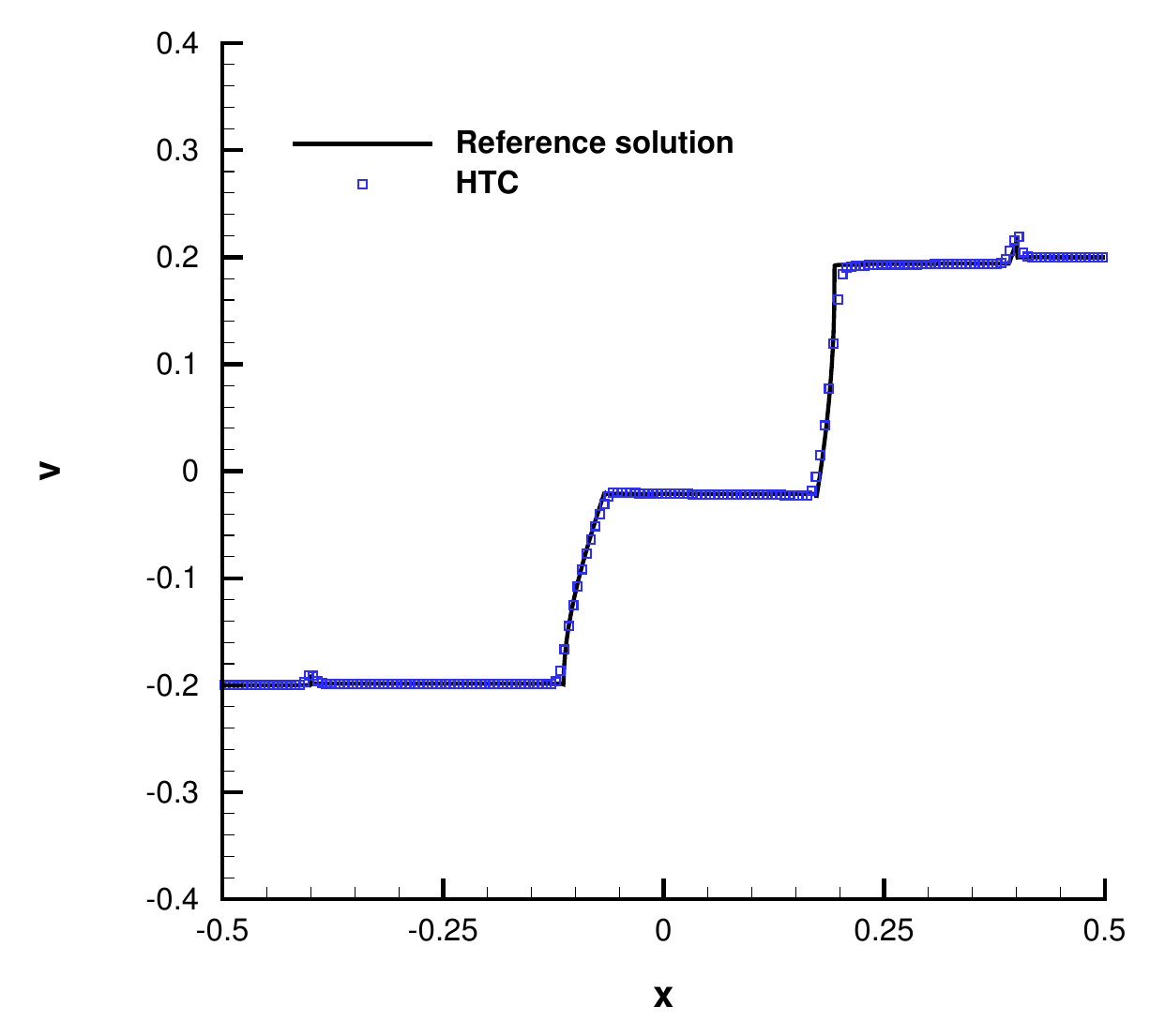}\qquad
	\includegraphics[trim= 12 11 16 11,clip,width=0.3\textwidth]{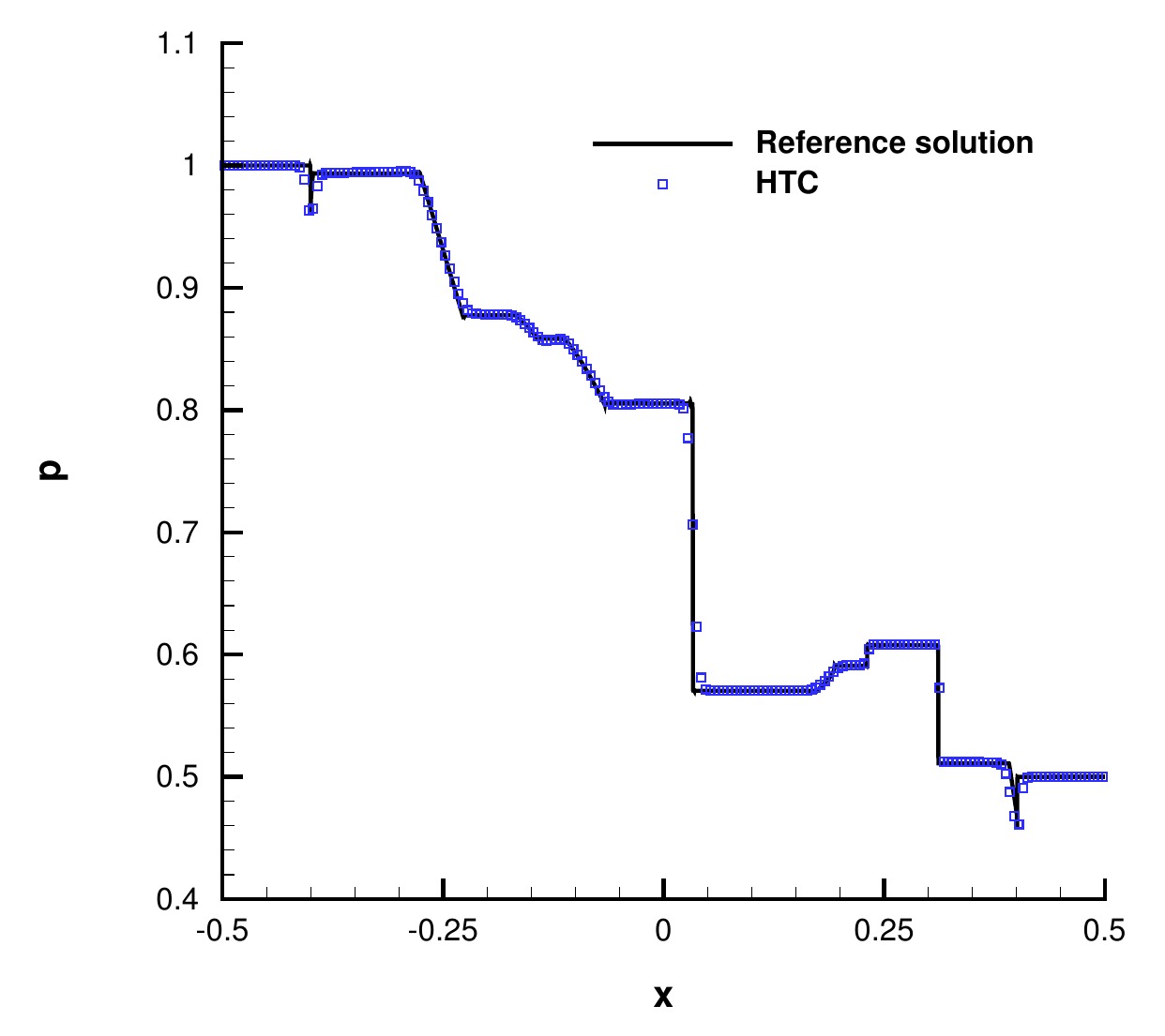}
	\caption{Riemann problem RP5 with a jump of $B^{23}$: numerical solution obtained with the HTC scheme and the seventh order Runge-Kutta method on a mesh of $ 3200\times4 $ cells (symbols) and reference solution computed with a finite volume ADER scheme on a mesh of $ 6400\times4 $ cells (lines) at $ t=0.15 $. Density $ \rho $ (left), velocity component $ v $ (center) and pressure $ p $ (right).}
	\label{fig:RP5}
\end{figure}

RP5 is RP4 with a jump of the torsion field component $B^{23}$, which activates the torsion fields; since $\den^t=1/12$ in both initial states, their hydrodynamic pressures are $11/12$ and $5/12$. The reference solution of RP5 has been computed by solving \eqref{eq:GPR3} with a finite volume ADER scheme \cite{DGLimiter1,SWETurbulence}, with a reconstruction of polynomial degree three, a Rusanov-type flux and a subcell limiter, on a mesh of $6400\times 4$ cells. The solution contains nine waves, see Figure~\ref{fig:RP5}, whose speeds are listed in Table~\ref{tab:RP5speeds}. They have been measured by a linear fit of the positions of the waves at $t=0.05$, $0.10$ and $0.15$, taken at the equal-area centre of the jump of $B^{23}$ for the torsional waves, at the point of maximum gradient for the contact discontinuity and the shocks, and where the solution deviates by one per cent from the adjacent constant states for the edges of the rarefactions. They are compared with the characteristic speeds of the adjacent constant states, i.e. with the eigenvalues in the $x$ direction of the quasilinear form of \eqref{eq:GPR3}, computed numerically from the fluxes and the nonconservative products of the scheme, and with the Rankine-Hugoniot speeds of the jumps. The torsional waves carry the jumps of $B^{23}$ and ${D_{2}}^{2}$ and travel, as their Rankine-Hugoniot speeds, at $\pm1/\sqrt{\epsilon_0\mu_0}=\pm8/3$ of \eqref{eq:torsional_speeds} within $0.1\%$, while the characteristic speeds of the adjacent states are slightly smaller owing to the coupling with $\M$ and $\A$. The edges of the rarefactions agree with the characteristic speeds up to the smearing by the numerical viscosity, the contact discontinuity moves with the velocity $u$ of the adjacent states, and the two shocks satisfy the Rankine-Hugoniot conditions and the Lax entropy conditions. The torsional speeds $-c_{sp}/2\pm1/\sqrt{\epsilon_0\mu_0} = -4.17$ and $1.17$ of \eqref{eq:torsional_speeds} belong to the components $B^{12}$, $B^{13}$, ${D_{1}}^{2}$ and ${D_{1}}^{3}$, which vanish initially and remain zero, so that the corresponding waves are not excited.
\begin{table}[!h]
	\centering
	\begin{tabular}{l|ccc}
		\hline
		wave & measured speed & characteristic speeds & Rankine-Hugoniot speed \\
		\hline
		torsional wave & $-2.667$ & $-2.647$, $-2.652$ & $-2.667$ \\
		fast rarefaction & $-1.86$, $-1.48$ & $-1.84$, $-1.52$ & \\
		slow rarefaction & $-1.15$, $-0.92$ & $-1.11$, $-0.94$ & \\
		shear rarefaction & $-0.79$, $-0.43$ & $-0.75$, $-0.45$ & \\
		contact discontinuity & $0.223$ & $0.221$, $0.220$ & \\
		shear rarefaction & $1.13$, $1.35$ & $1.16$, $1.29$ & \\
		slow shock & $1.548$ & $1.617$, $1.469$ & $1.552$ \\
		fast shock & $2.086$ & $2.380$, $1.780$ & $2.086$ \\
		torsional wave & $2.664$ & $2.613$, $2.628$ & $2.664$ \\
		\hline
	\end{tabular}
	\caption{Riemann problem RP5: speeds of the nine waves measured in the numerical solution (left and right edge for the rarefactions), characteristic speeds of the constant states on the left and on the right of every wave, and Rankine-Hugoniot speeds of the jumps between these states. Fast and slow refer to the coupled acoustic and thermal waves of \eqref{eq:eigvals}.}
	\label{tab:RP5speeds}
\end{table}

\begin{figure}[htpb]
	\centering
	\includegraphics[trim= 12 10 12 11,clip,width=0.45\textwidth]{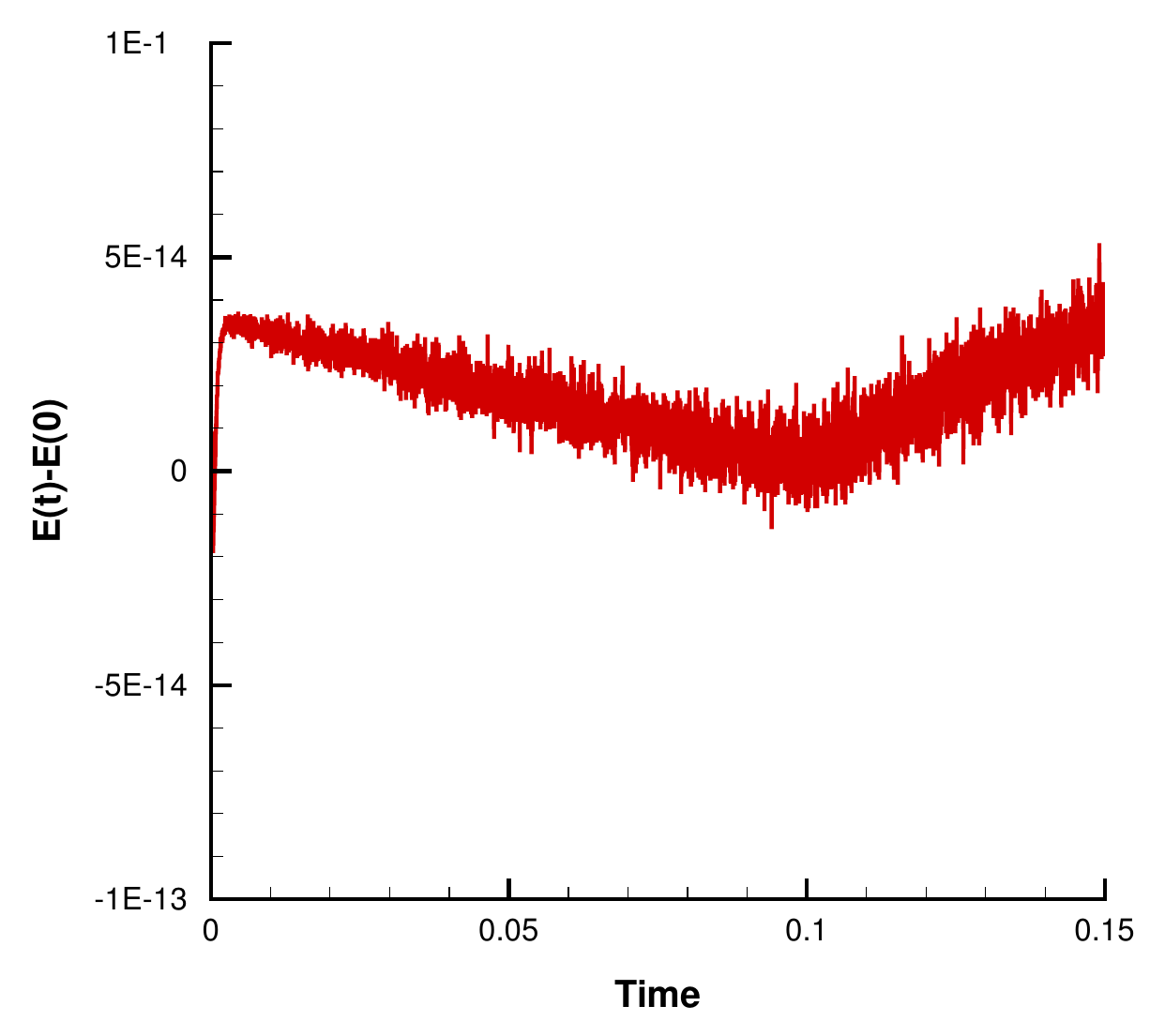}\qquad
	\includegraphics[trim= 12 10 12 11,clip,width=0.45\textwidth]{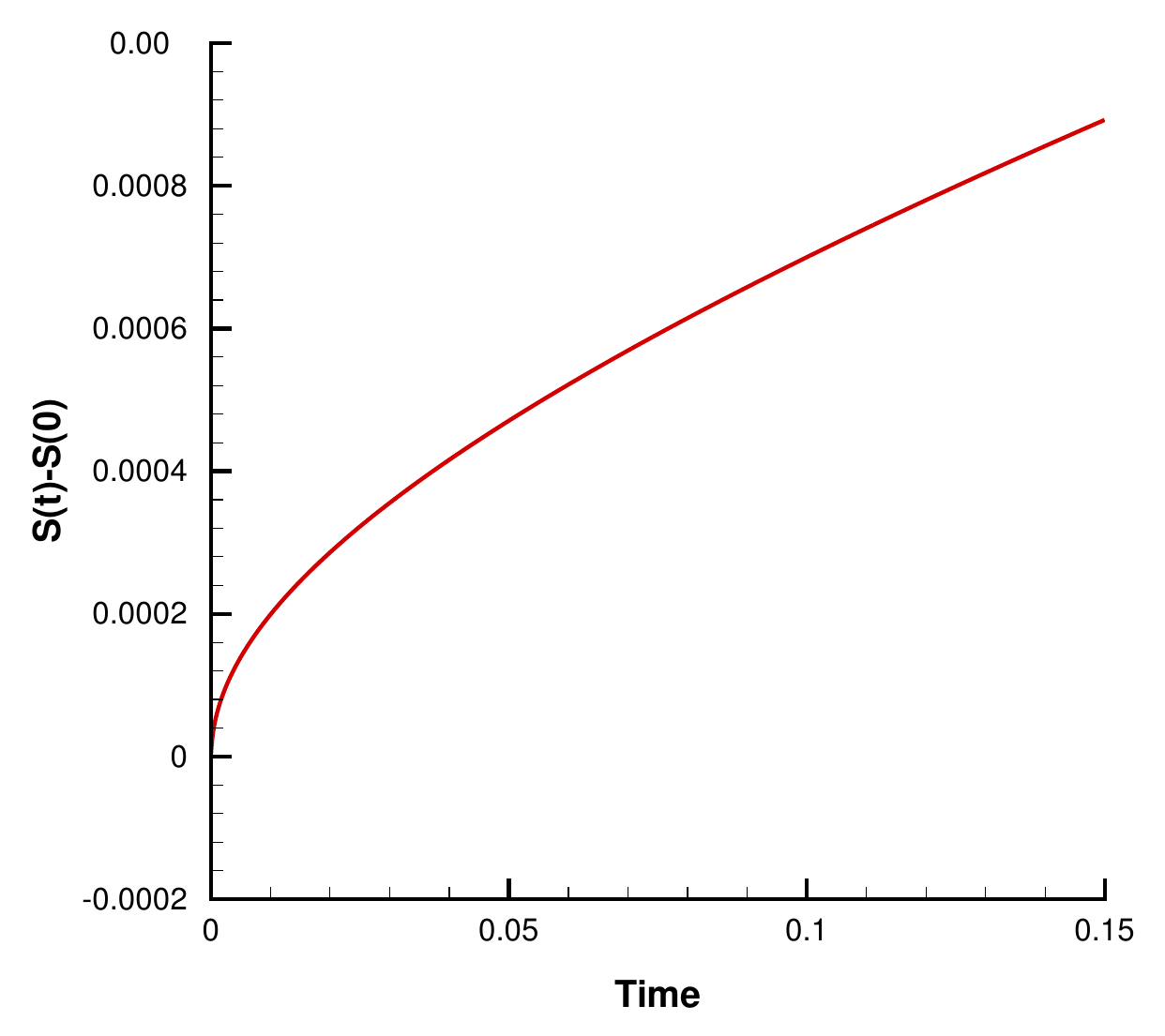}
	\caption{Riemann problem RP5: time series of the error of the total energy, $E(t)-E(0)$ with $E(t)=\int_\Omega \den \, d\mathbf{x}$ (left), and of the total entropy, $S(t)-S(0)$ with $S(t)=\int_\Omega \rho S \, d\mathbf{x}$ (right), obtained with the HTC scheme and the seventh order Runge-Kutta method on a mesh of $3200\times4$ cells.}
	\label{fig:RP5energy}
\end{figure}

Since the energy flux vanishes in both initial states of RP5 and the waves do not reach the boundary before $t=0.15$, the total energy $E(t)=\int_\Omega \den \, d\mathbf{x}$ must remain constant. Figure~\ref{fig:RP5energy} shows that $E(t)-E(0)$ remains at the level of round-off errors, $|E(t)-E(0)| \leq 5.3\cdot10^{-14}$ with changes of at most $2.6\cdot10^{-14}$ per time step, in agreement with Theorem~\ref{thm:energy}: here, the time discretization error in the total energy is below the round-off level, and setting negative productions to zero, see Section~\ref{sec:semidisc}, has no measurable effect. The total entropy $S(t)=\int_\Omega \rho S \, d\mathbf{x}$ increases in every time step. The computation of RP5 with $4863$ time steps took $3733$ s on one core of an Intel Core Ultra 7 165H processor with 32 GB of RAM, i.e. $6.7\,\mu$s per cell and stage of the Runge-Kutta method.

In all five Riemann problems the numerical solutions agree with the exact or numerical reference solutions; in RP5 small overshoots of $v$ and $p$ remain at the two outer waves.

\subsection{Solid rotor}\label{sec:rotor}

\begin{figure}[htpb]
	\centering
	\includegraphics[trim= 0 0 0 0,clip,width=0.45\textwidth]{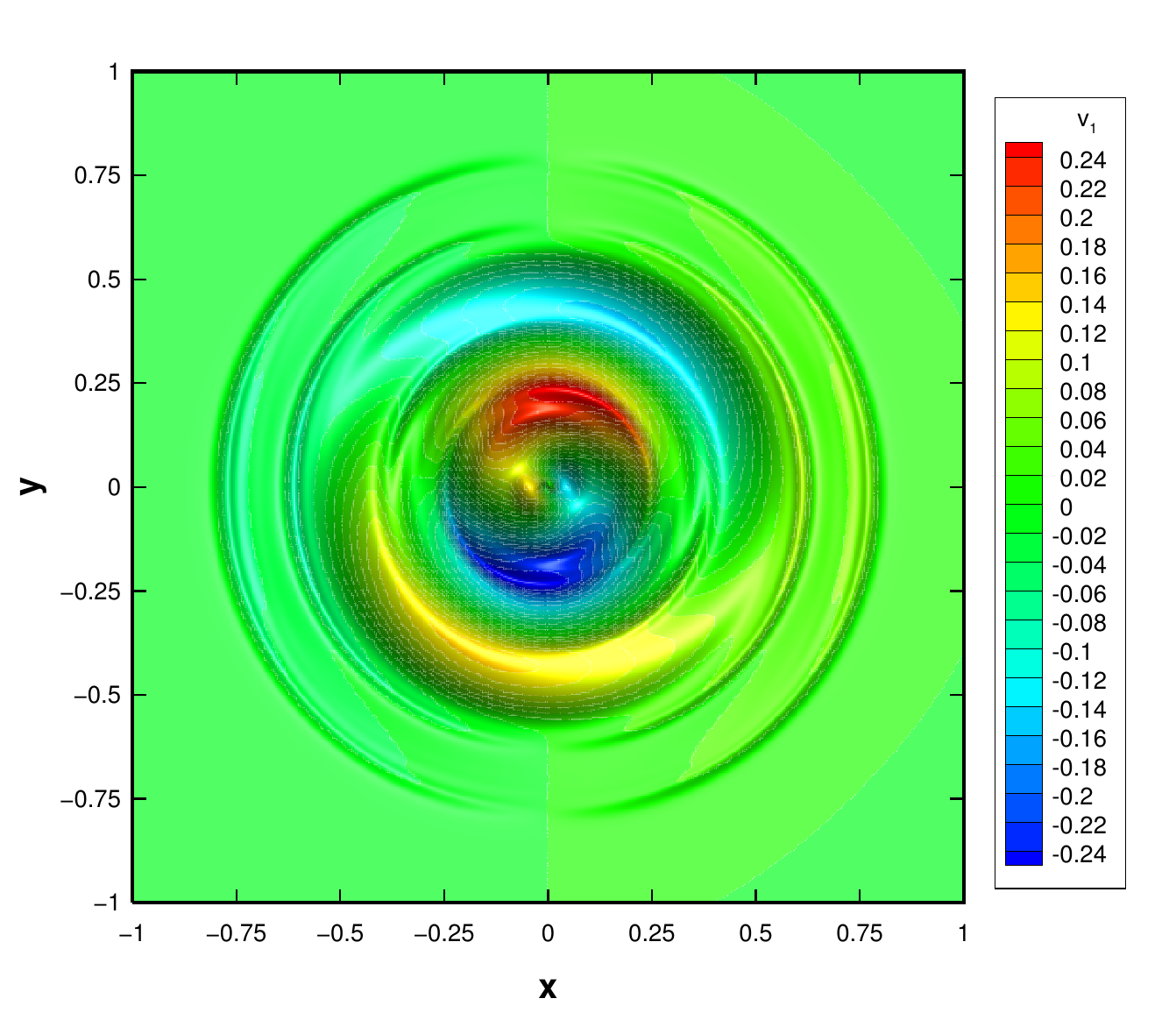}\quad
	\includegraphics[trim= 0 0 0 0,clip,width=0.45\textwidth]{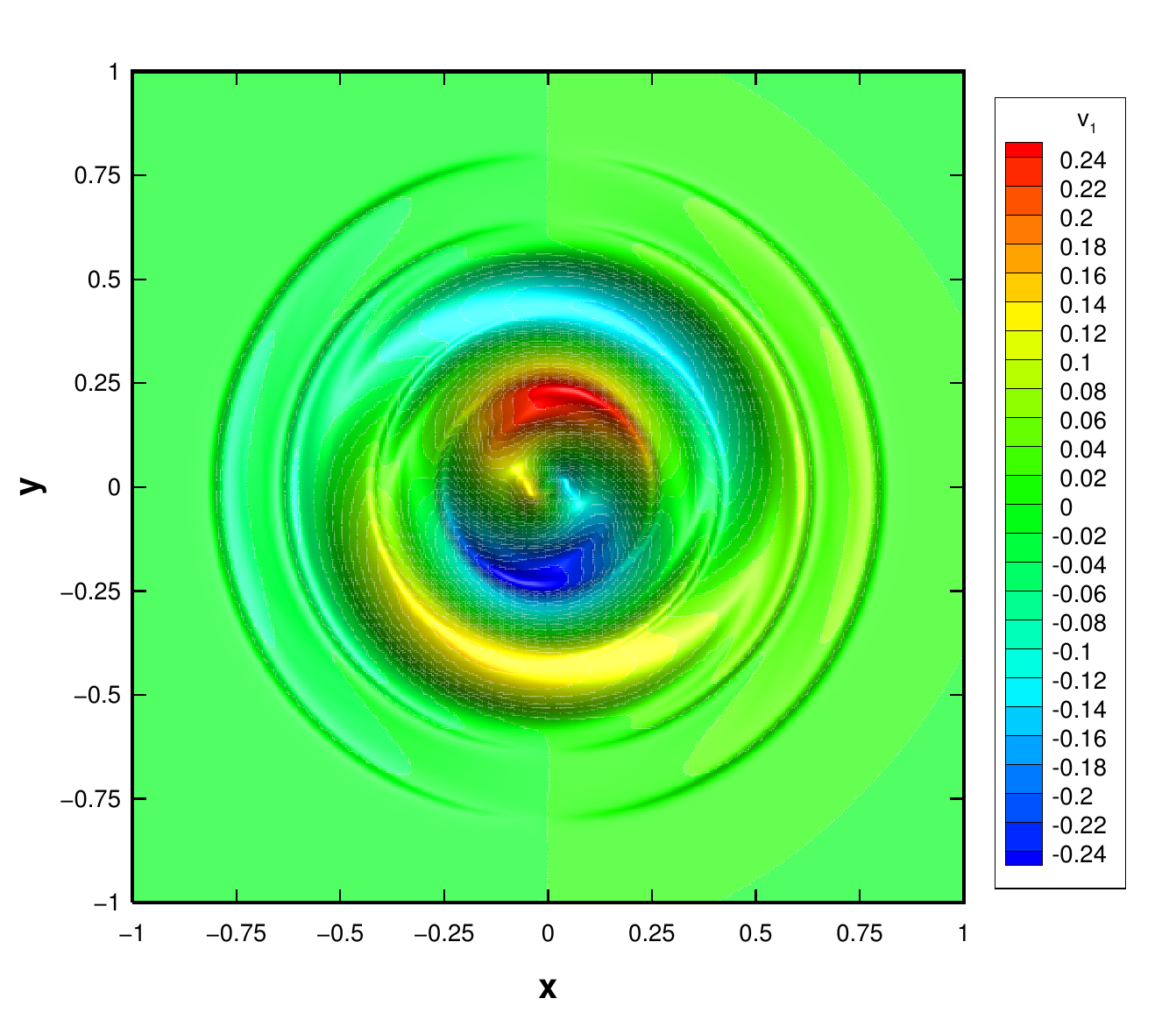}\quad
	\includegraphics[trim= 14 14 31 37,clip,width=0.45\textwidth]{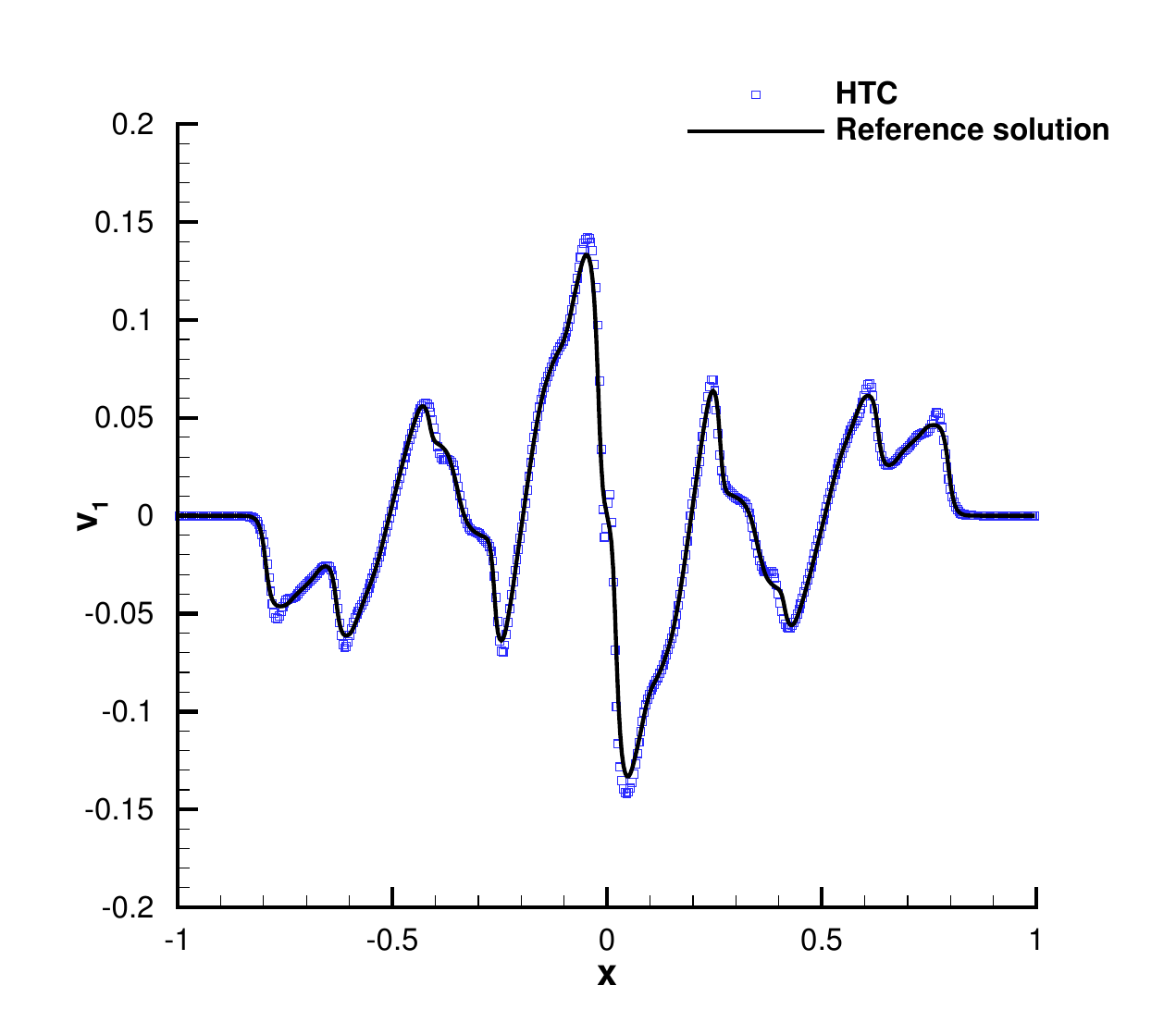}\quad
	\includegraphics[trim= 14 14 31 37,clip,width=0.45\textwidth]{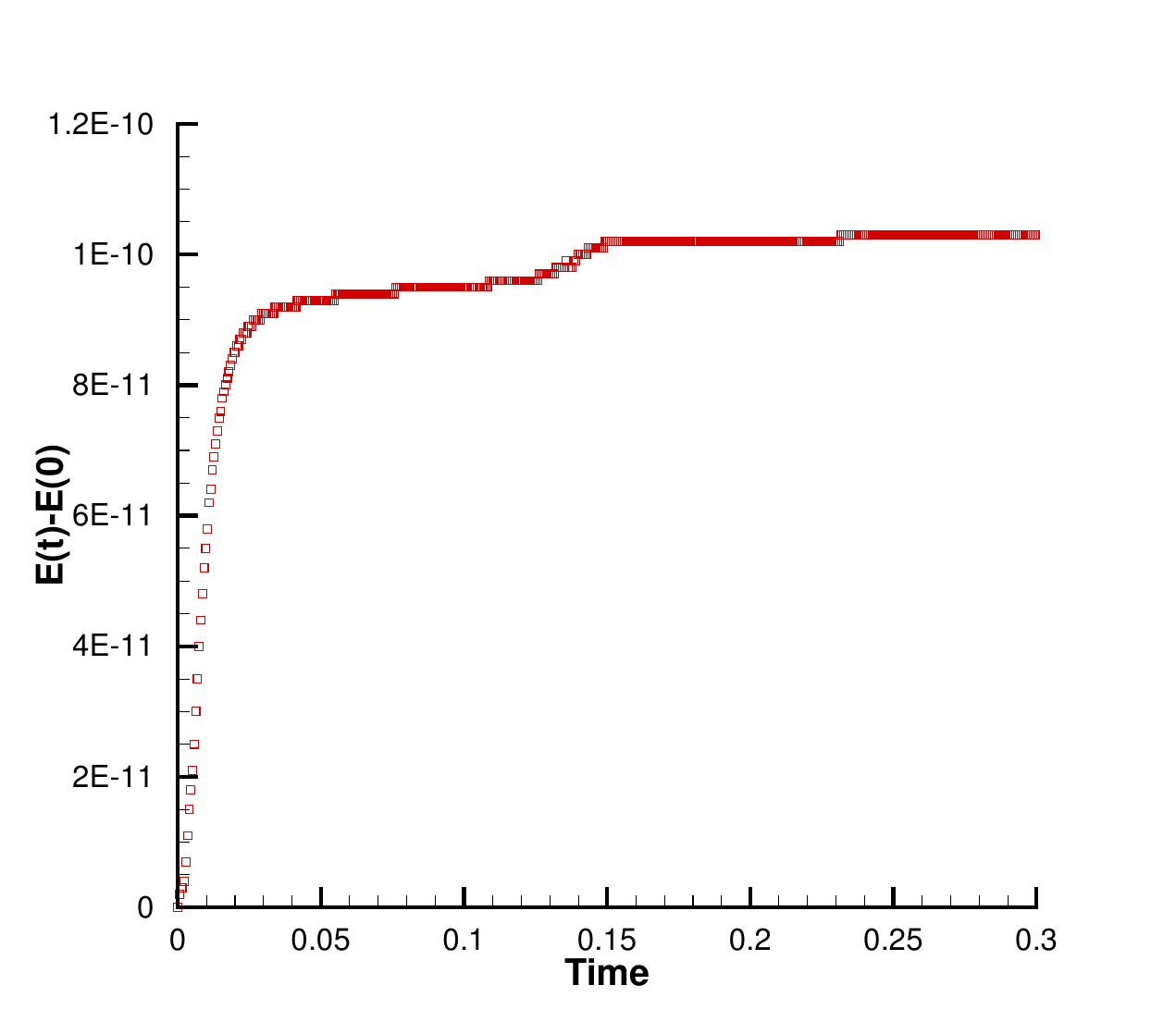}
	\caption{Solid rotor at $ t=0.3 $ on a mesh of $ 512 \times 512 $ cells: contour colours of $ v^1 $ obtained with the HTC scheme (top left) and with the MUSCL-Hancock scheme (top right), one-dimensional cut of $v^1$ along the line $x^2 = 0$ through both solutions (bottom left) and time evolution of the error $E(t)-E(0)$ of the total energy of the HTC scheme (bottom right).}
	\label{fig:rotor}
\end{figure}

The solid rotor is a classical benchmark for the GPR model in the elastic solid limit \cite{HTCGPR,busto2024new}. On $ \Omega = [-1,+1]^2 $ with transmissive boundary conditions the initial data are $\rho =1$, $p=1$, $\A = \mathbf{I}$ and $\J=\B=\D=0$, while the velocity reads
\begin{equation}
	(v^1,v^2,v^3)=
	\left\{
	\begin{array}{ll}
		\left(-\frac{y}{R},\frac{x}{R},0\right) & \textnormal{if } \Vert\mathbf{x}\Vert\leq R, \\[1mm]
		\left(0,0,0\right) & \textnormal{otherwise},
	\end{array}
	\right.
	\label{eq:rotor_ic}
\end{equation}
with $ R= 0.2$. The parameters are $\gamma =1.4$, $c_v = c_s = \rho_0 = c_h = 1$, $c_{sp}=0$, $\epsilon_0=\mu_0=10^{20}$ and $\tau_1=\tau_2=\tau_3=10^{20}$, i.e. the medium is an elastic solid and the torsion fields remain inactive. The problem is computed on a mesh of $ 512\times 512 $ cells up to $ t= 0.3 $ with the seventh order Runge-Kutta method and the constant numerical viscosity $ \xi=5 \cdot 10^{-4} $. The reference solution is computed on the same mesh with the classical second order MUSCL-Hancock scheme \cite{ToroBook}. The contour colours of $v^1$ and the one-dimensional cut in Figure~\ref{fig:rotor} agree with the reference solution and with the results of \cite{HTCGPR,busto2024new}, while the error of the total energy, $E(t)-E(0)$ with $E(t)=\int_\Omega \den \, d\mathbf{x}$, remains below $1.1\cdot10^{-10}$ during the entire simulation.

\section{Conclusions}\label{sec:conclusions}

In this paper we have proposed a thermodynamically compatible finite volume scheme (HTC scheme) for an extended version of the Godunov-Peshkov-Romenski model of continuum mechanics with torsion, in which the spatial and the temporal part of the torsion tensor, $\B$ and $\D$, enlarge the state vector of the GPR model by $18$ variables and introduce additional nonconservative products as well as potentially stiff reversible and irreversible relaxation source terms. The scheme combines a central numerical flux, corrected according to the general framework of Abgrall, a path-conservative discretization of the nonconservative products, a vanishing viscosity together with its compatible entropy production, and the algebraic relaxation source terms, which do not contribute to the total energy balance by virtue of the structure of the model. The semi-discrete scheme satisfies a total energy conservation law, which is obtained as a consequence of the discretization of all the other equations, and, for a convex total energy density and a positive temperature, a cell entropy inequality, see Theorems~\ref{thm:energy} and~\ref{thm:entropy}. For the energy potential considered in this paper, the convexity at the equilibrium state requires the condition \eqref{eq:convexity} on the parameters of the torsional energy, while, owing to its invariance under rotations of the distortion field, the energy is not convex in a whole neighbourhood of the equilibrium state. In time, the scheme is integrated with an explicit seventh order Runge-Kutta method or, when the relaxation source terms are stiff, with the implicit-explicit schemes IMEX-SSP3(4,3,3) of Pareschi and Russo and ARS(2,2,2) of Ascher, Ruuth and Spiteri, whose time step does not depend on the relaxation times, so that the Navier-Stokes limit of the model can be computed with the time step of the explicit part.

The numerical results show that the scheme without numerical viscosity is second order accurate in space for a smooth wave in which all processes of the model are active, and that it reproduces a damped plane wave of the torsion fields, the dispersion relation including the frequency band gap of the model with two distortion fields of \ref{app:2dist}, the shear waves in the solid limit, the first problem of Stokes and the profile of a viscous shock in the fluid limit, the solid rotor and five Riemann problems in the fluid and in the solid limit, one of them with active torsion fields, in which the total energy is conserved up to round-off errors and the total entropy increases in every time step. 

The present study has, however, some limitations. The torsion fields are active only in one-dimensional tests, and the total energy is conserved exactly only at the semi-discrete level. Future work will therefore concern multidimensional problems with active torsion fields, such as wave propagation in acoustic metamaterials \cite{peshkov2026a}, the extension to higher order of accuracy in space, and the use of energy-conserving time integrators \cite{Brugnano1,Brugnano2} in order to conserve the total energy also at the fully discrete level.

\section*{Acknowledgements}
This research was funded by the European Union NextGenerationEU project PNRR Spoke 7 CN HPC. M.D. was funded by the Fondazione Caritro via the project SOPHOS and by the European Research Council (ERC) under the European Union's Horizon Europe research and innovation programme via the project SOPHOS, grant agreement no.  ERC-ADG-2025-101265878-SOPHOS. 
Views and opinions expressed are however those of the authors only and do not necessarily reflect those of the European Union or the European Research Council Executive Agency. Neither the European Union nor the granting authority can be held responsible for them.
A.L. and M.D. are members of the INdAM GNCS group.

\section*{Declaration of generative AI and AI-assisted technologies}

The authors used the AI assistants Claude Opus 5.5 (Anthropic) and Codex Astra 6.2 (OpenAI) in order to improve language, notation and consistency.  
After using these AI tools, the authors reviewed and edited the text as needed and take full responsibility for the content of the published article.

\appendix
\section{The model with two distortions}\label{app:2dist}

In testing the ability of the HTC scheme to reproduce the dispersion relation of
the model in Section~\ref{sec:band_gap}, we use a more sophisticated extension
of model \eqref{eq:GPR3} with an interesting feature, the frequency band-gap, in
the dispersion relation, see Fig.~\ref{fig:dispersion_validation}. In
particular, we consider a model with two distortion fields that describe
deformation at the macroscopic and microscopic scales. Such models are required
in modeling of wave propagation in microstructured solids, e.g. acoustic
metamaterials \cite{peshkov2026a,neff2014a,Madeo2015a}. The extended model also
belongs to the class of SHTC equations. Here, we only recall its final Eulerian
form. For brevity, we discard the heat conduction and dissipative source term
$-\den_{{D_{a}}^i}/\eta$ in \eqref{eq:D3}. The antisymmetric relaxation source
terms $-\den_{{D_{a}}^k}/\tau_3$ and $\den_{{A^a}_{i}}/\tau_3$ are kept and they
are the key ingredient in this test for obtaining a non-trivial dispersion
relation with a frequency band gap \cite{peshkov2026a}. In other words, the
model tested in this section is fully reversible at the physical level. The
artificial viscosity terms are omitted in the description below but they are
included in the numerical implementation in the exact same way as in
\eqref{eq:GPR3}.

In the context of microstructured solids \cite{peshkov2026a}, one needs to split
the total deformation of the continuum into a large-scale (observable) and a
small-scale (unobservable/non-resolved) part:
\begin{equation}\label{eq:XYA}
   \Atotvec=\{\Atot{p}{k}\},
   \qquad
   \Atot{p}{k} = \Amicro{p}{a}\Alarge{a}{k},
\end{equation}
where $\Atot{p}{k} = \partial X^p/\partial x^k$ is the total distortion (inverse
of the total deformation gradient), $X^p$, $p=1,2,3$ and $x^k$ are the
Lagrangian and Eulerian coordinates of the same material point. The mass density
is defined as $\rho = \rho_0 \det(\Atotvec)$. The distortion
$\Alargevec=\{\Alarge{a}{k}\}$ is interpreted in this section as a large-scale
(observable) distortion, and the torsion fields $B^{ai}$ and ${D_{a}}^i$ are
associated with it as in Section~\ref{sec:goveq}. Another distortion field
$\Amicrovec = \{\Amicro{p}{a}\}$ is the small-scale (non-resolved) distortion.
Furthermore, $\mathbf{N}=\{N_a\}$ is the micro-momentum, which is the momentum
conjugate to $\Amicrovec$. Note that the Lagrangian indices $p=1,2,3$ of
$\Atot{p}{k}$ and the Lagrangian indices $a,b=1,2,3$ of $\Alarge{a}{k}$, $N_a$,
$B^{ai}$, and ${D_{a}}^i$ label vectors of two different material
configurations, see \cite{peshkov2026a}, so that $p$ and $a,b$ are never
contracted with each other. The momentum $\M=\left\{ M_i \right\}$ and entropy
density $\rho S$ are the same as in \eqref{eq:GPR3}.

The state vector is
\begin{equation}
	\Q = \left( \rho,\, M_i,\, \rho S,\, \Atot{p}{k},\, N_a,\, {A^{a}}_{k},\, B^{ai},\, {D_{a}}^i \right),
	\label{eq:state_2dist}
\end{equation}
and the governing equations read
\begin{subequations}
	\label{eq:GPR_2dist}
	\begin{align}
		\frac{\partial \rho}{\partial t} + \frac{\partial \rho v^k}{\partial x^k} & = 0,
		\label{eq:mass_2dist}\\
		\frac{\partial M_i}{\partial t} + \frac{\partial \left( M_i v^k + P{\delta^k}_{i} + \bar{\sigma}^k_{\ i} + \sigma^k_{\ i} - \pi^k_{\ i} \right)}{\partial x^k} & = 0,
		\label{eq:mom_2dist}\\
		\frac{\partial \rho S}{\partial t} + \frac{\partial \rho S v^k}{\partial x^k} & = 0,
		\label{eq:entropy_2dist}\\
		\frac{\partial \Atot{p}{k}}{\partial t} + \frac{\partial \Atot{p}{i} v^i}{\partial x^k} + v^j\left( \frac{\partial \Atot{p}{k}}{\partial x^j} - \frac{\partial \Atot{p}{j}}{\partial x^k} \right) & = 0,
		\label{eq:Abar_2dist}\\
		\frac{\partial N_a}{\partial t} + \frac{\partial \left( N_a v^k - \den_{{A^{a}}_k} \right)}{\partial x^k} & = 0,
		\label{eq:N_2dist}\\
		\frac{\partial {A^{a}}_k}{\partial t} + \frac{\partial \left( {A^{a}}_i v^i - \den_{N_a} \right)}{\partial x^k} + v^j\left( \frac{\partial {A^{a}}_k}{\partial x^j} - \frac{\partial {A^{a}}_j}{\partial x^k} \right) & = -\frac{\den_{{D_{a}}^k}}{\tau_3},
		\label{eq:A_2dist}\\
		\frac{\partial B^{ai}}{\partial t} + \frac{\partial \left( B^{ai}v^k - v^iB^{ak} + \varepsilon^{ikj} \den_{{D_{a}}^j} \right)}{\partial x^k} + v^i\frac{\partial B^{ak}}{\partial x^k} & = 0,
		\label{eq:B_2dist}\\
		\frac{\partial {D_{a}}^i}{\partial t} + \frac{\partial \left( {D_{a}}^i v^k - v^i{D_{a}}^k - \varepsilon^{ikj} \den_{B^{aj}} \right)}{\partial x^k} + v^i\frac{\partial {D_{a}}^k}{\partial x^k} & = \frac{\den_{{A^{a}}_i}}{\tau_3}.
		\label{eq:D_2dist}
	\end{align}
\end{subequations}

As in \eqref{eq:GPR3}, all constitutive terms are expressed via the
thermodynamically dual variables $\den_{\Q} = \partial\den/\partial\Q$, where
the total energy density $\den(\Q)$ is specified below. These dual variables are
\begin{equation}\label{eq:2dist.duals}
	\begin{gathered}
		\den_{\rho}, \qquad
		v^i = \den_{M_i}, \qquad
		T = \den_{\rho S}, \qquad
		\den_{\Atot{p}{k}}, \\
		w^a = \den_{N_a}, \qquad
		\Pi^k_{\ a} = \den_{\Alarge{a}{k}}, \qquad
		H_{ia} = \den_{B^{ai}}, \qquad
		E^a_{\ i} = \den_{{D_{a}}^i}.
	\end{gathered}
\end{equation}
Here $v^i$ is the velocity, $T$ is the temperature, and $w^a$ is the
micro-velocity, i.e., the velocity associated with the microscopic degrees of
freedom. The fields $\den_{\Atot{p}{k}}$ and $\den_{{A^{a}}_k}$ are the
stresses conjugate to the total and to the large-scale distortion, respectively.
The fields $\den_{{D_{a}}^i}$ and $\den_{B^{ai}}$ are the conjugates of the
torsion fields, analogous to the electric and magnetic fields in
electrodynamics. The quantity $\den_{\rho}$ enters the pressure only. In terms
of these dual variables, the stresses in the momentum flux are
\begin{equation}
	\bar{\sigma}^i_{\ k} = \Atot{p}{k} \den_{\Atot{p}{i}},
	\qquad
	\sigma^i_{\ k} = {A^{a}}_k \den_{{A^{a}}_i},
	\qquad
	\pi^i_{\ k} = B^{ai}\den_{B^{ak}} + {D_{a}}^i\den_{{D_{a}}^k},
	\label{eq:stresses_2dist}
\end{equation}
while the pressure $P$ is defined as
\begin{equation}
	P = \rho\den_\rho + \rho S\den_{\rho S} + M_i\den_{M_i} + N_a\den_{N_a}
	+ B^{ai}\den_{B^{ai}} + {D_{a}}^i\den_{{D_{a}}^i} - \den.
	\label{eq:pressure_2dist}
\end{equation}

This model belongs to the class of SHTC systems, and to obtain the energy
conservation law
\begin{equation}
	\frac{\partial \den}{\partial t} 
	+ \frac{\partial}{\partial x^k} \big( \den v^k 
	- v^i \Sigma^k_{\ i} 
	- w^a \Pi^k_{\ a} 
	+ \varepsilon^{kij} E^a_{\ i} H_{ja} \big) 
	= 0
\end{equation}
with the total Cauchy stress $\Sigma^k_{\ i} = -\left(P\delta^k_i + \bar{\sigma}^k_{\ i} + \sigma^k_{\ i} - \pi^k_{\ i}\right)$,
one needs to multiply each equation by the corresponding dual variable
\eqref{eq:2dist.duals} and sum up the results.

The two distortions play different roles. The total distortion $\Atotvec$
describes the full deformation of the continuum, i.e. it is a compatible distortion
\cite{GodRom2003}, and its evolution equation has no source term, so it remains
curl-free if it is curl-free initially. In contrast, the large-scale distortion
$\Alargevec$ only describes deformation at the level of resolution of our
experimental or computational tools, i.e. some microscopic information is
inevitably lost in $\Alargevec$. It is coupled to the micro-momentum $\mathbf{N}$
through the fluxes in \eqref{eq:N_2dist} and \eqref{eq:A_2dist}, and to the
torsion field $\D$ through the source terms with the parameter $\tau_3$, which
has the same meaning as in \eqref{eq:GPR3}. Its incompatibility is measured by
$\B$. As in \eqref{eq:GPR3}, the source terms with $\tau_3$ are skew-symmetric
and therefore reversible: they cancel in the total energy balance.

Finally, if the energy does not depend on $\Atotvec$ and $\mathbf{N}$, then
$\den_{N_a}=0$ and $\bar{\sigma}^i_{\ k}=0$. In this case, system
\eqref{eq:GPR_2dist} reduces to model \eqref{eq:GPR3} without heat conduction.
In the computations of Section~\ref{sec:band_gap} we use an energy potential
with $\den_{N_a}=0$, so that $\mathbf{N}$ is a passive variable that does not
act on the other fields; it is kept in the description for the sake of
generality of the model. The dependence of the energy on $\Atotvec$, instead, is
essential for the frequency band gap of the dispersion relation.

The total energy density used in Section~\ref{sec:band_gap} is
\begin{eqnarray}
	\den(\Q) &=& \rho\varepsilon(\rho,S)
	+\rho\frac{C_0^2}{2}\left(\det\Alargevec-1\right)^2
	+\rho\frac{C_S^2}{4}\left\|\mathring{\G}\right\|^2 \nonumber \\
	&& +\rho\frac{c_0^2}{2}\left(\det\Amicrovec-1\right)^2
	+\rho\frac{c_s^2}{4}\left\|\mathring{\G}_Y\right\|^2
	+\rho b_0^2\operatorname{tr}\left(\boldsymbol{\Omega}^T\boldsymbol{\Omega}\right) \nonumber \\
	&& +\frac{1}{2}\left(\frac{1}{\epsilon_0}\|\D\|^2+\frac{1}{\mu_0}\|\B\|^2\right)
	+\frac{1}{2\rho}\|\M\|^2-\frac{1}{\rho}\sum_{a=1}^{3}\det\left(\M,\D_a,\B^a\right),
	\label{eq:E2dist}
\end{eqnarray}
where
\begin{equation}
	\G = \A^T\A,
	\qquad
	\G_Y = \Amicrovec^T\Amicrovec,
	\qquad
	\boldsymbol{\Omega}=\frac{1}{2}\left(\Amicrovec-\Amicrovec^T\right).
\end{equation}
Here, $\mathring{\G}$ and $\mathring{\G}_Y$ denote the deviatoric parts of the
metric tensors of the large-scale and of the small-scale distortion. The
parameters $C_0$ and $C_S$ control the volumetric and the shear part of the
energy of the large-scale distortion, $c_0$ and $c_s$ those of the small-scale
distortion, and $b_0$ penalizes the antisymmetric part $\boldsymbol{\Omega}$ of
the small-scale distortion $\Amicrovec$. The energy of the torsion
fields and the coupling between the generalized momentum and the torsion fields
have the same form as in \eqref{eq:torsional_energy}, without the term with
$c_{sp}$. Note that when computing the derivatives $\den_{\Atot{p}{k}}$ and
$\den_{\Alarge{a}{k}}$ one needs to take into account the relation $\Amicrovec = \Atotvec \Alargevec^{-1}$,
see \eqref{eq:XYA}.

\bibliographystyle{elsarticle-num}
\bibliography{./biblio}

\end{document}